\documentclass[11pt]{article}
\usepackage[a4paper,margin=2.3cm,headheight=14pt]{geometry}
\usepackage{amsmath,amssymb,graphicx,microtype,fancyhdr}
\usepackage{longtable,booktabs}
\usepackage[dvipsnames]{xcolor}
\usepackage{tikz}
\selectcolormodel{gray}
\definecolor{figNested}{HTML}{245582}
\definecolor{figNestedFill}{HTML}{C4D9EE}
\definecolor{figIntervalFill}{HTML}{E6EFF7}
\definecolor{figMixture}{HTML}{18796C}
\definecolor{figMixtureFill}{HTML}{CBE9E1}
\definecolor{figFactor}{HTML}{A75421}
\definecolor{figProduct}{HTML}{863C73}
\definecolor{figGuide}{HTML}{696F76}

\usepackage[hidelinks]{hyperref}
\numberwithin{equation}{section}
\makeatletter
\newif\if@inappendix
\newcommand{\section@cntformat}{\if@inappendix Appendix~\fi\thesection.\quad}
\newcommand{\subsection@cntformat}{\thesubsection\quad}
\newcommand{\subsubsection@cntformat}{\thesubsubsection\quad}
\renewcommand{\@seccntformat}[1]{\csname #1@cntformat\endcsname}
\g@addto@macro\appendix{\@inappendixtrue}
\newcounter{stmt}[subsection]
\@addtoreset{stmt}{section}
\renewcommand{\thestmt}{\thesubsection.\arabic{stmt}}
\expandafter\def\csname theHstmt\endcsname{\theHsubsection.\arabic{stmt}}
\makeatother
\newcommand{\stmthead}[2]{\refstepcounter{stmt}\label{#2}\textbf{#1 \thestmt}}
\newenvironment{boxdef}{\par\medskip\noindent}{\par\medskip}
\newenvironment{boxclaim}{\par\medskip\noindent}{\par\medskip}
\newenvironment{statement}{\par\medskip\noindent\itshape}{\par\medskip}
\newenvironment{addedproof}{\par\medskip}{\par\medskip}

\title{Selection for slow dispersal in multispecies competition: A~computer-assisted~proof\thanks{Lean verification (20 December 2026): complete proofs of the selection statements of Theorems A(i), A(ii), B and C, for every classical solution of \eqref{eq:1.1}. Both computational lemmas, Lemmas~\ref{lem:3.3.3} and~\ref{lem:4.6.1}, are verified by reflection. The Lean formalization is available at \url{https://github.com/kylamadrian-hub/Dockery_LamYan}. See the Disclosure on AI Use and Formal Verification.}}
\author{An Yan\\[2pt]
{\small Howard Hughes Medical Institute and Division of Biology and Biological Engineering,}\\
{\small California Institute of Technology, Pasadena, CA, USA}
\and King-Yeung Lam\\[2pt]
{\small Department of Mathematics, The Ohio State University, Columbus, OH, USA}\\
{\small Correspondence: \texttt{lam.184@osu.edu}}}
\date{}
\begin{document}
\maketitle
\begin{abstract}
We study the Dockery conjecture for finitely many initially present populations that share a nonconstant resource \(m(x)\) and differ only in their diffusion rates \(d_1<\cdots<d_N\). Two entropy-based Lyapunov functionals exploit the ordering of the rates to control the variation of population composition. One is built from nested groups of species, and the other from an exponential mixture of the rates. Both reduce convergence to a density inequality. We prove it using a Hamilton--Jacobi equation in general domains and a slope estimate on an interval. Let \(\theta\) be the positive equilibrium of the slowest species alone and set \(\Theta=\log(\max\theta/\min\theta)\). We prove exclusion of all faster species if \(\Theta\le0.56\) and \((\max(m/\theta)-1)\Theta<1.128\), allowing \(m\) to change sign. On an interval with \(m\ge0\), the bound on \(\Theta\) suffices. For positive resources of contrast at most \(7/4\) the conclusion holds for all rates, and for contrast at most \(2\) it holds when \(d_N/d_1\le20.9\). Both computational lemmas, proved using exact interval arithmetic and exact rational arithmetic, and the selection statements of Theorems A, B and C have been verified in Lean 4.
\end{abstract}

\section{Introduction}\label{sec:1}
\par In a spatially heterogeneous, time-independent habitat, a population with a lower diffusion rate can invade a faster-diffusing resident at equilibrium \cite{Has83}. Extending this invasion advantage to global competitive exclusion is the problem posed by Dockery et al. \cite{DHMP98}. They proved the result for two competing species and conjectured the same conclusion for every finite community; see also \cite[Chapter 4]{Ni11}, \cite{Lou08,Cos14}.

\par To formulate the conjecture, consider \(N\) populations \(u_1,\dots,u_N\ge0\) that share a resource \(m(x)\) in a bounded \(C^{2+\alpha}\) domain \(\Omega\) and differ only in their diffusion rates:
\begin{equation}
\partial_tu_i=d_i\Delta u_i+(m-S)\,u_i\ \ \text{in }\Omega\times(0,\infty),\qquad \partial_\nu u_i=0\ \ \text{on }\partial\Omega\times(0,\infty),\qquad S=\sum_{j=1}^Nu_j .
\label{eq:1.1}
\end{equation}
\par For the proofs we normalize the slowest diffusion rate to one by the spatial change of variables in Section~\ref{sec:1.2}.
\par For two species the competitive system has a monotone structure that is unavailable for general \(N\); for related work on two-species competition-diffusion systems in heterogeneous environments, see \cite{LN12,HN16}. Away from equilibrium the effective growth rate \(m-S\) varies in time, so the comparison of steady-state invasion eigenvalues alone does not establish the dynamics.

Beyond two species, Cantrell and Lam \cite[Corollary~1.5]{CL21} established exclusion for arbitrary finite communities in which each rate is sufficiently close to one of two prescribed positive values. Lam and Lou \cite[Theorem~1.9]{LL24} established exclusion for arbitrary finite communities in a nonconstant stationary habitat of positive spatial mean when every diffusion rate exceeds a threshold independent of the number of species. Liang and Xu \cite[Theorem~1.1]{LX26} extended the large-diffusion approach in stationary habitats: they allow zero spatial mean and require only the rates from \(d_3\) onward to be sufficiently large. Their threshold may depend on \(N\) and \(d_1\) but is independent of \(d_2\). They also proved exclusion near a positive constant resource for each fixed list of distinct rates \cite[Theorem~1.2]{LX26}. The large-diffusion approach also extends to systems with advection \cite{HZ26}. Qi and Wang \cite[Theorem~1.2]{QW26} settle the three-species case for all distinct positive diffusion rates and nonconstant H\"older resources of nonnegative spatial mean, including sign-changing resources. Combined with the openness theorem \cite[Theorem~1.4]{CL21}, \cite[Theorem~1.2]{QW26} gives exclusion for any finite community whose rates cluster near three values, a consequence first observed in \href{https://arxiv.org/abs/2612.21406v1}{version~1} of \cite{QW26}. Our results are complementary: we give explicit habitat conditions for arbitrary finite communities without requiring the rates to cluster or all be large.

A continuum analogue replaces the finite list of rates by a continuous dispersal trait. For rare mutation, steady states concentrate at the slowest trait \cite{PS16,LL17}. Under suitable assumptions, the evolutionary dynamics concentrate on a single trait governed by a constrained Hamilton--Jacobi equation, whose trajectory approaches the slowest trait \cite{LLP23}. We return to the ecological reading of the finite-community problem in Section~\ref{sec:5}.

\begin{boxdef}\textbf{Standing assumptions (H)}.
\begin{itemize}
\item (H1) \(\Omega\subset\mathbb R^{n}\), \(n\ge1\), is a bounded connected domain with \(C^{2+\alpha}\) boundary, \(0<\alpha<1\); \(\nu\) is the outward unit normal.
\item (H2) \(m\in C^\alpha(\overline\Omega)\) is nonconstant; it may change sign.
\item (H3) \(2\le N<\infty\) and \(0<d_1<d_2<\dots<d_N\).
\item (H4) Each \(u_i(\cdot,0)\) is continuous on \(\overline\Omega\), nonnegative and not identically zero.
\item (H5) For \(d>0\), let \(\theta_d\) denote the positive steady state of a single species with diffusion rate \(d\), whenever it exists:
\begin{equation}
d\Delta\theta_d+\theta_d(m-\theta_d)=0\ \text{in }\Omega,\qquad \partial_\nu\theta_d=0\ \text{on }\partial\Omega,\qquad \theta_d>0.
\label{eq:1.2}
\end{equation}
We assume that \(\theta=\theta_{d_1}\) exists. This holds, for instance, if \(\int_\Omega m\,dx\ge0\). The positive steady state is unique whenever it exists, and if \(m>0\) then \(\min m\le\theta_d\le\max m\) for every \(d>0\).
\end{itemize}
Under (H1)--(H4), \eqref{eq:1.1} has a unique global classical solution with \(u_i>0\) for \(t>0\).\end{boxdef}
\begin{boxclaim}\textbf{The goal.} With \(m\) and the rates \(d_1<\dots<d_N\) of (H), let \(\theta=\theta_{d_1}\) be the steady state \eqref{eq:1.2} of the slowest species. We say that \textbf{(S) the slowest species is selected} if, for every initial datum satisfying (H4),
\[
u_1(\cdot,t)\to\theta\quad\text{and}\quad u_i(\cdot,t)\to0\ \ (2\le i\le N)\qquad\text{uniformly on }\overline\Omega\text{ as }t\to\infty .
\]
Each theorem below gives a sufficient condition for (S), in terms of \(m\), \(\theta\) and the rates.\end{boxclaim}
\subsection{The results}\label{sec:1.1}
\begin{statement}\textup{\textbf{Theorem A}} (oscillation of the resource). Assume (H) and \(m>0\). Then (S) holds provided one of the following holds:
\begin{itemize}
\item (i) \(\max m\le\frac74\min m\);
\item (ii) \(\max m\le2\min m\) and \(d_N/d_1\le20.9\).
\end{itemize}\end{statement}
\par Part (i) follows from Theorem B; part (ii) is proved in Section~\ref{sec:4}.
\par\textbf{Analytical proof for smaller rate ratios.} For \(d_N/d_1\le12\), the proof at the end of Section~\ref{sec:4.5} establishes the conclusion of Theorem A(ii) by elementary estimates for resource contrast at most \(2\).
\begin{statement}\textup{\textbf{Theorem B}} (sign-changing \(m\)). Assume (H), let \(\theta=\theta_{d_1}\) be the steady state \eqref{eq:1.2} of the slowest species, and put \(\Theta=\log(\max\theta/\min\theta)\) and \(M=\max(m/\theta)\). Then (S) holds provided
\begin{equation}
\Theta\le0.56\qquad\text{and}\qquad (M-1)\,\Theta<1.128 .
\label{eq:1.3}
\end{equation}
Here \(m\) may change sign.\end{statement}
\par Under \(\Theta\le0.56\), the second condition follows from \(M\le3\), since \(2\cdot0.56=1.12<1.128\). For \(m>0\), the bound \(\max m\le3\min m\) suffices to ensure \(M\le3\). Smaller oscillations of \(\theta\) allow larger values of \(M\).
\par \emph{Proof of Theorem A(i).} With \(m>0\), \(\min m\le\theta\le \max m\), so \(\Theta\le\log(\max m/\min m)\le\log\frac74<0.56\) and \(M\le \max m/\min m\le\frac74\); hence \((M-1)\Theta<\frac34\cdot0.56<1.128\), and Theorem B applies whatever the rates. \(\square\)\par 
\begin{statement}\textup{\textbf{Theorem C}} (one space dimension). Assume (H) with \(\Omega\subset\mathbb R\) a bounded open interval and \(m\ge0\), and let \(\theta=\theta_{d_1}\) be the steady state \eqref{eq:1.2} of the slowest species. Then (S) holds provided
\[
\log\frac{\max\theta}{\min\theta}\ \le\ 0.56 .
\]
No bound on \(\max(m/\theta)\) is needed.\end{statement}
\par Here (H5) is automatic. The uniform slope bound \(d_1(\theta')^2/\theta^3\le\frac23(1-e^{-3\Theta})\) replaces the density argument in Theorem B (see \eqref{eq:3.5.2}).
\begin{boxdef}\stmthead{Remark}{rem:1.1} (large diffusion). For fixed \(\Omega\) and \(m\) with positive spatial mean \(\langle m\rangle=|\Omega|^{-1}\int_\Omega m\,dx\), we have \(\theta_d\to\langle m\rangle\) uniformly as \(d\to\infty\). Taking \(d=d_1\) gives \(\Theta\to0\) and \(M\to\max m/\langle m\rangle\) as \(d_1\to\infty\). Thus Theorem B applies for all sufficiently large \(d_1\). This recovers the autonomous case of \cite{LL24}, which also treats time-dependent environments.\end{boxdef}

\begin{boxdef}\stmthead{Remark}{rem:weak-heterogeneity} (weak spatial heterogeneity). For \(m=m_0+\varepsilon h\), with \(m_0>0\) and \(h\in C^\alpha(\overline\Omega)\) nonconstant, Theorem A(i) gives an explicit sufficient condition for the selection conclusion of Liang and Xu \cite[Theorem~1.2]{LX26}:
\[
0<|\varepsilon|\,\|h\|_{L^\infty(\Omega)}\le\frac{3}{11}m_0.
\]
Indeed, this implies \(m>0\) and \(\max m/\min m\le7/4\). The bound depends neither on the domain nor on the number, size, or spacing of the diffusion rates. The perturbation argument in \cite[Theorem~1.2]{LX26} fixes the rate list and also gives an eventual quantitative growth advantage; see Section~\ref{sec:6}.\end{boxdef}

\par\textbf{A cosine resource.} Take \(m(x)=1+a\cos x\) on \((0,\pi)\). For \(|a|<1\), its resource contrast is \((1+|a|)/(1-|a|)\). Theorem A(i) gives exclusion for \(0<|a|\le3/11\) for every list of distinct positive rates. Part (ii) allows \(0<|a|\le1/3\) when \(d_N/d_1\le20.9\).

\par The same family illustrates the gain from using the resident profile. Take \(a=1/2\) and \(d_1=1\), so the resource contrast is \(3\) and neither part of Theorem A applies. The functions \(w=1+\tfrac14\cos x\) and \(w+\tfrac1{16}\) are a subsolution and a supersolution of \eqref{eq:1.2}, respectively. By comparison,
\[
w\le\theta\le w+\tfrac1{16},\qquad
\Theta\le\log\frac{21/16}{3/4}=\log\frac74<0.56,\qquad
M\le\frac{3/2}{3/4}=2.
\]
Both Theorems B and C therefore give exclusion, with no restriction on the faster rates.

\par
\begin{figure}[!htbp]
\centering
\resizebox{\linewidth}{!}{
\begin{tikzpicture}[font=\small, line cap=round, line join=round]
\begin{scope}[x=8.0cm,y=.56cm]
  \pgfmathsetmacro{\cut}{1.128/7}
  \fill[figIntervalFill] (0,0) rectangle (.56,7);
  \path[fill=figNestedFill]
    plot[domain=\cut:.56,samples=100,variable=\xx] (\xx,{1.128/\xx})
    --(.56,0)--(0,0)--(0,7)--cycle;
  \foreach \yy in {1,3,5,7} {
    \draw[figGuide!22,thin] (0,\yy)--(.80,\yy);
  }
  \draw[figNested,thick,dashed]
    plot[domain=\cut:.56,samples=100,variable=\xx] (\xx,{1.128/\xx});
  \draw[figNested,thick] (.56,0)--(.56,7);
  \draw[figGuide,dash dot,thick] ({2/3},0)--({2/3},7);
  \draw[->,semithick] (0,0)--(.82,0) node[right] {$\Theta$};
  \draw[->,semithick] (0,0)--(0,7.5) node[above] {$M$};
  \foreach \x/\lab in {0/0,.2/0.2,.4/0.4,.56/0.56} {
    \draw (\x,0)--++(0,-.12) node[below,font=\footnotesize] {$\lab$};
  }
  \draw ({2/3},0)--++(0,-.12) node[below,font=\footnotesize] {$2/3$};
  \foreach \y/\lab in {0/1,1/2,3/4,5/6,7/8} {
    \draw (0,\y)--++(-.012,0) node[left,font=\footnotesize] {$\lab$};
  }
  \node[figNested,font=\small\bfseries] at (.32,1.05) {B};
  \node[align=center,figNested] at (.40,5.55) {\textbf{C}\\[-1pt]{\footnotesize interval, $m\ge0$}};
  \draw[figNested,->,semithick] (.46,6.45)--(.46,7.28);
  \node[font=\footnotesize,figGuide,rotate=90,anchor=south] at (.683,3.6) {construction ceiling};
  \node[anchor=west,font=\small\bfseries] at (0,8.85) {(a) Scalar-profile criteria};
\end{scope}
\begin{scope}[shift={(8.3cm,0)},x=5.2cm,y=1.30667cm]
  \pgfmathsetmacro{\ratelimit}{log10(20.9)}
  \fill[figMixtureFill] (0,0) rectangle (1,\ratelimit);
  \fill[figNestedFill] (0,0) rectangle (.75,3);
  \foreach \yy in {1,2,3} {
    \draw[figGuide!22,thin] (0,\yy)--(1.24,\yy);
  }
  \draw[figNested,thick] (.75,0)--(.75,3);
  \draw[figMixture,thick] (.75,\ratelimit)--(1,\ratelimit)--(1,0);
  \draw[figMixture,densely dashed,thin] (0,\ratelimit)--(.75,\ratelimit);
  \draw[->,semithick] (0,0)--(1.26,0) node[right] {$m_\sharp/m_\flat$};
  \draw[->,semithick] (0,0)--(0,3.18) node[above] {$d_N/d_1$};
  \foreach \x/\lab in {0/1,.5/1.5,.75/{7/4},1/2} {
    \draw (\x,0)--++(0,-.05) node[below,font=\footnotesize] {$\lab$};
  }
  \foreach \y/\lab in {0/1,1/10,2/100,3/1000} {
    \draw (0,\y)--++(-.017,0) node[left,font=\footnotesize] {$\lab$};
  }
  \draw (0,\ratelimit)--++(-.017,0) node[left,font=\footnotesize] {$20.9$};
  \node[align=center,figNested] at (.37,2.05) {\textbf{A(i)}\\[-1pt]{\footnotesize all rates}};
  \draw[figNested,->,semithick] (.37,2.42)--(.37,3.11);
  \node[font=\footnotesize\bfseries,figMixture] at (.875,.62) {A(ii)};
  \node[anchor=west,font=\small\bfseries] at (0,3.79) {(b) Resource contrast and rate ratio};
\end{scope}
\end{tikzpicture}}
\caption{Sufficient conditions for slow-diffuser selection. (a) Theorem B holds below \(M=1+1.128/\Theta\) for \(\Theta\le0.56\); Theorem C extends this band to all \(M\) on an interval with \(m\ge0\). The dash-dotted line is the limiting height \(\Theta=2/3\) of the nested-group construction (Remark~\ref{rem:3.7.2}). (b) For \(m>0\), write \(m_\sharp=\max m\) and \(m_\flat=\min m\). Theorem A(i) holds for every rate ratio when \(m_\sharp/m_\flat\le7/4\), and A(ii) holds when \(m_\sharp/m_\flat\le2\) and \(d_N/d_1\le20.9\). In (b), the vertical scale is logarithmic. The shading marks the displayed sufficient conditions.}
\label{fig:selection-regions}
\end{figure}
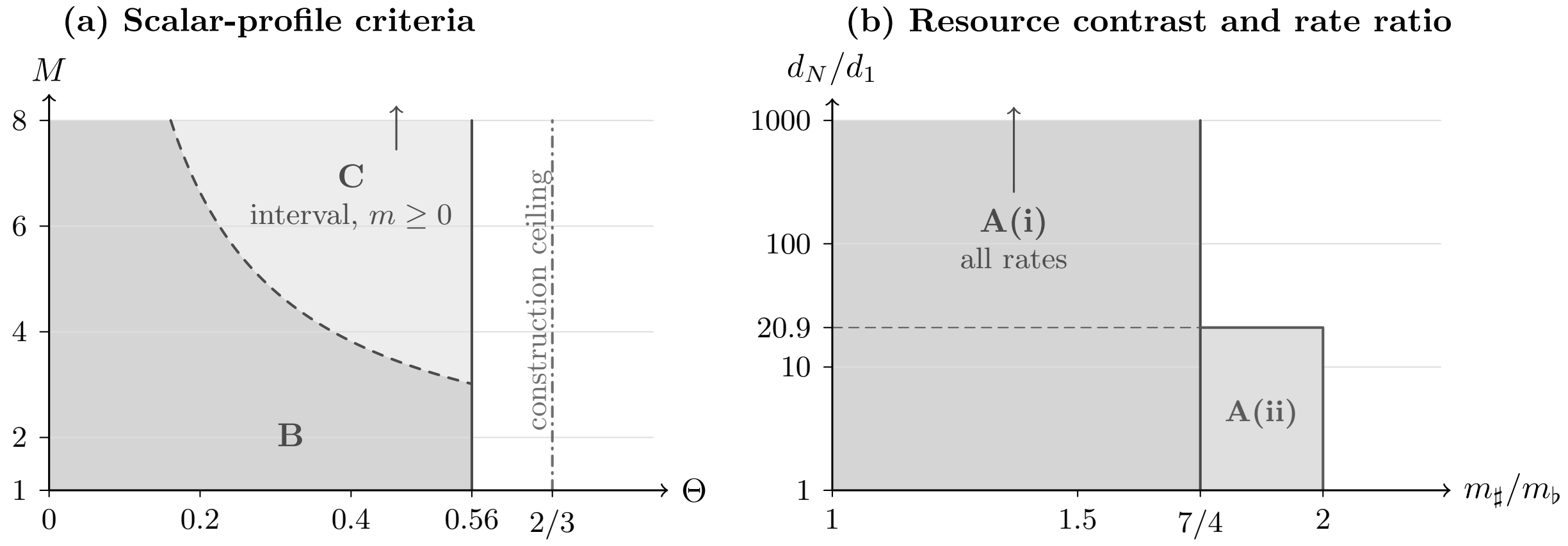

 Figure~\ref{fig:selection-regions} summarizes the sufficient conditions of Theorems A--C.

\par The difficulty is that total density does not satisfy a closed scalar equation. Two communities with the same total density can have different diffusive fluxes because their compositions differ. In the scalar entropy identity, this produces a mixed term with no definite sign. We control it in two ways: by comparing nested groups of species, and by taking a Laplace transform in the diffusion-rate excess. Both constructions recover a density estimate strong enough to prove selection.

\subsection{Organization and notation}\label{sec:1.2}
\par Section~\ref{sec:5} gives the ecological interpretation of the results, including what their hypotheses measure and which mechanisms the model excludes. Section~\ref{sec:2} reduces selection to a density estimate and motivates the two Lyapunov functionals. Section~\ref{sec:3} proves Theorems B and C, and Section~\ref{sec:4} proves Theorem A(ii). Section~\ref{sec:6} discusses examples, pairwise separation and limitations. The appendices contain the interval and polynomial bounds and a notation glossary.

\par\textbf{Spatial normalization.} For the proofs, set \(y=x/\sqrt{d_1}\), \(\widetilde\Omega=\Omega/\sqrt{d_1}\) and \(\widetilde d_i=d_i/d_1\). Transport the densities, \(m\) and \(\theta\) to \(\widetilde\Omega\) by composition with \(x=\sqrt{d_1}\,y\). The equations and no-flux conditions retain their form with the new rates, and the transport preserves spatial averages, \(\Theta\), \(M\) and the rate ratios. In Sections~\ref{sec:2}--\ref{sec:6} we drop the tildes, write \(x\) for the new coordinate and use \(d_1=1\).

\par\textbf{Notation.} For convenience, write \(g_\sharp=\max_{\overline\Omega}g\), \(g_\flat=\min_{\overline\Omega}g\), and \(\langle g\rangle=|\Omega|^{-1}\int_\Omega g\,dx\) for the spatial average. The inverse rate ratios are \(\lambda_i=d_1/d_i\), and the rate excesses are \(\rho_i=d_i/d_1-1\).

\par\textbf{Section-specific scalings.} In Section~\ref{sec:3} we additionally rescale to \(\theta_\flat=1/1.65\), and in Section~\ref{sec:4} to \(m_\sharp=1\). These rescalings change the density, time and space units together and leave \(d_i\), including \(d_1=1\), unchanged.

\section{Biological interpretation}\label{sec:5}
\par Model \eqref{eq:1.1} isolates a single ecological factor. The phenotypes have identical demography and resource use, the environment is constant in time, the habitat is closed, and individuals move by unconditional random diffusion. The phenotypes differ only in their dispersal rates, and selection arises only from the spatial heterogeneity of the resource. This section asks what the thresholds mean in a habitat, what they say beyond single-mutant invasion, and where the model ceases to describe observed dispersal. For broader reviews, see \cite{Ron07,Lou08,Cos14}.

\subsection{Forces acting on dispersal}\label{sec:5.1}
\par Several forces favor dispersal: kin competition \cite{HM77}, temporal variation of the environment \cite{MH92,HMP01}, and population fluctuations generated by local dynamics \cite{HMc96}. Spatial heterogeneity in a constant environment acts in the opposite direction. By \eqref{eq:1.2}, the resident equilibrium \(\theta\) attains its maximum at a point where \(m\ge\theta\) and its minimum at a point where \(m\le\theta\): dispersal leaves the resident below the carrying capacity in good habitat and above it in poor habitat. A rare phenotype that moves less spends more time where resources are left unused, and it can invade \cite{Has83,DHMP98}. Model \eqref{eq:1.1} excludes the other forces, so Theorems A--C describe the effect of spatial heterogeneity alone.

\subsection{From invasion to selection in communities}\label{sec:5.2}
\par The invasion advantage also arises for nonlocal dispersal kernels with a fixed dispersal spread \cite{HMMV03} and in patch models \cite{KLS06}; in a patch model with a sink, zero dispersal is evolutionarily stable \cite{CCL12}. This is an instance of the reduction principle of population genetics: at equilibrium, modifiers that lower rates of migration, mutation or recombination can be favored \cite{Kar82,FL86,Alt12,ALF17}. The community-level question is whether that invasion advantage predicts the fate of the whole mixture.

\par Natural populations usually contain many dispersal phenotypes at once, and mutation keeps adding new ones. Invasion of a rare mutant into a single resident is the basic step of adaptive dynamics \cite{DL96}. For mutants close to the resident, and away from evolutionarily singular strategies, a successful invader generically replaces the resident and inherits its attractor \cite{GGJP02}. For larger differences, or for several phenotypes, pairwise outcomes need not determine the outcome of competition: in the three-species Lotka--Volterra system of May and Leonard, each species excludes one of the others in pairwise competition, yet no species excludes the other two \cite{ML75}.

\par Theorems A--C give the community-level conclusion. Under their respective hypotheses, the slowest phenotype excludes every finite set of faster phenotypes from any initial composition in which all are present. Theorems A(i), B and C place no restriction on the spacing or ratio of the rates; Theorem A(ii) trades a rate-ratio bound for a larger range of resource contrasts. Within these conditions, spatial heterogeneity alone cannot maintain coexistence of phenotypes that differ only in dispersal. Coexistence or a dispersal polymorphism therefore requires further factors, such as evolutionary branching driven by local population dynamics \cite{DR97}, temporal variation \cite{HMP01}, or trade-offs between dispersal and competitive ability, which allow many species to coexist on a single resource \cite{Til94}. The continuum analogue for a trait-structured population is described in Section~\ref{sec:1} \cite{PS16,LL17,LLP23}.

\subsection{Biological reading of the hypotheses}\label{sec:5.3}
\par In \eqref{eq:1.1}, all competition coefficients equal one. The function \(m(x)\) gives the local intrinsic growth rate. Where \(m(x)>0\), it also gives the local carrying capacity. Regions where \(m(x)<0\) are sinks \cite{Pul88}. In Theorem A, \(\max m/\min m\) is the ratio of the carrying capacities of the best and the worst habitat. Part (i) shows that a ratio up to \(7/4\) suffices for every list of rates, including nearly equal rates, as produced by small mutations, and widely separated ones. Part (ii) allows a ratio up to \(2\) when the diffusion rates differ by at most a factor \(20.9\). Since the typical displacement over a time \(t\) scales like \(\sqrt{d_it}\), this corresponds to a factor of about \(4.6\) in dispersal distance.

\par Theorems B and C use the equilibrium density \(\theta\) of the slowest phenotype alone. The quantity \(\Theta=\log(\max\theta/\min\theta)\) measures how uneven that resident density is across the habitat. A rare competitor in this resident's environment has local per capita growth \(m-\theta\) before dispersal. Thus \(M-1=\max_{\overline\Omega}[(m-\theta)/\theta]\) measures the largest such growth rate relative to the local resident density. Where \(m>0\), the ratio \((m-\theta)/\theta\) is the resident's shortfall from local carrying capacity, divided by its density. Positive growth in a favorable patch does not by itself imply invasion across the habitat.

\par Theorem B requires \(\Theta\le0.56\) and \((M-1)\Theta<1.128\). A large local shortfall can therefore be tolerated when the resident profile varies little across the habitat. One simple sufficient case is that \(\max\theta/\min\theta\le e^{0.56}\approx1.75\) and \(\theta\ge m/3\) wherever \(m>0\). The one-third rule is not necessary, and neither bound marks a threshold for coexistence. The criterion does not directly bound the depth of sinks. On an interval with \(m\ge0\), Theorem C requires only \(\Theta\le0.56\).

\subsection{Selection does not maximize abundance}\label{sec:5.4}
\par For a single species with a nonconstant resource, dispersal raises the total equilibrium population above the total carrying capacity, and the total population is largest at an intermediate dispersal rate \cite{Lou06}; see also \cite{DNZ16,BHL16} and the experiments in \cite{ZLD15,ZKM17}. For fixed \(\Omega\) and \(m>0\), \(\theta_d\to m\) as \(d\to0\), so the total population of a slow disperser approaches the total carrying capacity. Hence the phenotype selected by Theorems A--C need not be the one that would sustain the largest total population. Slow dispersal lets a population track the resource distribution, and selection favors this matching rather than abundance. This agrees with the theory of conditional dispersal, in which strategies that produce an ideal free distribution are evolutionarily stable \cite{CCDP07,CCL10,CCL12}.

\subsection{Empirical patterns}\label{sec:5.5}
\par Reduced dispersal has been documented in persistent, spatially structured habitats. In wind-dispersed plants on inshore islands of British Columbia, older island populations of two of three species studied showed reduced dispersal potential compared with mainland and younger island populations, after only a few generations \cite{CO96}. In the weed \emph{Crepis sancta}, populations in small urban patches around trees produce a higher proportion of non-dispersing seeds than surrounding unfragmented populations, consistent with evolution over about 5--12 generations driven by the loss of dispersing seeds on the concrete matrix \cite{CCRC08}. In salt-marsh planthoppers, the proportion of flight-capable adults decreases as habitat persistence increases \cite{Den96}; see \cite{Cot17} for a review of dispersal evolution in fragmented landscapes. In these examples part of the selection comes from the cost of dispersal, which \eqref{eq:1.1} does not include. Theorems A--C show that spatial heterogeneity of the resource selects slower dispersal even without such costs, and in communities of many phenotypes. The opposite trend is observed at expanding range fronts \cite{PBWS06}, and theory predicts it in temporally variable habitats \cite{MH92}.

\subsection{Limitations}\label{sec:5.6}
\par The conclusions depend on the assumptions of \eqref{eq:1.1}. Directed movement towards better habitat can favor faster diffusion \cite{CCL06}, and with conditional dispersal the evolutionarily stable strategy changes \cite{LL14a,LL14b}. Temporal variation can favor faster dispersal or permit coexistence \cite{MH92,HMP01}; the large-diffusion results of \cite{LL24} include time-dependent resources. Lu et al.~\cite{LuEtAl26} found that the faster diffuser was excluded in their two-patch reaction--diffusion and stochastic Lotka--Volterra models but persisted at low abundance in their spatially explicit individual-based simulations. The phenotypes here are clonal; in sexual populations dispersal is controlled by modifier genes, the setting of the reduction principle \cite{Kar82,FL86,ALF17}. The habitat conditions of Theorems A--C are sufficient, and the conjecture in full generality remains open.

\section{From total density to selection}\label{sec:2}

All species experience the same per capita growth rate \(m-S\). When the total density \(S\) equals the equilibrium \(\theta\) of the slowest species, the principal growth rate of every faster species is negative. We first make this observation precise. We then use two ways of measuring composition to construct the Lyapunov functionals of Sections~\ref{sec:3} and \ref{sec:4}.

\subsection{The density estimate and the main obstructions}\label{sec:2.1}

We now use the spatial normalization of Section~\ref{sec:1.2}, so \(d_1=1\), \(\Delta\theta=\theta(\theta-m)\) and \(\rho_i=d_i-1\). Write \(h=\nabla\log\theta\) and \(W=\nabla\log(S/\theta)\). Summing \eqref{eq:1.1} gives
\[
 S_t=\Delta S+S(m-S)+\Delta J,\qquad J=\sum_i\rho_i u_i .
\]
To see how the excess diffusion term affects the scalar entropy \(E_0=\langle S-\theta\log S\rangle\), use \(\nabla(1-\theta/S)=(\theta/S)W\) and the Neumann boundary conditions to obtain
\[
\begin{aligned}
-\frac{d}{dt}E_0&=\langle(S-\theta)(S-m)\rangle
      +\langle\theta W\cdot(W+h)\rangle
      +\Big\langle\frac{\theta}{S}W\cdot\nabla J\Big\rangle\\
&=\langle(S-\theta)^2+\theta|W|^2-(S-\theta)h\cdot W\rangle
      +\Big\langle\frac{\theta}{S}W\cdot\nabla J\Big\rangle .
\end{aligned}
\]
Indeed, \(\Delta\theta=\theta(\theta-m)\) gives
\(\langle(S-\theta)(\theta-m)\rangle=\langle(S/\theta-1)\Delta\theta\rangle
=-\langle S h\cdot W\rangle\).

The last term in \(-\frac{d}{dt}E_0\) depends on the composition of the community. Each Lyapunov functional adds a correction to control this term, using part of the square \(\theta|W|^2\). Denote the coefficient remaining on this square by \(c=c(x,t)>0\), which may depend on the solution, and put
\begin{equation}
\mathcal B_c=\bigl\langle(S-\theta)^2+c\theta|W|^2-(S-\theta)h\cdot W\bigr\rangle .
\label{eq:2.1}
\end{equation}
The mixed term involving \(h\) occurs even if \(u_2=\cdots=u_N=0\) identically. To absorb it we prove the \emph{density inequality}
\begin{equation}
\mathcal B_c\ge c_1\bigl\langle(S-\theta)^2+\theta|W|^2\bigr\rangle,\qquad c_1>0,
\label{eq:2.2}
\end{equation}
uniformly in time. If a functional bounded below dissipates at least a fixed positive multiple of \(\mathcal B_c\), integration of \eqref{eq:2.2} gives the hypothesis of the following proposition.

\begin{statement}\textup{\stmthead{Proposition}{prop:2.1}} (convergence from the density). Assume (H). If along a solution
\begin{equation}
\int_1^\infty\langle(S-\theta)^2\rangle\,dt<\infty,
\label{eq:2.3}
\end{equation}
then \(u_1\to\theta\) and \(u_i\to0\) for \(i\ge2\), uniformly on \(\overline\Omega\). In particular, if \eqref{eq:2.3} holds along every solution, then (S) holds.
\end{statement}

\emph{Proof.} Given \(t_k\to\infty\), parabolic estimates yield a subsequence of \(u(\cdot,t_k+\cdot)\) converging locally uniformly in time and uniformly in space to a bounded entire solution \(u^\infty\). For each \(T>0\), the integral in \eqref{eq:2.3} over \([t_k-T,t_k+T]\) tends to zero. Thus \(S^\infty\equiv\theta\) on \([-T,T]\), and hence for all time.

Each component now solves \(\partial_tu_i^\infty=L_i u_i^\infty\) on the whole time axis, where \(L_i=d_i\Delta+m-\theta\) with Neumann conditions. Write
\begin{equation}
\mu_i=\inf_{\varphi\in H^1(\Omega)\setminus\{0\}}
\frac{\langle d_i|\nabla\varphi|^2-(m-\theta)\varphi^2\rangle}{\langle\varphi^2\rangle}
\label{eq:2.4}
\end{equation}
for the principal eigenvalue of \(-L_i\) \cite[Section~1.3]{LL22}. Since \(L_1\theta=0\), integration by parts gives
\[
\langle d_i|\nabla\varphi|^2-(m-\theta)\varphi^2\rangle
=\langle\theta^2|\nabla(\varphi/\theta)|^2\rangle+(d_i-1)\langle|\nabla\varphi|^2\rangle .
\]
Thus \(\mu_1=0\). For \(i>1\) the two squares cannot both vanish at a nonzero minimizer, since \(\theta\) is nonconstant. Hence \(\mu_i>0\). For these species and \(s<t\), the energy estimate gives
\[
\langle(u_i^\infty(t))^2\rangle\le e^{-2\mu_i(t-s)}\langle(u_i^\infty(s))^2\rangle .
\]
Letting \(s\to-\infty\) gives \(u_i^\infty=0\) for \(i>1\), so \(u_1^\infty=\theta\). Every sequence has a subsequence with this limit, proving the assertion. See also \cite[Prop.~6.1]{CL21}. \(\square\)

\subsection{Nested groups and the weight of a rare species}\label{sec:2.2}

To construct the corrections to \(E_0\), write \eqref{eq:1.1} in the form (recalling $L_i = d_i\Delta  + m-\theta$)
\[
 \partial_t u_i=L_i u_i+(\theta-S)u_i .
\]
The additional per capita growth rate \(\theta-S\) is common to all species. It cancels from the evolution of a ratio of population sums with time-independent weights. We shall use such ratios to measure composition. To decide how to weight them we return to the linear equations in the proof of Proposition~\ref{prop:2.1}.

\paragraph{A weighted population size.}
Let \(b_i\ge0\) solve \(\partial_t b_i=L_i b_i\) with Neumann conditions. For \(i>1\), the choice \(\lambda_i=1/d_i\) gives
\[
 \frac{L_i(\theta^{\lambda_i})}{\theta^{\lambda_i}}
 =d_i\lambda_i\frac{\Delta\theta}{\theta}
   +m-\theta+d_i\lambda_i(\lambda_i-1)|h|^2
 =-(1-\lambda_i)|h|^2 .
\]
Self-adjointness therefore yields
\[
 -\frac{d}{dt}\langle\theta^{\lambda_i}b_i\rangle
 =(1-\lambda_i)\langle\theta^{\lambda_i}b_i|h|^2\rangle \ge 0.
\]
The decay of the weighted population is thus determined by the slope of the resident profile. The factor \(1-\lambda_i\) lies in \((0,1)\) however fast the invader diffuses.
Our weight \(\theta^{\lambda_2}\) parallels the weight \(\psi^{\lambda_2}\) in the two-species energy of Qi and Wang \cite[Section~3.1]{QW26}, since \(\psi^{1+\lambda_2}v_2=\psi^{\lambda_2}u_2\) for their reference profile \(\psi\) and \(v_2=u_2/\psi\).

\paragraph{Matching the first variation.}
Order the species from slowest to fastest and form \(U_j=\sum_{i\le j}w_i u_i\) with \(w_1=1\) and \(w_i\ge1\), as in the choice made in Section~\ref{sec:3.1}. Each group contains species 1, so all \(U_j\) equal \(\theta\) at the resident equilibrium. For spatial coefficients \(f_j\) satisfying \(\sum_jf_j=\theta\), put
\[
 E=E_0+\Big\langle\sum_j f_j\log\frac{S}{U_j}\Big\rangle
   =\Big\langle S-\sum_j f_j\log U_j\Big\rangle .
\]
Adding a small amount of species \(i>1\) changes exactly the groups with \(j\ge i\). Thus, writing \(F_i=\sum_{j\ge i}f_j\), the derivative of the integrand with respect to \(u_i\) at the resident equilibrium is
\[
 1-\frac{w_iF_i}{\theta}.
\]
We ask that this derivative be proportional to the weight \(\theta^{\lambda_i}\) found above. With \(\omega=\log(\theta/\theta_\flat)\), this amounts to
\[
 1-\frac{w_iF_i}{\theta}=C_i e^{\lambda_i\omega},
 \qquad\text{whence}\qquad
 \partial_\omega(w_iF_i)=(1+\lambda_i)w_iF_i-\lambda_i\theta .
\]
This is \eqref{eq:3.2.7} for the tail sums \(F_i\), \(i>1\). Matching the first variation determines the product \(w_iF_i\) up to \(C_i\). Section~\ref{sec:3.1} chooses \(C_i=(1-T\lambda_i)/(1+\lambda_i)\) with \(T=0.65\), and uses the freedom in the weights \(w_i\) to control the nonlinear terms. The above argument is independent of the number and spacing of the rates.

\subsection{Exponential mixtures and the excess diffusive flux}\label{sec:2.3}

The second construction starts from the mixed term \(\langle(\theta/S)W\cdot\nabla J\rangle\) in Section~\ref{sec:2.1}. We seek a positive square in \(\nabla J\) to absorb it. The equation for \(J=\sum_i\rho_i u_i\) involves the second moment \(\sum_i\rho_i^2u_i\), whose equation in turn involves the third. A Laplace transform in the rate excess \(\rho\) encodes these moments in one function: multiplication by \(\rho\) becomes \(-\partial_\sigma\).

\paragraph{Where the gradient square comes from.}
For the linear equations \(\partial_t b_i=L_i b_i\), put
\[
 B(\sigma)=\sum_i\rho_i e^{-\sigma\rho_i}b_i,\qquad \sigma\ge0 .
\]
Thus \(B\) is the Laplace transform of the discrete measure on rate excesses
\(\sum_i\rho_i b_i\,\delta_{\rho_i}\). In particular, \(B(0)\) is the linear counterpart of \(J\). For \(\sigma>0\), \(B(\sigma)\) is an exponentially tilted sum. When \(\sum_i e^{-\sigma\rho_i}b_i>0\), dividing \(B(\sigma)\) by this sum gives the tilted mean rate excess. Differentiating the exponential weight gives
\[
 \partial_t B(\sigma)=L_1 B(\sigma)-\Delta\partial_\sigma B(\sigma) .
\]
Multiply by \(B(\sigma)\), average in space and use the identity following \eqref{eq:2.4} with \(i=1\). This gives
\[
 \frac12\frac{d}{dt}\langle B(\sigma)^2\rangle
 =-\langle\theta^2|\nabla(B(\sigma)/\theta)|^2\rangle
   +\frac12\partial_\sigma\langle|\nabla B(\sigma)|^2\rangle .
\]
The resident species has \(\rho_1=0\), so only faster species contribute to \(B(\sigma)\) and every term decays exponentially in \(\sigma\). Integration gives
\[
 -\frac{d}{dt}\left(\frac12\int_0^\infty\langle B(\sigma)^2\rangle\,d\sigma\right)
 =\frac12\langle|\nabla B(0)|^2\rangle
 +\int_0^\infty\langle\theta^2|\nabla(B(\sigma)/\theta)|^2\rangle\,d\sigma .
\]
The boundary term at \(\sigma=0\) gives the squared gradient of the excess flux for the linearized populations.

\paragraph{Matching the quadratic term.}
For the full system, divide the weighted sum of excesses by the corresponding population sum. Put
\[
 U(\sigma)=\frac1\theta\sum_i e^{-\sigma\rho_i}u_i,\qquad
 M(\sigma)=-\partial_\sigma\log U(\sigma)
 =\frac{\sum_i\rho_i e^{-\sigma\rho_i}u_i}{\sum_i e^{-\sigma\rho_i}u_i}.
\]
Then \(U(0)=S/\theta\) and \(M(0)=J/S\).

Abel summation relates the mixtures to the nested groups. For the nondecreasing weights of Section~\ref{sec:3.1}, set \(a_i=e^{-\sigma\rho_i}/w_i\), \(a_{N+1}=0\). Then
\[
 \theta U(\sigma)=\sum_{i=1}^N(a_i-a_{i+1})U_i,\qquad
 a_i-a_{i+1}\ge0,\qquad \sum_{i=1}^N(a_i-a_{i+1})=1.
\]
At \(\sigma=0\) this convex combination equals \(S\), and as \(\sigma\to\infty\) it tends to \(U_1=u_1\).

At the resident equilibrium the numerator of \(M\) vanishes and the denominator equals \(\theta\). Thus at a fixed time, along \(u=(\theta,0,\ldots,0)+\varepsilon b\), we have uniformly for \(\sigma\ge0\)
\[
 \theta M(\sigma)=\varepsilon B(\sigma)+O(\varepsilon^2 e^{-\rho_2\sigma}).
\]
Set \(\beta=\theta/m_\sharp\) and use the Volterra entropy \(g(s)=s-\log(1+s)\). Then
\[
 m_\sharp^2\int_0^\infty\langle g(\beta M)\rangle\,d\sigma
 =\frac{\varepsilon^2}{2}\int_0^\infty\langle B(\sigma)^2\rangle\,d\sigma
    +o(\varepsilon^2).
\]
Section~\ref{sec:4.2} uses the same \(g\). The nonlinear correction has the same quadratic term at the resident as the linear energy. This motivates the mixture and the endpoint square, without requiring a new choice of entropy.

\subsection{Returning to the density estimate}\label{sec:2.4}

In the heterogeneous habitat of Theorem A(ii), Section~\ref{sec:4} takes, up to an additive constant,
\[
 \mathcal H=c_0m_\sharp E_0+
 m_\sharp^2\int_0^\infty\langle g(\beta M)\rangle\,d\sigma,\qquad c_0=199/200.
\]

Why choose \(c_0\) slightly below one? In \eqref{eq:4.3.4}, \(c_0=1\) gives \(c=1-1/(2\beta)\), which vanishes at \(\beta=1/2\). Decreasing \(c_0\) by \(\delta\) gains \(\delta/(2\beta)\) at a cost of order \(\delta^2\) for bounded \(M(0)\).

Under the respective hypotheses of Sections~\ref{sec:3} and \ref{sec:4} we obtain
\[
 -\frac{d}{dt}E\ge\mathcal B_\eta,\quad \eta=0.282,\qquad
 -\frac{d}{dt}\mathcal{H}\ge c_0m_\sharp\mathcal B_c,\quad c\ge\eta(\omega)>0 .
\]
For the constant coefficient in Section~\ref{sec:3}, a slope estimate on an interval gives \eqref{eq:2.2} for Theorem C. In general domains,  a vector field constructed by solving a Hamilton--Jacobi equation gives \eqref{eq:2.2} under the product condition of Theorem B, with \(1.128=4\eta\). In Section~\ref{sec:4} we use \(\mathcal B_c\ge\mathcal B_{\eta(\omega)}\) and apply the same argument with a variable coefficient for Theorem A(ii). In each case the functional is bounded below, so Proposition~\ref{prop:2.1} concludes the proof.

Entropies of the form \(\langle u-\theta\log u\rangle\) are classical in Lotka--Volterra systems \cite{Goh77}. For heterogeneous competition-diffusion systems see \cite{NSW20,QW26}. Brown \cite{Bro83} used contracting rectangles to study decay to uniform states. For the reduction of entropy dissipation to pointwise inequalities by integration by parts see \cite{JM06}, and for a computer-assisted application using Bernstein bounds see \cite{HJ26}. A survey of computer-assisted proofs in PDE is given in \cite{GS19}.

\section{The nested-group Lyapunov functional}\label{sec:3}
\par Throughout this section we assume (H) and \(\Theta\le0.56\). We rescale to \(\theta_\flat=1/1.65\) without changing the diffusion rates. The other hypotheses of Theorems B and C enter only in the density estimates.

\subsection{Construction of the functional}\label{sec:3.1}
\par The rescaling \(y=\sqrt{k}\,x\), \(\tau=kt\), \(\widetilde u_i(y,\tau)=u_i(x,t)/k\), \(\widetilde m(y)=m(x)/k\), \(\widetilde\theta(y)=\theta(x)/k\), leaves the diffusion rates and the hypotheses and conclusions of Theorems B and C invariant. Take \(k=1.65\,\theta_\flat\) in the original units of this section and drop the tildes. In the new units \(\theta_\flat=(1+T)^{-1}\) with \(T=0.65\).

\paragraph{Step 1. Match the rare-species weight.}
With \(\lambda_i=1/d_i\), write
\begin{equation}
\omega=\log(\theta/\theta_\flat)\in[0,\Theta],\qquad
\theta=\frac{e^\omega}{1+T}.
\label{eq:3.1.1}
\end{equation}
Write the weights in terms of an exponent \(r(\omega)\), to be fixed below:
\begin{equation}
w_\lambda=e^{r(1-\lambda)},\qquad w_i=w_{\lambda_i},\qquad w_1=1.
\label{eq:3.1.2}
\end{equation}
Define the nested groups and coefficient tails by
\begin{equation}
U_i=\sum_{l\le i}w_lu_l,
\label{eq:3.1.3}
\end{equation}
\begin{equation}
\begin{gathered}
F_1=\theta,\qquad F_i=F(\lambda_i,\omega)\ (2\le i\le N),\qquad F_{N+1}=0,\\
f_i=F_i-F_{i+1},\qquad F_i=\sum_{j\ge i}f_j.
\end{gathered}
\label{eq:3.1.4}
\end{equation}
With these choices consider
\begin{equation}
E(t)=\Bigl\langle S-\sum_{i=1}^N f_i\log U_i\Bigr\rangle.
\label{eq:3.1.5}
\end{equation}
Abel summation gives
\begin{equation}
E=\langle S-\theta\log S\rangle-\langle\theta\log(U_N/S)\rangle
+\sum_{i<N}\langle(\theta-F_{i+1})\log(U_{i+1}/U_i)\rangle.
\label{eq:3.1.6}
\end{equation}
The condition \(F_1=\theta\) gives the common reaction coefficient \(\sum_i f_i=\theta\). All groups contain \(u_1\), so their logarithms remain finite at the positive resident equilibrium.

The first variation computed in Section~\ref{sec:2.2} is \(1-w_iF_i/\theta\).
Match it to \(e^{\lambda_i\omega}\) by prescribing the tail product for \(0<\lambda\le1\):
\[
1-\frac{w_\lambda F}{\theta}=\frac{1-T\lambda}{1+\lambda}e^{\lambda\omega}.
\]
Differentiating the match gives the identity
\begin{equation}
(w_\lambda F)'=(1+\lambda)w_\lambda F-\lambda\theta,
\label{eq:3.2.7}
\end{equation}
where primes denote \(\omega\)-derivatives. This identity extends to \(\lambda=0\).
Equivalently, the matched tail and its scaled form are
\begin{equation}
F=\frac{\theta}{(1+\lambda)w_\lambda}\Bigl[1+\lambda+(T\lambda-1)e^{\lambda\omega}\Bigr],
\qquad H=\frac{1+\lambda}{\lambda}F.
\label{eq:3.2.9}
\end{equation}
The expression for \(F\) has initial value \(F(\lambda,0)=\lambda/(1+\lambda)\) when \(r(0)=0\). The scaled tail \(H\) extends continuously to \(\lambda=0\), with \(H(\lambda,0)=1\) and
\[
H(0,\omega)=\theta e^{-r}(1+T-\omega).
\]
Impose \(H(0,\omega)=1\) to determine the exponent:
\begin{equation}
r=\omega+\log\frac{1+T-\omega}{1+T},\qquad
e^r=\theta(1+T-\omega),\qquad p=\frac{T-\omega}{1+T-\omega}.
\label{eq:3.2.10}
\end{equation}
The endpoint normalization supplies the fixed square \(\tfrac12|W_N|^2\) in \eqref{eq:3.3.7}.
Since \(9/109\le p\le13/33\), integration gives \(0\le r\le(13/33)\omega\le0.221\). Thus \(1=w_1\le\cdots\le w_N\le e^r\) and \(S\le U_N\le e^rS\).
With the discrete tails in \eqref{eq:3.1.4}, we have \(H_1=2\theta\) and \(H_i=H(\lambda_i)\) for \(i\ge2\). The resident tail \(F_1=\theta\) also satisfies \eqref{eq:3.2.7} at \(\lambda=1\), with \(F_1(0)=1/(1+T)\). The continuous tail has \(F(1,0)=1/2\).

\subsection{The dissipation identity}\label{sec:3.2}
\begin{boxclaim}\textbf{Goal.} The matched tails give
\begin{equation}
\boxed{-\frac{d}{dt}E=\langle(S-\theta)^2\rangle+
\langle Q+h\cdot\mathcal L-(S-\theta)h\cdot W\rangle.}
\label{eq:3.2.1}
\end{equation}
Here \(Q\) is a nonnegative quadratic form and \(h\cdot\mathcal L\) is the composition cross term.\end{boxclaim}

\paragraph{Step 2. Extract the density square and its cross term.}
Write \(p=r'\), with primes denoting \(\omega\)-derivatives, and set
\begin{equation}
q_i=\frac{\sum_{l\le i}w_l\nabla u_l}{U_i},\qquad W_i=q_i-h,\qquad
h=\nabla\log\theta,\qquad W=\nabla\log(S/\theta).
\label{eq:3.2.2}
\end{equation}
Differentiation gives
\[
\begin{aligned}
-\frac{d}{dt}E&=-\langle\partial_t S\rangle+\sum_j\left\langle f_j\frac{\partial_t U_j}{U_j}\right\rangle,\\
\partial_t U_j&=(m-S)U_j+\sum_{l\le j}d_lw_l\Delta u_l,\qquad
\partial_t S=(m-S)S+\sum_l d_l\Delta u_l .
\end{aligned}
\]
Using \(\sum_j f_j=\theta\), \(\Delta\theta=\theta(\theta-m)\) and the no-flux condition, the reaction part is
\[
\begin{aligned}
-\langle\partial_t S\rangle+\sum_j\langle f_j(m-S)\rangle
&=\langle(m-S)(\theta-S)\rangle\\
 &=\langle(S-\theta)^2\rangle+\langle(S/\theta-1)\Delta\theta\rangle\\
 &=\langle(S-\theta)^2\rangle-\langle S h\cdot W\rangle\\
 &=\langle(S-\theta)^2\rangle+
 \langle-(S-\theta)h\cdot W-\theta h\cdot\nabla\log S+\theta|h|^2\rangle .
\end{aligned}
\]
The scalar cross term \(-(S-\theta)h\cdot W\) is controlled by the density estimates in §§\ref{sec:3.5}--\ref{sec:3.6}.

\paragraph{Step 3. Differentiate diffusion and expose its rate gaps.}
Define
\begin{equation}
P_j=\frac{\sum_{l\le j}(1-\lambda_l)w_lu_l}{U_j},\qquad
P=P_N,\qquad \nabla\log U_j=q_j+pP_jh .
\label{eq:3.2.3}
\end{equation}
The spatial average of the diffusion of \(S\) vanishes by the Neumann condition. Integrating the diffusion of \(U_j\) by parts gives
\[
\begin{aligned}
(-\frac{d}{dt}E)_{\mathrm{diffusion}}
&=\sum_{j=1}^N\sum_{l\le j}d_l\left\langle\frac{f_jw_l}{U_j}\Delta u_l\right\rangle\\
&=-\sum_{j=1}^N\sum_{l\le j}d_l\left\langle\nabla(f_jw_l/U_j)\cdot\nabla u_l\right\rangle.
\end{aligned}
\]
Expanding the integrand,
\[
-d_l\nabla(f_jw_l/U_j)\cdot\nabla u_l
=\frac{d_lw_l\nabla u_l}{U_j}\cdot
 \bigl[f_jq_j-f_j'h-pf_j((1-\lambda_l)-P_j)h\bigr].
\]
Using \(w_l\nabla u_l=U_lq_l-U_{l-1}q_{l-1}\) with \(U_0q_0=0\), we obtain the flux
\[
\frac{\sum_{l\le j}d_lw_l\nabla u_l}{U_j}
=d_jq_j-\sum_{i<j}(d_{i+1}-d_i)\frac{U_i}{U_j}q_i .
\]
Since \(d_l(1-\lambda_l)=d_l-1\), we obtain
\[
(-\frac{d}{dt}E)_{\mathrm{diffusion}}=\left\langle G+h\cdot\left[\mathcal T+
 p\sum_j f_jP_j\,\frac{\sum_{l\le j}d_lw_l\nabla u_l}{U_j}\right]\right\rangle,
\]
where $G$ gathers the quadratic terms in $q_i$
\[
\begin{aligned}
G&=\sum_j d_jf_j|q_j|^2
 -\sum_{i<j}(d_{i+1}-d_i)f_j\frac{U_i}{U_j}\,q_i\cdot q_j,\\
\mathcal T&=-\sum_j(f_j'+pf_j)\frac{\sum_{l\le j}d_lw_l\nabla u_l}{U_j}
 +p\sum_j f_jq_j .
\end{aligned}
\]
The pair identity
\[
-2\frac{U_i}{U_j}q_i\cdot q_j
=\frac{U_i}{U_j}|q_i-q_j|^2
 +\left(1-\frac{U_i}{U_j}\right)(|q_i|^2+|q_j|^2)-|q_i|^2-|q_j|^2
\]
leaves the diagonal coefficient \(2d_if_i-(d_i-1)f_i-(d_{i+1}-d_i)F_{i+1}=D_i\), with the last term absent for \(i=N\). Consequently,
\[
2G=\sum_iD_i|q_i|^2+\sum_{i<j}(d_{i+1}-d_i)f_j
 \left[\frac{U_i}{U_j}|q_i-q_j|^2+
 \left(1-\frac{U_i}{U_j}\right)(|q_i|^2+|q_j|^2)\right].
\]
The diagonal coefficients are
\begin{equation}
D_i=H_i-H_{i+1},\qquad H_i=(1+d_i)F_i,\qquad H_{N+1}=0.
\label{eq:3.2.4}
\end{equation}
We have not yet used the signs of the \(D_i\). The coefficients telescope: \(\sum_iD_i=H_1=2\theta\).

\paragraph{Step 4. Center the diagonal squares.}
At the resident equilibrium \(q_i=h\) and \(U_i=\theta\), so the pair terms vanish and \(G=\theta|h|^2\). To obtain a quadratic form that vanishes at this equilibrium, it is natural to center the diagonal squares by replacing \(|q_i|^2\) with \(|q_i-h|^2\). Using \(\sum_iD_i=2\theta\) gives
\begin{equation}
\begin{aligned}
G&=Q+h\cdot\sum_iD_iq_i-\theta|h|^2,\\
2Q&=\sum_iD_i|W_i|^2+\sum_{i<j}(d_{i+1}-d_i)f_j
 \left[\frac{U_i}{U_j}|q_i-q_j|^2+
  \left(1-\frac{U_i}{U_j}\right)(|q_i|^2+|q_j|^2)\right],
\end{aligned}
\label{eq:3.2.5}
\end{equation}
where $W_i = q_i -h$. Combining the reaction and diffusion terms leaves the mixed contribution
\(h\cdot(\mathcal T-\theta\nabla\log S+\sum_iD_iq_i)\), in addition to the scalar cross term and the term involving \(p f_jP_j\).

\paragraph{Step 5. Check the matching in the nonlinear identity.}
Write \(U_i/U_j=1-(1-U_i/U_j)\) in the flux and sum over the tails. Abel summation yields
\[
\begin{aligned}
\mathcal T
={}&-\theta q_1-\sum_{k=2}^N [d_kF_k'+(d_k-1)pF_k](q_k-q_{k-1})\\
&-\sum_{i<j}(d_{i+1}-d_i)(f_j'+pf_j)(1-U_i/U_j)q_i .
\end{aligned}
\]
Since \(\sum_iD_iq_i=2\theta q_1+\sum_{k\ge2}H_k(q_k-q_{k-1})\), we obtain
\begin{equation}
\begin{aligned}
&\mathcal T-\theta\nabla\log S+\sum_iD_iq_i\\
&=\sum_{k=2}^N\bigl[H_k-\theta/w_k-d_kF_k'-(d_k-1)pF_k\bigr](q_k-q_{k-1})\\
&\quad+K_{\rm rec}-\sum_{i<j}(d_{i+1}-d_i)(f_j'+pf_j)(1-U_i/U_j)q_i ,
\end{aligned}
\label{eq:3.2.6}
\end{equation}
where \(K_{\rm rec}=\theta[q_1+\sum_{k\ge2}(q_k-q_{k-1})/w_k-\nabla\log S]\).
The reconstruction remainder \(K_{\rm rec}\) is independent of \(F\) and vanishes at the resident equilibrium, as shown in Step 6. The last sum, involving the shares \(1-U_i/U_j\), is grouped with the remaining mixed diffusion terms in Step 7. The coefficient in the square bracket vanishes:
\[
\begin{aligned}
&H_k-\theta/w_k-d_kF_k'-(d_k-1)pF_k\\
&\qquad=\frac{d_k\theta}{w_k}
 \left[
 \partial_\omega\left(1-\frac{w_kF_k}{\theta}\right)
 -\lambda_k\left(1-\frac{w_kF_k}{\theta}\right)
 \right]=0,\qquad k\ge2 .
\end{aligned}
\]
Here we used \(w_k'=p(1-\lambda_k)w_k\) and \(d_k\lambda_k=1\); the last equality is the matching \eqref{eq:3.2.7} in Section~\ref{sec:3.1}.

\paragraph{Step 6. Reconstruct the total density gradient.}
Set
\begin{equation}
\gamma_i=1/w_i-1/w_{i+1}\ (i<N),\qquad \gamma_N=1/w_N,\qquad \sum_i\gamma_i=1.
\label{eq:3.2.8}
\end{equation}
Abel summation of \(u_i=(U_i-U_{i-1})/w_i\) and \(w_i\nabla u_i=U_iq_i-U_{i-1}q_{i-1}\) gives
\[
S=\sum_i\gamma_iU_i,\qquad \nabla S=\sum_i\gamma_i U_iq_i,\qquad
K_{\rm rec}=\theta\sum_i\gamma_i(1-U_i/S)W_i.
\]
Here \(\sum_i\gamma_iq_i=q_1+\sum_{k\ge2}(q_k-q_{k-1})/w_k\). The reconstruction remainder vanishes at the positive resident.

\paragraph{Step 7. Assemble the exact dissipation.}
The flux formula and \(d_if_i=D_i-f_i+(d_{i+1}-d_i)F_{i+1}\) give
\[
\begin{aligned}
\sum_j f_jP_j\frac{\sum_{l\le j}d_l w_l\nabla u_l}{U_j}
&=\sum_i(D_i-f_i)P_iq_i\\
&\quad+\sum_{i<j}(d_{i+1}-d_i) f_j(P_i-(U_i/U_j)P_j)q_i ,
\end{aligned}
\]
where the last tail term in the diagonal identity is zero for \(i=N\). Combining the share terms in \eqref{eq:3.2.6} with this expression yields
\begin{equation}
\begin{aligned}
\mathcal L={}&K_{\rm rec}+p\sum_i(D_i-f_i)P_iq_i\\
&-\sum_{i<j}(d_{i+1}-d_i)
 \left[f_j'(1-U_i/U_j)+pf_j\bigl((1-P_i)-(U_i/U_j)(1-P_j)\bigr)\right]q_i .
\end{aligned}
\label{eq:3.2.11}
\end{equation}
This proves \eqref{eq:3.2.1}.

\paragraph{Step 8. Prove the signs and take the first lower bound.}
Integration by parts in \eqref{eq:3.2.9} gives
\begin{equation}
H(\lambda,\omega)=e^{\lambda r}\left[1+\frac{\lambda}{1+T-\omega}
 \int_0^\omega(T-s)e^{\lambda(\omega-s)}\,ds\right],
\qquad F=\frac{\lambda H}{1+\lambda}.
\label{eq:3.2.12}
\end{equation}
Hence \(H>0\), \(H_\lambda\ge0\), \(H_\lambda(\lambda,0)=0\) and \(F_\lambda>0\). Also \(2\theta-H(1)=\theta(1-T)e^\omega>0\), so \(f_i>0\) and \(D_i\ge0\), with \(D_1,D_N>0\).
Separate the two share-weighted terms in \(2Q\):
\begin{equation}
\begin{aligned}
Q_{\rm slow}&=\tfrac12\sum_{i<j}(d_{i+1}-d_i)f_j(1-U_i/U_j)|q_i|^2,\\
Q_{\rm fast}&=\tfrac12\sum_{i<j}(d_{i+1}-d_i)f_j(1-U_i/U_j)|q_j|^2 .
\end{aligned}
\label{eq:3.2.13}
\end{equation}
Dropping the pair squares in \eqref{eq:3.2.5} gives
\begin{equation}
Q\ge\tfrac12\sum_iD_i|W_i|^2+Q_{\rm slow}+Q_{\rm fast}.
\label{eq:3.2.14}
\end{equation}
In \eqref{eq:3.1.6}, the second term is bounded since \(0\le\log(U_N/S)\le r\). Each summand of the last term is a nonnegative invasion penalty since \(\theta-F_{i+1}=\sum_{j\le i}f_j>0\), and vanishes when the corresponding faster species is absent. Hence \(E\) is bounded below.

\subsection{The composition inequality}\label{sec:3.3}
\par We reserve \(\eta\theta|W|^2\), with \(\eta=0.282\) in the final estimate, to absorb the scalar cross term in §\ref{sec:3.6}.
\begin{boxclaim}\textbf{Goal}. At every point and time,
\begin{equation}
Q+h\cdot\mathcal L\ \ge\ \eta\,\theta|W|^2+\delta_\flat\,P|h|^2,\qquad \delta_\flat=10^{-4}.
\label{eq:3.3.1}
\end{equation}\end{boxclaim}
\par The proof proceeds in three steps, using the increments \(\delta_k,M_k\) of \eqref{eq:3.3.2}  and the terms \(I_i,\widehat I_i\) defined in \eqref{eq:3.3.7}--\eqref{eq:3.3.10b}.
\[
\begin{aligned}
Q+h\cdot\mathcal L&\ge pP|h|^2+\sum_{i=1}^4I_i &&\text{(Lemma~\ref{lem:3.3.1})},\\
I_i&\ge |h|^2\sum_{k=2}^N\delta_k\widehat I_i(\lambda_k,M_k)
+\mathbf 1_{\{i=4\}}\eta\theta|W|^2 &&\text{(Lemma~\ref{lem:3.3.2})},\\
p+\sum_{i=1}^4\widehat I_i(L,M)&\ge\delta_\flat &&\text{(Lemma~\ref{lem:3.3.3})}.
\end{aligned}
\]
The slower-group square in \(I_1\) absorbs mixed terms at a cost, \(I_2\) provides the faster-group gain, and \(I_3\) bounds a cost of the spatial weights. In \(I_4\) we set aside \(\eta\theta|W|^2\) for the density estimate and bound the remaining loss by a multiple of \(P^2|h|^2\). The interval check certifies the net bound after this reserve, not the sign of each term: it checks \(M=0,1-L\), and concavity gives the bound in between. Summing the increments gives \eqref{eq:3.3.1}.

\subsubsection{Increments of the fast fraction}\label{sec:3.3.1}
For \(2\le k\le N\), set
\begin{equation}
\begin{gathered}
\pi_k=\frac{w_k u_k}{U_k}=1-\frac{U_{k-1}}{U_k},\qquad
\delta_k=P_k-P_{k-1}=\pi_k(1-\lambda_k-P_{k-1})\ge0,\\
M_k=\tfrac12(P_{k-1}+P_k)\in[0,1-\lambda_k].
\end{gathered}
\label{eq:3.3.2}
\end{equation}
These follow from \(P_k=(1-\pi_k)P_{k-1}+\pi_k(1-\lambda_k)\) and \(0\le P_{k-1}\le1-\lambda_k\). Since \(P_1=0\), telescoping gives
\[
\sum_{k=2}^N\delta_k=P,\qquad \sum_{k=2}^N2M_k\delta_k=P^2.
\]

\subsubsection{The integral representation}\label{sec:3.3.2}
\par At fixed \(\omega\), put \(\lambda_{N+1}=0\), \(H_\lambda=\partial_\lambda H\) and \(f=\partial_\lambda F\). The fundamental theorem of calculus gives
\begin{equation}
\begin{gathered}
D_i=\int_{\lambda_{i+1}}^{\lambda_i}\!H_\lambda\,d\lambda+\mathbf 1_{\{i=1\}}\bigl(2\theta-H(1)\bigr)+\mathbf 1_{\{i=N\}},\\
f_i=\int_{\lambda_{i+1}}^{\lambda_i}\!f\,d\lambda+\mathbf 1_{\{i=1\}}\bigl(\theta-F(1)\bigr),\\
\gamma_i=\int_{\lambda_{i+1}}^{\lambda_i}\!\partial_\lambda(1/w_\lambda)\,d\lambda+\mathbf 1_{\{i=N\}}/w_0 .
\end{gathered}
\label{eq:3.3.3}
\end{equation}
At \(i=1\), the resident tail is fixed separately; at \(i=N\), the lower endpoint values are \(H(0)=1\), \(F(0)=0\) and \(1/w_0=e^{-r}\). On \((\lambda_{i+1},\lambda_i]\) put
\begin{equation}
q_\lambda=q_i,\quad W_\lambda=W_i,\quad P_\lambda=P_i,\quad X(\lambda)=\frac{U_i}{U_N},\qquad
C=\theta\,\partial_\lambda(1/w_\lambda)=r\theta/w_\lambda.
\label{eq:3.3.4}
\end{equation}
\begin{boxdef}\textbf{Split and reserve.}
Leave \(z=z(\lambda,\omega)\in(0,1)\) free until the computer step in Lemma~\ref{lem:3.3.3}. The two weights \(z\) and \(1-z\) sum to one:
\[
\frac{H_\lambda}{2}=\frac{zH_\lambda}{2}+\frac{\omega A}{2},
\qquad \omega A=(1-z)H_\lambda .
\]
Set aside the reserve using
\begin{equation}
\frac{\omega A}{2}=\frac{\omega A_1}{2}+\eta e^rC,\qquad
\frac12=\frac{B_0}{2}+\eta\theta,\qquad
A_1=A-2\eta e^r C/\omega,\quad B_0=1-2\eta\theta .
\label{eq:3.3.5}
\end{equation}
We need \(A_1>0\) and \(B_0>0\) to complete the remaining squares. The quotients at \(\omega=0\) use their continuous extensions, except for the corner convention in \eqref{eq:3.3.9}.
\end{boxdef}
\begin{statement}\textup{\stmthead{Lemma}{lem:3.3.1}} (continuum form). For every \(t>0\),
\begin{equation}
Q+h\cdot\mathcal L\ \ge\ pP|h|^2+{I_1}+{I_2}+{I_3}+{I_4},
\label{eq:3.3.6}
\end{equation}
where
\begin{equation}
\begin{aligned}
I_1={}&Q_{\rm slow}-\sum_{i<j}(d_{i+1}-d_i)
 \Bigl[f_j'(1-U_i/U_j)\\
 &\qquad\qquad+pf_j((1-P_i)-(U_i/U_j)(1-P_j))\Bigr]h\cdot q_i,\\
{I_2}&={\int_0^1\Bigl[\tfrac{zH_\lambda}2|W_\lambda|^2+\tfrac f2P_\lambda|q_\lambda|^2+p(H_\lambda-f)P_\lambda\,h\cdot q_\lambda\Bigr]\,d\lambda},\\
{I_3}&={\int_0^1\Bigl[\tfrac{\omega A}2(1-X)|W_\lambda|^2+C(1-X)\,h\cdot W_\lambda\Bigr]\,d\lambda},\\
{I_4}&={\tfrac12|W_N|^2+\bigl(pP-\theta e^{-r}(U_N/S-1)\bigr)\,h\cdot W_N}\\
&\quad+{\int_0^1\Bigl[\tfrac{\omega A}2X|W_\lambda|^2-CX(U_N/S-1)\,h\cdot W_\lambda\Bigr]\,d\lambda}.
\end{aligned}
\label{eq:3.3.7}
\end{equation}\end{statement}
\par \emph{Proof of Lemma~\ref{lem:3.3.1}.} Insert \eqref{eq:3.3.3} into the lower bound \eqref{eq:3.2.14} for \(Q\) and into \(\mathcal L\). 

\begin{itemize}
\item \textbf{Diagonal terms (\({I_2}\), \({I_3}\), \({I_4}\)).}
By \eqref{eq:3.3.3} and the split in \eqref{eq:3.3.5},
\[
\begin{aligned}
\frac12\sum_iD_i|W_i|^2
={}&{\int_0^1\tfrac{zH_\lambda}2|W_\lambda|^2\,d\lambda}
+{\int_0^1\tfrac{\omega A}2(1-X)|W_\lambda|^2\,d\lambda}\\
&+{\int_0^1\tfrac{\omega A}2X|W_\lambda|^2\,d\lambda
+\tfrac12|W_N|^2}
+\tfrac12(2\theta-H(1))|W_1|^2 .
\end{aligned}
\]
Discard the final, nonnegative term.

\item \textbf{{Fast-group square (\(I_2\)).}} By \eqref{eq:3.2.13},
\[
{Q_{\rm fast}\ge\tfrac12\sum_j f_jP_j|q_j|^2
=\int_0^1\tfrac f2P_\lambda|q_\lambda|^2\,d\lambda}.
\]
Indeed,
\(\sum_{i<j}(d_{i+1}-d_i)\frac{U_j-U_i}{U_j}
=\sum_{l\le j}(\frac1{\lambda_l}-1)\frac{w_lu_l}{U_j}\ge P_j\),
and the endpoint correction in the sum over \(j\) multiplies \(P_1=0\).

\item \textbf{Terms involving \(pP_i\) (\({I_2}\), \({I_4}\)).}
Since \(h\cdot q_N=|h|^2+h\cdot W_N\), \eqref{eq:3.3.3} gives
\[
p\sum_i(D_i-f_i)P_i\,h\cdot q_i
={p\int_0^1(H_\lambda-f)P_\lambda\,h\cdot q_\lambda\,d\lambda}
+{pP\,h\cdot W_N}+pP|h|^2 .
\]
The final term remains outside the four \(I_j\).

\item \textbf{Terms involving \(\gamma_i\) (\({I_3}\), \({I_4}\)).}
Write \(1-U_i/S=1-XU_N/S=(1-X)-X(U_N/S-1)\). Using \eqref{eq:3.3.3} again yields
\[
\begin{aligned}
\theta\sum_i\gamma_i(1-U_i/S)h\cdot W_i
={}&{\int_0^1 C(1-X)\,h\cdot W_\lambda\,d\lambda}\\
&{-\int_0^1 CX(U_N/S-1)\,h\cdot W_\lambda\,d\lambda
-\theta e^{-r}(U_N/S-1)\,h\cdot W_N}.
\end{aligned}
\]

\item \textbf{Slow-group square and remaining mixed terms (\(I_1\)).} The term \(Q_{\rm slow}\) together with the pair sum in \(\mathcal L\) gives \(I_1\). Adding the four contributions and \(pP|h|^2\) proves \eqref{eq:3.3.6}. \(\square\)
\end{itemize}

\subsubsection{Estimates for an increment}\label{sec:3.3.3}
\begin{statement}\textup{\stmthead{Lemma}{lem:3.3.2}} (reduction to one increment). Assume \(A_1>0\) and \(B_0>0\). For \(i=1,2,3,4\),
\[
I_i\ge |h|^2\sum_{k=2}^N\delta_k\widehat I_i(\lambda_k,M_k)
+\mathbf 1_{\{i=4\}}\eta\theta|W|^2,
\]
where the functions \(\widehat I_i\) are given below. In particular, if
\[
p+\sum_{i=1}^4\widehat I_i(\lambda_k,M_k)\ge\delta_\flat\qquad(k\ge2),
\]
then \eqref{eq:3.3.1} holds at every point and time.\end{statement}
\par \emph{Proof of Lemma~\ref{lem:3.3.2}.} At \(\omega=0\), \(h=0\), \(W=W_N\), and the bounds follow from \eqref{eq:3.3.7} and \(B_0>0\). Use \(\omega>0\) below.\par 
\begingroup
\paragraph{Claim 1. The slower-group cost \(I_1\).}
For \(L\in[0,1]\) and \(M\in[0,1-L]\), set
\begin{equation}
c(L,M)=(1+L)\left(1-\frac{\theta}{w_L H(L)}\right)+p(1-2M),
\qquad
\widehat I_1(L,M)=-\frac{H(L)}{2(1+L)}\frac{c(L,M)^2}{1-M}.
\label{eq:3.3.8}
\end{equation}
By \eqref{eq:3.2.7}, \(c(L,M)=F_\omega(L)/F(L)+p[2(1-M)-L]\) for \(L>0\).
At \(L=0\), \(H(0)=1\) and \(\theta/w_0=1-p\) give \(c(0,M)=2p(1-M)\). Since \(c(L,M)=2p(1-M)+O(L)\) and \(L\le1-M\), set \(\widehat I_1(0,1)=0\) by continuity.
Put \(\pi_{ik}=U_i(U_{k-1}^{-1}-U_k^{-1})=(U_i/U_{k-1})\pi_k\) for \(i<k\). Telescoping gives
\[
\frac{U_j-U_i}{U_j}=\sum_{k=i+1}^j\pi_{ik},\qquad
(1-P_i)-\frac{U_i}{U_j}(1-P_j)=\sum_{k=i+1}^j\pi_{ik}\bigl[2(1-M_k)-\lambda_k\bigr].
\]
For the second identity, telescope \(U_i(1-P_k)/U_k\) and use \(\delta_k=\pi_k(1-\lambda_k-P_{k-1})\).
\begingroup
Exchanging sums and using \(F_k=\sum_{j\ge k}f_j\) gives
\[
I_1=\sum_{k=2}^N\sum_{i=1}^{k-1}\varpi_{ik}\bigl[\tfrac12|q_i|^2-c(\lambda_k,M_k)h\cdot q_i\bigr],\qquad
\varpi_{ik}=\Bigl(d_{i+1}-d_i\Bigr)F_k\pi_{ik}\ge0 ,
\]
since the coefficient is \(F_k'/F_k+p[2(1-M_k)-\lambda_k]=c(\lambda_k,M_k)\) by \eqref{eq:3.3.8}. Write \(c_k=c(\lambda_k,M_k)\).
\par\endgroup
Completing squares gives \(I_1\ge-\frac12|h|^2\sum_{k=2}^Nc_k^2\sum_{i=1}^{k-1}\varpi_{ik}\). Summation by parts and Jensen's inequality with the probability distribution \((w_lu_l/U_{k-1})_{l<k}\) yield, for each \(k=2,\ldots,N\),
\[
\begin{aligned}
\sum_{i=1}^{k-1}\varpi_{ik}
&=F_k\pi_k\Bigl(\frac1{\lambda_k}-\sum_{l<k}\frac{w_lu_l}{U_{k-1}\lambda_l}\Bigr)\\
&\le F_k\pi_k\Bigl(\frac1{\lambda_k}-\frac1{1-P_{k-1}}\Bigr)
=\frac{\delta_k H(\lambda_k)}{(1+\lambda_k)(1-P_{k-1})}
\le\frac{\delta_k H(\lambda_k)}{(1+\lambda_k)(1-M_k)}.
\end{aligned}
\]
This proves the estimate with \(\widehat I_1\) in \eqref{eq:3.3.8}. \(\square\)
\par\endgroup
\paragraph{Claim 2. The faster-group gain \(I_2\).}
Set \(c_{\rm fast}=p(H_\lambda/f-1)\), \(\hat d=zH_\lambda/f\), and
\begin{equation}
\widehat I_2(L,M)=\frac12\int_0^L f\left[(1-|c_{\rm fast}|)^2\frac{\hat d^{\,2}}{(\hat d+1-L)^2}-c_{\rm fast}^{\,2}\right]\,d\lambda .
\label{eq:3.3.9}
\end{equation}
At \(\omega=0,L=1\) the fraction is assigned the value zero.
Factor \(f/2\) out of \(I_2\) and complete and subsequently drop the square in \(q_\lambda\):
\[
\begin{aligned}
&\hat d|q_\lambda-h|^2+P_\lambda|q_\lambda|^2+2c_{\rm fast}P_\lambda\,h\cdot q_\lambda\\
&=(\hat d+P_\lambda)
 \left|q_\lambda-\frac{\hat d-c_{\rm fast}P_\lambda}{\hat d+P_\lambda}h\right|^2
 +|h|^2\left[-c_{\rm fast}^2P_\lambda
    +(1+c_{\rm fast})^2\frac{\hat d P_\lambda}{\hat d+P_\lambda}\right]\\
&\ge |h|^2\underbrace{\left[-c_{\rm fast}^2P_\lambda
 +(1-|c_{\rm fast}|)^2\frac{\hat d P_\lambda}{\hat d+P_\lambda}\right]}_{\Phi_2(P_\lambda;\lambda,\omega)}.
\end{aligned}
\]
At fixed \((\lambda,\omega)\), \(\Phi_2\) is concave in its first argument and \(\Phi_2(0)=0\). Suppressing the fixed parameters, telescope before applying concavity:
\[
\Phi_2(P_\lambda)
=\sum_{\substack{2\le k\le N\\\lambda\le\lambda_k}}
 [\Phi_2(P_k)-\Phi_2(P_{k-1})]
\ge\sum_{\substack{2\le k\le N\\\lambda\le\lambda_k}}
 \delta_k\partial_1\Phi_2(1-\lambda_k).
\]
The inequality uses \(P_k\le1-\lambda_k\). Integrating each increment over its own cutoff gives
\[
\begin{aligned}
I_2&\ge \frac{|h|^2}{2}\int_0^1 f\,\Phi_2(P_\lambda;\lambda,\omega)\,d\lambda\\
 &=\frac{|h|^2}{2}\sum_{k=2}^N\int_0^{\lambda_k} f[\Phi_2(P_k)-\Phi_2(P_{k-1})]\,d\lambda\\
 &\ge \frac{|h|^2}{2}\sum_{k=2}^N\delta_k
       \int_0^{\lambda_k} f\,\partial_1\Phi_2(1-\lambda_k)\,d\lambda
  = |h|^2\sum_{k=2}^N\delta_k\widehat I_2(\lambda_k,M_k).
\end{aligned}
\]

\paragraph{Claim 3. The weight cost \(I_3\).}
Define
\begin{equation}
\widehat I_3(L,M)=-\sup_{L\le\lambda\le1}\frac{C^2}{2\omega A}.
\label{eq:3.3.10a}
\end{equation}
Completing the square gives
\[
\tfrac{\omega A}{2}|W_\lambda|^2+C h\cdot W_\lambda
=\tfrac{\omega A}{2}\left|W_\lambda+\frac{C}{\omega A}h\right|^2
-\frac{C^2}{2\omega A}|h|^2.
\]
Dropping the nonnegative square, split
\(1-X=\sum_{k:\lambda>\lambda_k}\pi_{i(\lambda),k}\) by Claim 1, where \(i(\lambda)=i\) on \((\lambda_{i+1},\lambda_i]\). Taking the supremum on each support gives
\[
\begin{aligned}
I_3&\ge -|h|^2\int_0^1(1-X)\frac{C^2}{2\omega A}\,d\lambda
 \ge |h|^2\sum_{k=2}^N \widehat I_3(\lambda_k,M_k)\int_{\lambda_k}^1\pi_{i(\lambda),k}\,d\lambda,\\
\int_{\lambda_k}^1\pi_{i(\lambda),k}\,d\lambda
 &=\frac{\pi_k}{U_{k-1}}\sum_{l<k} w_lu_l(\lambda_l-\lambda_k)
 =\pi_k(1-P_{k-1}-\lambda_k)=\delta_k.
\end{aligned}
\]
This gives \(I_3\ge |h|^2\sum_{k=2}^N\delta_k\widehat I_3(\lambda_k,M_k)\).

\paragraph{Claim 4. The total-density reserve and weight cost \(I_4\).}
Split off the reserve as in \eqref{eq:3.3.5}. Jensen applied to the group average for \(W\), using \(U_N/S\le e^r\), gives
\[
\begin{aligned}
W&=\frac{U_N}{S}\left[e^{-r}W_N+\int_0^1 (C/\theta)X W_\lambda\,d\lambda\right],\\
\eta\theta|W_N|^2+\eta e^r\int_0^1 CX|W_\lambda|^2\,d\lambda &\ge \eta\theta|W|^2.
\end{aligned}
\]
Since \(S/U_N\) is the weighted mean of \(e^{-r(1-\lambda_l)}\), Jensen and the exponential chord bounds give
\[
(1-e^{-r})P\le U_N/S-1\le(e^r-1)P,\qquad
|pP-\theta e^{-r}(U_N/S-1)|\le\mu_0P,
\]
where \(\mu_0=\max\{p-\frac{1-e^{-r}}{1+T-\omega},\,\frac{e^r-1}{1+T-\omega}-p\}\). Set
\begin{equation}
\widehat I_4(L,M)=-2MB_*,\qquad
B_*=\frac{\mu_0^2}{2B_0}+(e^r-1)^2\int_0^1\frac{C^2}{2\omega A_1}\,d\lambda .
\label{eq:3.3.10b}
\end{equation}
Completing the remaining squares and using \(0\le X\le1\) gives
\[
\begin{aligned}
I_4\ge{}&\eta\theta|W|^2+\tfrac{B_0}{2}|W_N|^2
 +[pP-\theta e^{-r}(U_N/S-1)]h\cdot W_N\\
 &+\int_0^1 X\left[\tfrac{\omega A_1}{2}|W_\lambda|^2
                   -C(U_N/S-1)h\cdot W_\lambda\right]\,d\lambda\\
\ge{}&\eta\theta|W|^2
 -|h|^2\frac{[pP-\theta e^{-r}(U_N/S-1)]^2}{2B_0}
 -|h|^2(U_N/S-1)^2\int_0^1\frac{XC^2}{2\omega A_1}\,d\lambda\\
\ge{}&\eta\theta|W|^2-B_*P^2|h|^2
 =\eta\theta|W|^2+|h|^2\sum_{k=2}^N\delta_k\widehat I_4(\lambda_k,M_k).
\end{aligned}
\]
\par Adding the four bounds in \eqref{eq:3.3.6}, we need only check the net coefficient
\begin{equation}
p+\sum_{i=1}^4\widehat I_i(L,M)\ge\delta_\flat,\qquad 0\le L\le1,\quad 0\le M\le1-L.
\label{eq:3.3.11}
\end{equation}
Indeed, \(P=\sum_k\delta_k\) gives 
\begin{equation}
Q+h\cdot\mathcal L\ \ge\ \eta\theta|W|^2+|h|^2\sum_{k\ge2}\delta_k\biggl[p+\sum_{i=1}^4\widehat I_i(\lambda_k,M_k)\biggr]\ \ge\ \eta\theta|W|^2+\delta_\flat P|h|^2
\label{eq:3.3.12}
\end{equation}
\par \noindent by \eqref{eq:3.3.11}. This is \eqref{eq:3.3.1}. \(\square\)\par 

\subsubsection{Verification of the scalar inequality}\label{sec:3.3.4}

\begin{statement}\textup{\stmthead{Lemma}{lem:3.3.3}} (the computer step). Let \(T=0.65\), \(\eta=0.282\) and \(z=0.545-0.4\lambda+0.35(T-\omega)\). Then \(A_1>0\) and \(B_0>0\) on \([0,0.56]\times[0,1]\), and for all \((\omega,L)\in[0,0.56]\times[0,1]\),
\begin{equation}
\Delta(\omega,L):=\min_{M\in\{0,1-L\}}\biggl[p+\sum_{i=1}^4\widehat I_i(L,M)\biggr]\ \ge\ 10^{-4}.
\label{eq:3.3.13}
\end{equation}\end{statement}
\par \emph{Proof of Lemma~\ref{lem:3.3.3}.} Recall that $A_1,~B_0$ are given in \eqref{eq:3.3.5}. We have \(B_0=1-2\eta\theta\ge1-0.564\cdot1.0611>0.40\). Appendix~\ref{app:A} describes rigorous interval enclosures for \(A_1\) and \(\Delta\) on a finite cover of the rectangle. The Lean checker verifies \(A_1>0\) and \eqref{eq:3.3.13} by reflection. The interval computation at \(\eta=0.282\) gives \(\Delta\ge5.15\cdot10^{-4}\) and \(A_1\ge0.044\). \(\square\)\par
\par \emph{From the certificate to \eqref{eq:3.3.11}.} With \(L,\omega\) fixed, the net coefficient \(p+\sum_i\widehat I_i(L,M)\) is concave in \(M\): \eqref{eq:3.3.8} is a negative quadratic-over-linear term, \eqref{eq:3.3.10b} adds an affine term, and the other terms are constant in \(M\). Thus the coefficient lies above its endpoint secant, and hence above \(\Delta(\omega,L)\). The interval is a singleton when \(L=1\); at \((L,M)=(0,1)\) use the extension in \eqref{eq:3.3.8}. This proves \eqref{eq:3.3.11}. \(\square\)

\par The restriction \(\Theta\le0.56\) enters the composition estimate through the interval computation. The bound on \(m/\theta\) enters only through the reserve \(\eta\) needed in Corollary~\ref{cor:3.6.2}. The inequality \(\Delta\ge10^{-4}\) is independent of the number of species and the distances between consecutive rates.

\subsection{Reduction to the density inequality}\label{sec:3.4}
\par The composition estimate of §\ref{sec:3.3} supplies the reserve needed in \eqref{eq:2.2}.
\begin{statement}\textup{\stmthead{Proposition}{prop:3.4.1}} (reduction for \(E\)). Assume (H) and \(\Theta\le0.56\). If the density inequality \eqref{eq:2.2} with \(c=\eta=0.282\) holds along every solution, then (S) holds.\end{statement}
\par \emph{Proof.} By \eqref{eq:3.2.1} and \eqref{eq:3.3.1}, \(-\frac{d}{dt}E\ge\mathcal B_\eta+\delta_\flat\langle P|h|^2\rangle\); hence \eqref{eq:2.2} gives
\begin{boxclaim}
\begin{equation}
-\frac{d}{dt}E\ \ge\ c_1\bigl\langle (S-\theta)^2+\theta|W|^2\bigr\rangle+\delta_\flat\langle P|h|^2\rangle\ \ge0\qquad(t>0).
\label{eq:3.4.1}
\end{equation}
\end{boxclaim}
\par \(E\) is bounded below (as \(S-\theta\log S\ge\theta-\theta\log\theta\)), so integrating from \(t=1\) to \(\infty\):\par 
\begin{equation}
\int_1^\infty\langle(S-\theta)^2\rangle\,dt<\infty,\qquad \int_1^\infty\langle P|h|^2\rangle\,dt<\infty .
\label{eq:3.4.2}
\end{equation}
\par Here \(P\) is the fast fraction \eqref{eq:3.2.3}: \(P=0\) at a point exactly when \(u_2=\dots=u_N=0\) there. The first bound is \eqref{eq:2.3}, so Proposition~\ref{prop:2.1} gives (S). \(\square\)\par
\subsection{The density inequality on an interval}\label{sec:3.5}
\par Here \(\Omega\subset\mathbb R\) is a bounded open interval and \(\theta_\flat=\min\theta\). We use \(h=\theta'/\theta\) and \(\omega=\log(\theta/\theta_\flat)\in[0,\Theta]\) as in §\ref{sec:2.1} and \eqref{eq:3.1.1}.\par

\begin{statement}\textup{\stmthead{Lemma}{lem:3.5.1}} (slope bound). Let \(m\in L^\infty(\Omega)\) with \(m\ge0\), \(m\not\equiv0\), and let \(\theta>0\) solve \(\theta''+\theta(m-\theta)=0\) in \(\Omega\), \(\theta'=0\) at both endpoints. Then at every \(x\in\overline\Omega\)
\begin{equation}
\theta'(x)^2\ \le\ \tfrac23\bigl(\theta(x)^3-\theta_\flat^3\bigr).
\label{eq:3.5.1}
\end{equation}
In particular, we have the uniform slope bound
\begin{equation}
\frac{h^2}{\theta}\ \le\ \tfrac23\bigl(1-e^{-3\Theta}\bigr).
\label{eq:3.5.2}
\end{equation}\end{statement}
\par \emph{Proof.} Since \(\theta''=\theta(\theta-m)\in L^\infty\), \(\theta'\) is Lipschitz; so \(\theta'^2\) is absolutely continuous and \((\frac12\theta'^2)'=(\theta^2-m\theta)\,\theta'\) a.e. Let \(Z=\{\theta'=0\}\); it is closed and contains both endpoints. If \(\theta'(x)=0\) there is nothing to prove. If \(\theta'(x)>0\), let \(a=\max\bigl(Z\cap(-\infty,x]\bigr)\); then \(a<x\) and \(\theta'>0\) on \((a,x]\). Integrating over \((a,x)\) and using \(m\theta\theta'\ge0\) there,
\[
\tfrac12\,\theta'(x)^2=\int_a^x\theta^2\theta'\,dy-\int_a^x m\theta\theta'\,dy\ \le\ \tfrac13\bigl(\theta(x)^3-\theta(a)^3\bigr)\ \le\ \tfrac13\bigl(\theta(x)^3-\theta_\flat^3\bigr).
\]
If \(\theta'(x)<0\), let \(b=\min\bigl(Z\cap[x,\infty)\bigr)\); then \(\theta'<0\) on \([x,b)\), and integrating over \((x,b)\),
\(\frac12\theta'(x)^2=-\int_x^b\theta^2\theta'\,dy+\int_x^b m\theta\theta'\,dy\le\frac13(\theta(x)^3-\theta(b)^3)\le\frac13(\theta(x)^3-\theta_\flat^3)\). This proves \eqref{eq:3.5.1}. Dividing by \(\theta(x)^3\) and using \(\omega\le\Theta\) gives \eqref{eq:3.5.2}. \(\square\)\par 
\par The sign of \(m\) is used only to drop \(\int m\theta\theta'\). The constant \(\frac23\) cannot be improved: if \(m=0\) on \((\inf\Omega,x)\) and \(\theta\) is smallest at \(\inf\Omega\), then \(a=\inf\Omega\) and both inequalities in the proof are equalities.\par 

\begin{statement}\textup{\stmthead{Lemma}{lem:3.5.2}} (density estimate in one dimension). Assume (H) with \(\Omega\subset\mathbb R\) a bounded open interval and \(m\ge0\). Let \(\eta\) be a constant with \(\eta>\frac16(1-e^{-3\Theta})\), and put \(\bar k^2=\frac23(1-e^{-3\Theta})\). Then for every \(S\in C^1(\overline\Omega)\), \(S>0\), at every point of \(\Omega\)
\begin{equation}
(S-\theta)^2+\eta\,\theta W^2-(S-\theta)\,hW\ \ge\ c_1\bigl((S-\theta)^2+\theta W^2\bigr),\qquad
c_1=\frac{1+\eta}2-\sqrt{\Bigl(\frac{1-\eta}2\Bigr)^2+\frac{\bar k^2}4}\ >0 .
\label{eq:3.5.3}
\end{equation}
For our purpose,  \(\eta=0.282\) and \(\Theta\le0.56\): \(\bar k^2\le0.5425<1.128=4\eta\) and \(c_1>0.12\) hold.\end{statement}
\par \emph{Proof.} Put \(X=S-\theta\), \(Y=\sqrt{\theta}\,W\) and \(k=\theta^{-1/2}\,|h|\). Then the left side of \eqref{eq:3.5.3} is at least \(X^2+\eta Y^2-k|X||Y|\), the quadratic form of the matrix \(\bigl(\begin{smallmatrix}1&-k/2\\-k/2&\eta\end{smallmatrix}\bigr)\) at \((|X|,|Y|)\). Its smallest eigenvalue, \(\frac{1+\eta}2-\sqrt{(\frac{1-\eta}2)^2+\frac{k^2}4}\), decreases in \(k\), and \(k^2=h^2/\theta\le\bar k^2\) by \eqref{eq:3.5.2}. It is positive since \(\bar k^2<4\eta\). \(\square\)\par 
\par This pointwise estimate, for one spatial dimension, uses no upper bound on \(m/\theta\); hence Theorem C needs no bound on \(\max(m/\theta)\).

\par \emph{Proof of Theorem C.} The rescaling at the beginning of §\ref{sec:3.1} leaves \(m\ge0\), \(\Theta\) and \(h^2/\theta\) unchanged (the slope scales by \(h\mapsto h/\sqrt{k}\) while \(\theta\mapsto\theta/k\)). By Lemma~\ref{lem:3.5.2} with \(\eta=0.282\) and \(\Theta\le0.56\), the hypothesis of Proposition~\ref{prop:3.4.1} holds pointwise, hence after averaging; so (S) holds. Proposition~\ref{prop:3.4.1} uses neither \(\max(m/\theta)\) nor the density estimate of §\ref{sec:3.6} (the letter \(M\) in §\ref{sec:3.3} is the mean fast fraction \(M_k\)). \(\square\)\par 

\begin{boxdef}\stmthead{Remark}{rem:3.5.3} (the reserve in one dimension). Lemma~\ref{lem:3.5.2} needs only \(\eta>\frac16(1-e^{-3\Theta})\), which is at most \(0.1357\) for \(\Theta\le0.56\). So the interval computation at \(\eta=0.141\) of Appendix~\ref{app:A.4} gives a second proof of Theorem C, independent of the formal verification: \(4\cdot0.141=0.564>0.5425\), with \(c_1>0.004\). In one dimension, Lemma~\ref{lem:3.6.1} is not needed.\end{boxdef}

\begin{boxdef}\stmthead{Remark}{rem:3.5.4} (sign-changing \(m\)). Without \(m\ge0\), the proof of Lemma~\ref{lem:3.5.1} bounds \(-\int_a^xm\theta\theta'\) by \(\frac12\max m^-\,(\theta(x)^2-\theta(a)^2)\), and gives
\[
\frac{h^2}{\theta}\ \le\ \tfrac23\bigl(1-e^{-3\omega}\bigr)+\frac{\max m^-}{\theta_\flat}\bigl(e^{-\omega}-e^{-3\omega}\bigr),\qquad m^-=\max\{-m,0\}.
\]
As \(e^{-\omega}-e^{-3\omega}\le\frac2{3\sqrt3}\), Theorem C holds for sign-changing \(m\) with (H5) if \(\Theta\le0.56\) and \(\frac23(1-e^{-3\Theta})+\frac{2}{3\sqrt3}\,\frac{\max m^-}{\min\theta}<1.128\); for instance if \(\max m^-\le\frac32\min\theta\).\end{boxdef}

\begin{boxdef}\stmthead{Remark}{rem:3.5.5} (radial case). Assume (H) and let \(\Omega\) be a ball or an annulus in \(\mathbb R^n\) and \(m\) radial, so that \(\theta=\theta(r)\). The radial equation adds the term \(-\frac{n-1}r\theta'^2\le0\) to \((\frac12\theta'^2)'\). If \(m\ge0\) and \(\theta\) is nondecreasing in \(r\), the extra term has the favorable sign wherever \(\theta'>0\). Integrating from the inner boundary of the annulus or from the center of the ball, where \(\theta'=0\), gives \eqref{eq:3.5.1} with \(|\nabla\theta|\) in place of \(|\theta'|\). Hence \eqref{eq:3.5.2} holds with \(|h|^2\) in place of \(h^2\). If also \(\Theta\le0.56\), the proof of Lemma~\ref{lem:3.5.2} applies with \(|h\cdot W|\le|h||W|\), and Proposition~\ref{prop:3.4.1} gives (S). Where \(\theta\) decreases in \(r\), the bound can fail: for \(m\) concentrated at the center of a ball in \(\mathbb R^2\) or \(\mathbb R^3\), \(|h|^2/\theta\) exceeds \(4\eta=1.128\) (numerical).\end{boxdef}

\subsection{The density inequality in general domains}\label{sec:3.6}
\par The mixed term \(-(S-\theta)h\cdot W\) in \eqref{eq:3.2.1} has no fixed sign. By §\ref{sec:3.3}, the composition estimate leaves a multiple of \(\theta|W|^2\), \(Q+h\cdot\mathcal L\ge\eta\,\theta|W|^2+\delta_\flat P|h|^2\) \eqref{eq:3.3.1}, with the \emph{reserve} \(\eta=0.282\). So the cross term only has to be absorbed by \(\langle (S-\theta)^2\rangle\) and \(\eta\langle\theta|W|^2\rangle\). Write \(M=\max_{\overline\Omega}m/\theta\) (\(M\ge1\), since \(\langle\theta(m-\theta)\rangle=0\)) and \(\Theta=\log(\theta_\sharp/\theta_\flat)\), so that the log-height \(\omega=\log(\theta/\theta_\flat)\) lies in \([0,\Theta]\). It will become useful to allow the reserve to vary with \(\omega\), and we prove the estimate in that form.\par
\begin{statement}\textup{\stmthead{Lemma}{lem:3.6.1}} (density estimate, every \(M\)). Let \(\eta:[0,\Theta]\to[\eta_\flat,\infty)\) be bounded and Borel measurable, with \(\eta_\flat>0\). Define
\begin{equation}
\mathcal G(\omega)=\int_0^\omega\frac{d\omega'}{4\eta(\omega')}\quad(0\le\omega\le\Theta),\qquad \kappa_\eta:=\sup_{x\in\Omega}\mathcal G\bigl(\omega(x)\bigr)\Bigl(\frac{m(x)}{\theta(x)}-1\Bigr)^+.
\label{eq:3.6.1}
\end{equation}
Here \(\omega(x)=\log(\theta(x)/\theta_\flat)\) ranges over \([0,\Theta]\). Assume \(\kappa_\eta<1\).
Let \(\epsilon>0\) with \((1+\epsilon)\kappa_\eta<1\). Then for every \(S\in C^1(\overline\Omega)\), \(S>0\),
\begin{equation}
\mathcal B_\eta:=\Bigl\langle (S-\theta)^2+\eta(\omega)\,\theta|W|^2-(S-\theta)\,h\cdot W\Bigr\rangle\ \ge\ c_1\bigl\langle (S-\theta)^2+\theta|W|^2\bigr\rangle
\label{eq:3.6.2}
\end{equation}
with the small positive constant \(c_1=\min\bigl\{1-(1+\epsilon)\kappa_\eta,\ \epsilon\,\eta_\flat/(1+\epsilon)\bigr\}\). No lower bound on \(m\) and no bound on \(M\) are needed.\end{statement}
\par \emph{Proof of Lemma~\ref{lem:3.6.1}.} Put \(R=S/\theta-1\), so that \((S-\theta)^2=\theta^2R^2\), \((S-\theta)h=R\,\nabla\theta\) and \(\nabla R=(1+R)W\), and put \(\tau(\omega)=(1+\epsilon)\mathcal G(\omega)\); \(\tau\) is Lipschitz and nondecreasing, with \(\tau'=(1+\epsilon)/(4\eta)\) almost everywhere.
\begingroup
\par \emph{Choice of the correction.} Adding the divergence of \(\Phi(R,\tau(\omega))\nabla\theta\) replaces the coefficient \(-R\) of \(W\cdot h\) by \((1+R)\Phi_R-R\) and adds \(\tau'\Phi_\tau|h|^2\). Completing the square suggests
\[
\Phi_\tau=\bigl((1+R)\Phi_R-R\bigr)^2,\qquad \Phi(R,0)=0.
\]
Let \(g_0(s)=e^s-1-s\) and let \(g\) be its Hopf--Lax envelope
\[
g(s,\tau)=\inf_{y\in\mathbb R}\left\{g_0(y)+\frac{(s-y)^2}{4\tau}\right\}
\quad(\tau>0),\qquad g(s,0)=g_0(s).
\]
Convexity gives a unique minimizer \(y\), characterized by \(s=y+2\tau g_0'(y)\). Since \(1+2\tau g_0''(y)>0\), it depends smoothly on \((s,\tau)\) up to \(\tau=0\), where \(y=s\). The standard Hopf--Lax identities are \(g_s=g_0'(y)\) and \(g_\tau=-|g_s|^2\).

\par For \(s=\log(1+\varrho)\), define \(\Phi(\varrho,\tau)=g_0(s)-g(s,\tau)\). Since \(g_0'(s)=\varrho\), the Hopf--Lax identities and convexity give
\begin{equation}
(1+\varrho)\partial_\varrho\Phi-\varrho=-g_s,\qquad
\partial_\tau\Phi=|g_s|^2,\qquad 0\le\Phi\le\tau\varrho^2 .
\label{eq:3.6.3}
\end{equation}
Indeed, for \(\tau>0\) the definition gives
\[
\Phi(\varrho,\tau)=\sup_{y\in\mathbb R}\left\{g_0(s)-g_0(y)-\frac{(s-y)^2}{4\tau}\right\}.
\]
Taking \(y=s\) gives the lower bound, and \(g_0(s)-g_0(y)\le g_0'(s)(s-y)\) gives the upper bound by maximizing \(g_0'(s)(s-y)-(s-y)^2/(4\tau)\). The identities extend to \(\tau=0\) since \(g=g_0(y)+\tau|g_0'(y)|^2\).
\par\endgroup
\textbf{The Hamilton--Jacobi correction field.} \(V=\Phi(R,\tau(\omega))\nabla\theta\) is Lipschitz and \(V\cdot\nu=0\) on \(\partial\Omega\), so \(\langle\mathrm{div}V\rangle=0\). { Here and below \(g_s\) is evaluated at \((\log(S/\theta),\tau(\omega))\).} By \eqref{eq:3.6.3}, \(\nabla\theta=\theta h\) and \(\Delta\theta=\theta(\theta-m)\), a.e. (if \(\eta\) is only measurable, \(\nabla[\tau(\omega)]=\tau'(\omega)h\) a.e., and \(h=0\) a.e. where \(\tau'\) is undefined)
\[
{ \mathrm{div}V=\theta\bigl[(R-g_s)\,W\cdot h+\tau'|g_s|^2|h|^2\bigr]+\Phi\,\theta(\theta-m),}
\]
so the integrand of \(\mathcal B_\eta\) plus \(\mathrm{div}V\) is\par 
\begin{equation}
{\theta^2\Bigl[R^2+\Phi\Bigl(1-\frac m\theta\Bigr)\Bigr]+\theta\Bigl[\eta|W|^2-g_s\,W\cdot h+\frac{1+\epsilon}{4\eta}|g_s|^2|h|^2\Bigr].}
\label{eq:3.6.4}
\end{equation}
\par \noindent Where \(m\le\theta\), the first bracket is \(\ge R^2\), as \(\Phi\ge0\); elsewhere it is \(\ge R^2\bigl(1-(\frac m\theta-1)\tau(\omega)\bigr)\ge\bigl(1-(1+\epsilon)\kappa_\eta\bigr)R^2\), as \(\Phi\le\tau R^2\). Minimizing the second bracket over \(h\) gives \(\ge\bigl(1-\frac1{1+\epsilon}\bigr)\eta|W|^2\ge\frac{\epsilon\eta_\flat}{1+\epsilon}|W|^2\). Integrate to obtain the desired density inequality. \(\square\)\par
\begin{statement}\textup{\stmthead{Corollary}{cor:3.6.2}} (constant reserve; the choice in this section). If \(\eta>0\) is constant and \((M-1)\Theta<4\eta\), then for every \(S\in C^1(\overline\Omega)\), \(S>0\),
\begin{equation}
\Bigl\langle (S-\theta)^2+\eta\,\theta|W|^2-(S-\theta)\,h\cdot W\Bigr\rangle\ \ge\ c_1\bigl\langle (S-\theta)^2+\theta|W|^2\bigr\rangle ,
\label{eq:3.6.5}
\end{equation}
with \(c_1>0\) depending only on \(\eta\) and \((M-1)\Theta\). In this section we take \(\eta=0.282\). Then \eqref{eq:3.6.1} holds under the assumptions of Theorem B, as \((M-1)\Theta<1.128=4\eta\).\end{statement}
\par \emph{Proof.} Lemma~\ref{lem:3.6.1} with the constant reserve \(\eta\): \(\mathcal G(\omega)=\omega/(4\eta)\), so \(\kappa_\eta\le(M-1)\Theta/(4\eta)<1\). \(\square\)\par 
\par \emph{Limitation of the density estimate.} For \(S_\epsilon=\epsilon\theta e^{-2\mathcal G(\omega)}\), as \(\epsilon\to0\) the integrand in \(\mathcal B_\eta\) tends to \(\theta^2-\theta|h|^2/(4\eta)\). Since
\[
\langle\theta|h|^2/(4\eta)\rangle=\langle\nabla\theta\cdot\nabla\mathcal G\rangle=\langle\theta(m-\theta)\mathcal G(\omega)\rangle ,
\]
nonnegativity for all \(S\) requires \(\langle\theta(m-\theta)\mathcal G\rangle\le\langle\theta^2\rangle\). Numerical investigations of radial profiles in dimension \(n\ge2\) suggest that the first average can approach \((M-1)\mathcal G(\Theta)\langle\theta^2\rangle\); this would make the uniform condition sharp for this density estimate.
Increasing the reserve \(\eta\) reduces \(\Delta\); the verified choice \(0.282\) balances the two estimates.

\par \emph{Proof of Theorem B.} Under \eqref{eq:1.3}, Corollary~\ref{cor:3.6.2} with \(\eta=0.282\) gives the hypothesis of Proposition~\ref{prop:3.4.1}, so (S) holds. \(\square\)\par 

\subsection{The parametric criterion and its limitation}\label{sec:3.7}

\begin{statement}\textup{\stmthead{Theorem}{thm:3.7.1}} (parametric criterion). Assume (H). Let \(0<\bar\omega<T<1\). Let \(\eta(\omega)\ge\eta_\flat>0\) be bounded and Borel measurable, and let \(z(\lambda,\omega)\in(0,1)\) be measurable. Assume \(A_1>0\), \(B_0>0\) in \eqref{eq:3.3.5} on \([0,\bar\omega]\times[0,1]\), and
\[
\Delta(\omega,L)\ge0\qquad\text{on }[0,\bar\omega]\times[0,1].
\]
If \(\Theta\le\bar\omega\) and \(\kappa_\eta<1\) in \eqref{eq:3.6.1}, then (S) holds, with \(m\) allowed to change sign. A sufficient condition for \(\kappa_\eta<1\) is
\begin{equation}
(M-1)\int_0^\Theta\frac{d\omega}{\eta(\omega)}<4.
\label{eq:3.7.1}
\end{equation}
\end{statement}
\par \emph{Proof.} The estimates of Lemma~\ref{lem:3.3.2} hold pointwise with this reserve. By the concavity argument following \eqref{eq:3.3.13}, \(Q+h\cdot\mathcal L\ge\eta(\omega)\theta|W|^2\). Lemma~\ref{lem:3.6.1} then yields \(-\frac{d}{dt}E\ge c_1\langle(S-\theta)^2\rangle\). Integration in time gives \eqref{eq:2.3}, and Proposition~\ref{prop:2.1} yields (S). \(\square\)\par
\par Theorem B corresponds to \(\bar\omega=0.56\), \(T=0.65\), and \(\eta=0.282\).

\begin{boxdef}\stmthead{Remark}{rem:3.7.2} (limitation of the construction). At \(\omega=0\), putting \(p_0=T/(1+T)\), we obtain from \eqref{eq:3.3.8}--\eqref{eq:3.3.10b}
\[
\lim_{L\uparrow1}\biggl[p+\sum_{i=1}^4\widehat I_i(L,0)\biggr]
=p_0-\tfrac52p_0^2.
\]
Nonnegativity therefore requires \(T\le2/3\). Since \(\Theta\le\bar\omega<T\), the construction necessarily requires \(\Theta<2/3\), regardless of the choice of \(\eta\) and \(z\).\end{boxdef}

\section{The exponential-mixture Lyapunov functional}\label{sec:4}
\begingroup
\par Throughout this section we rescale to \(m_\sharp=1\), without changing the diffusion rates.

In this argument we observe the same community at different tilts of its diffusion-rate distribution. At zero tilt we see the whole community. As the tilt increases, the slowest species takes a larger share of the mixture. The dissipation separates into a density term at zero tilt and an integral measuring the spatial variation of the tilted mean rate. The two terms are estimated separately.

We work under the model \eqref{eq:1.1} and assumptions (H). For Theorem A(ii) assume \(m>0\) and

\begin{equation}
\label{eq:4.0}
\frac{m_\sharp}{m_\flat}\le2,\qquad d_N/d_1=d_N\le\frac{209}{10}.
\end{equation}

\subsection{The mixture of rates}\label{sec:4.1}
To normalize \(m_\sharp\) to one, use the changes of variables

\begin{equation}
\label{eq:mixture-normalization}
\begin{gathered}\tilde m=\frac{m}{m_\sharp},\quad
\tilde u_i=\frac{u_i}{m_\sharp},\quad
\tilde\theta=\frac{\theta}{m_\sharp},\quad
\tau=m_\sharp t,\quad
y=\sqrt{m_\sharp}\,x\\
\theta_\flat=\min\tilde\theta,\qquad
\omega=\log(\tilde\theta/\theta_\flat).
\end{gathered}
\end{equation}
\noindent which
preserve the equations, the ratio \(S/\theta\), the diffusion rates \(1=d_1<d_2<\cdots<d_N\), and the selection conclusion. The tilded fields are evaluated on the dilated domain; \(x\) and \(y\) denote the old and new coordinates, respectively. Drop the tildes and write \(x,t\) for the new space and time coordinates throughout this section. The tilt does not rescale with time or density.

\begin{equation}
\label{eq:4.1.1}
\frac12\le m\le1,\qquad \frac12\le\theta\le1,\qquad q=\frac{199}{10},\qquad 0=\rho_1<\cdots<\rho_N\le q.
\end{equation}

Here the lower bounds on \(m,\theta\) and the upper bound on \(\rho_N\) follow from \eqref{eq:4.0}; the upper bound \(\theta\le1\) follows from the normalization and the resident equation. Define the normalized densities and their mixtures by

\begin{equation}
\label{eq:4.1.3}
\begin{gathered}
\lambda_i=1/d_i,\quad
\rho_i=d_i-1,\quad v_i=u_i/\theta,\quad
S=\sum_i u_i,\quad R=S/\theta-1,\\
h=\nabla\omega=\nabla\log\theta,\\
U(\sigma)=\sum_i e^{-\sigma\rho_i}v_i,\qquad U(0)=1+R.
\end{gathered}
\end{equation}

The parameter \(\sigma\) is the tilt parameter. At fixed \((x,t)\), the weights \(e^{-\sigma\rho_i}v_i/U(\sigma)\) define a probability law on the species indices and its pushforward \(\nu_\sigma\) on the rates. For a fixed species observable \(\zeta_i\), the expectation and its derivative are

\begin{equation}
\label{eq:4.1.5}
\begin{aligned}
\nu_\sigma&=\sum_i\frac{e^{-\sigma\rho_i}v_i}{U(\sigma)}\delta_{\rho_i},
&\mathbb E_\sigma[\zeta]&=\sum_i\frac{e^{-\sigma\rho_i}v_i}{U(\sigma)}\zeta_i,\\
\partial_\sigma\nu_\sigma&=-(\rho-M)\nu_\sigma,
&\partial_\sigma\mathbb E_\sigma[\zeta]&=-\operatorname{Cov}_\sigma(\zeta,\rho).
\end{aligned}
\end{equation}

These identities follow by differentiating the weights. We use the tilted mean and variance, the average log-gradient \(Y\), and the diffusion-weighted sum \(T\) of the log-gradients:

\begin{equation}
\label{eq:4.1.4}
\begin{aligned}
M &= \mathbb E_\sigma[\rho]=-\partial_\sigma\log U,\\
V &= \mathbb E_\sigma[(\rho-M)^2]=-\partial_\sigma M,\\
Y &= \mathbb E_\sigma[\nabla\log v_i]=\nabla\log U,\\
T &= \mathbb E_\sigma[\lambda_i^{-1}\nabla\log v_i]
     =(1+M)Y+\nabla M,\\
M(0)&=\frac{\sum_i\rho_i u_i}{S},\qquad Y(0)=\nabla\log(S/\theta),\\
T(0)&=(1+M(0))Y(0)+\nabla M(0).
\end{aligned}
\end{equation}

For \(t>0\) the tilted law charges the slowest and every faster rate by the strong maximum principle, so \(0<M<\rho_N\le q\) and \(V>0\). Commuting space and tilt derivatives yields

\begin{equation}
\label{eq:4.1.7}
\begin{aligned}
\partial_\sigma Y&=-\nabla M,\qquad \nabla V=-\partial_\sigma\nabla M,\\
\partial_\sigma T
 &=(1+M)\partial_\sigma Y-VY-\partial_\sigma^2Y\\
 &=-(1+M)\nabla M-VY-\nabla V .
\end{aligned}
\end{equation}

For example, \(\partial_\sigma Y=-\nabla M\) follows by differentiating \(\log U\); the weighted flux satisfies \(T=(1+M)Y-\partial_\sigma Y\). 
The decay estimates below ensure convergence of the tilt integrals, justify differentiation under the integral sign, and permit integration by parts in \(\sigma\) with no boundary contribution at \(+\infty\).

\begin{statement}\textup{\stmthead{Lemma}{lem:4.1.2}} (decay in the tilt).
For a compact \(\mathcal K\subset\overline\Omega\times(0,\infty)\) and each \(|\gamma|\le2\), uniformly on \(\mathcal K\),

\begin{equation}
\label{eq:4.1.8}
M+V+|\partial_v^\gamma M|+|\nabla M|+|\partial_\sigma^2Y|+|\partial_tM|
 \le C_{\mathcal K}e^{-\rho_2\sigma},\qquad |Y|+|T|\le C_{\mathcal K}.
\end{equation}

\end{statement}
\par\emph{Proof.}
The denominator \(U\) is bounded below by \(v_1\), which has positive minimum on \(\mathcal K\). The numerator of \(M\) and every differentiated term containing a positive rate include a factor \(e^{-\sigma\rho_i}\) with \(i\ge2\). Differentiating the finite sums and using boundedness of the solution and its derivatives on \(\mathcal K\) gives the estimates. In particular, dominated convergence justifies differentiation under the tilt integrals used below and gives the stated upper-limit cancellations. \(\square\)

\subsection{The entropy and its scale}\label{sec:4.2}
Write the entropy with a free mixture integrand. The algebra holds for any \(c_0>0\); for Theorem A(ii) we take \(c_0=199/200\):

\begin{equation}
\label{eq:4.2.2}
\begin{aligned}
\mathcal H&=\left\langle\theta^2\Psi(\omega,v)\right\rangle,\\
\Psi(\omega,v)&=\mu\bigl(R-\log(1+R)\bigr)
 +\int_0^\infty\varphi\bigl(\omega,M(\sigma,v)\bigr)\,d\sigma,\\
M(\sigma,v)&=-\partial_\sigma\log U(\sigma),\\
c_0&>0,\qquad \mu=\frac{c_0}{\theta}.
\end{aligned}
\end{equation}

At a fixed time the integrand uses the habitat \(\omega(x)\), the density deviation \(R(x)\), and the family \(\{M(\sigma,x):\sigma\ge0\}\). The scalar part uses \(S/\theta\); the mixture part uses \(\theta M\). We outline the strategy briefly here.

\begin{itemize}
\item \textbf{Dissipation bound.}
The calculation below gives \eqref{eq:4.3.5} from the no-flux system and its positive slowest-species equilibrium. After inserting the density reserve, the bound takes the form
\begin{equation}\label{eq:mixture-roadmap}
\begin{aligned}
-\frac{d}{dt}\mathcal{H}
&\ge c_0\left\langle (S-\theta)^2+\eta(\omega)\theta|Y(0)|^2
                 -(S-\theta)h\cdot Y(0)\right\rangle\\
&\quad+\left\langle\int_0^\infty\mathcal T\,d\psi\right\rangle .
\end{aligned}
\end{equation}
\item \textbf{Density inequality.}
The first line of \eqref{eq:mixture-roadmap} is \(c_0\mathcal B_\eta\). Apply Lemma~\ref{lem:3.6.1} directly to \(\mathcal B_\eta\), as in the proof of Lemma~\ref{lem:4.4.1}, with the nonconstant reserve
\(\eta(\omega)=0.99-0.49425/(\theta_\flat e^\omega)\).
This uses \(m_\sharp/\theta_\flat\le2\) in the original units and \(M(0)\le19.9\).
\item \textbf{Mixture dissipation.}
The second term of \eqref{eq:mixture-roadmap} is nonnegative by Sections~\ref{sec:4.5}--\ref{sec:4.6}. This uses the same habitat bound but needs \(0\le\rho_i\le19.9\) for every rate, not just a bound on \(M(0)\). The Bernstein check certifies the determinant at the two variance endpoints and the positivity of the correction denominator. The resulting lower bound on the tilt integral is \((2.4\times10^6)^{-1}\int_0^\infty|\nabla M|^2\,d\sigma\).
\end{itemize}

A prime denotes differentiation in \(M\) at fixed \(\omega\). For \(\varphi\), \(\partial_\omega\) fixes \(M\), and for \(\Psi\) it fixes \(v\). In these variables \(\theta=\theta_\flat e^\omega\). To combine the endpoint terms involving \(\nabla M(0)\) and \(M(0)h\), the required matching condition is
\begin{equation}
\label{eq:mixture-scale-match}
\varphi'+\partial_\omega\varphi'=M\varphi''.
\end{equation}

Indeed, it is equivalent to \(\frac{d}{d\omega}(\theta\varphi')=0\) along \(\theta M=s\). With \(\varphi(\omega,0)=0\), the resulting scale is

\begin{equation}
\label{eq:mixture-scale}
\varphi(\omega,M)=\theta^{-2}g(\theta M),\qquad s=\theta M.
\end{equation}

Take \(g(0)=g'(0)=0\), and leave \(g\) free until the interior terms have been collected. In particular \(\partial_\omega\varphi''=M\varphi'''\). Section~\ref{sec:4.3} derives the following choice by requiring \(1+M-\Lambda\), with \(\Lambda=-2\varphi''/\varphi'''\), to depend only on the habitat.

\begin{equation}
\label{eq:4.2.1}
g(s)=s-\log(1+s),\qquad
 \varphi(\omega,M)=\theta^{-2}g(\theta M),\qquad
 \theta=\theta_\flat e^\omega.
\end{equation}

Here \(g\) is the Volterra entropy written in the shifted variable \(s\). The same \(g\) appears in the density part at \(s=R\).

\subsection{The dissipation inequality}\label{sec:4.3}
\paragraph{The equation for the tilted total.}
Since \(d_i=1+\rho_i\), summing the population equations against \(e^{-\sigma\rho_i}\) gives
\begin{equation}
\label{eq:mixture-normalized-pde}
(\theta U)_t=\Delta\bigl[\theta(U-\partial_\sigma U)\bigr]+(m-S)\theta U .
\end{equation}
Both \(U\) and \(U-\partial_\sigma U\) have zero normal derivative. Using
\(U-\partial_\sigma U=(1+M)U\), \(\nabla(U-\partial_\sigma U)=UT\), and
\(\Delta\theta=\theta(\theta-m)\), we obtain
\begin{equation}
\label{eq:mixture-split}
(\log U)_t=\operatorname{div}T+(Y+2h)\cdot T+M\frac{\Delta\theta}{\theta}-\theta R .
\end{equation}

\paragraph{Differentiate the density and mixture terms.}
Write \(\mathcal H_{\rm den}\) and \(\mathcal H_{\rm mix}\) for the two terms of the entropy in \eqref{eq:4.2.2}. Since \(R_t=(1+R)(\log U(0))_t\), spatial integration by parts and
\(\nabla(\mu R)=\mu[(1+R)Y(0)-Rh]\) give
\[
\begin{aligned}
-\frac{d}{dt}\mathcal{H}_{\rm den}
&=-\big\langle\theta^2\mu R(\log U(0))_t\big\rangle\\
&=\left\langle\mu\theta^3R^2+\theta^2\left[
  \mu(Y(0)-Rh)\cdot T(0)-\mu R M(0)\frac{\Delta\theta}{\theta}
  \right]\right\rangle .
\end{aligned}
\]
For the mixture, \(M_t=-\partial_\sigma(\log U)_t\), so the common reaction drops out. In the divergence term, spatial integration by parts cancels the term with \(2h\) and uses
\(\nabla\varphi'=-\varphi''\partial_\sigma Y+(\partial_\omega\varphi')h\).
The habitat term integrates in \(\sigma\) by
\(\varphi'\partial_\sigma M=\partial_\sigma\varphi\), with
\(\varphi(\omega,0)=0\) and \(M\to0\) at infinity. Thus
\[
\begin{aligned}
-\frac{d}{dt}\mathcal{H}_{\rm mix}
&=\left\langle\theta^2\int_0^\infty
    \varphi'\partial_\sigma(\log U)_t\,d\sigma\right\rangle\\
&=\Bigg\langle\theta^2\int_0^\infty\Big[
  \varphi''\partial_\sigma Y\cdot\partial_\sigma T
  +\varphi'\partial_\sigma(Y\cdot T)
  -(\partial_\omega\varphi')h\cdot\partial_\sigma T\Big]\,d\sigma\\
&\hspace{8em}-\theta\varphi(\omega,M(0))\Delta\theta\Bigg\rangle .
\end{aligned}
\]

Adding the two identities and integrating the terms with \(\varphi'\) and
\(\partial_\omega\varphi'\) by parts in the tilt gives
\begin{equation}
\label{eq:mixture-differentiation}
\begin{aligned}
-\frac{d}{dt}\mathcal{H}&=\langle\mu\theta^3R^2\rangle+
 \left\langle\theta^2\left[\mathcal Q+h\cdot\mathcal J
 -(\mu R M(0)+\varphi(\omega,M(0)))\frac{\Delta\theta}{\theta}\right]\right\rangle .
\end{aligned}
\end{equation}
Here the upper boundary terms vanish by Lemma~\ref{lem:4.1.2} and
\(\varphi'(\omega,0)=\partial_\omega\varphi'(\omega,0)=0\). Using
\(\partial_\sigma\varphi'=-V\varphi''\) and
\(\partial_\sigma(\partial_\omega\varphi')=-V\partial_\omega\varphi''\) yields
\[
\begin{aligned}
\mathcal Q
 &= (\mu-\varphi'(\omega,M(0)))Y(0)\cdot T(0)\\
 &\quad+\int_0^\infty\varphi''\bigl(\partial_\sigma Y\cdot\partial_\sigma T
      +VY\cdot T\bigr)\,d\sigma,\\
\mathcal J
 &= [-\mu R+\partial_\omega\varphi'(\omega,M(0))]T(0)
       -\int_0^\infty V\,\partial_\omega\varphi''\,T\,d\sigma.
\end{aligned}
\]

\paragraph{The quadratic part \(\mathcal Q\).}
Now substitute the identities for \(T\) and \(\partial_\sigma T\) (see \eqref{eq:4.1.4} and \eqref{eq:4.1.7}):

\begin{equation}
\label{eq:mixture-Q-spatial}
\begin{aligned}
\mathcal Q
={}&\bigl(\mu-\varphi'(\omega,M(0))\bigr)
    \bigl[(1+M(0))|Y(0)|^2+Y(0)\cdot\nabla M(0)\bigr]\\
&+\int_0^\infty\varphi''\bigl[
  (1+M)(|\nabla M|^2+V|Y|^2)+2VY\cdot\nabla M
  +\nabla M\cdot\nabla V\bigr]\,d\sigma .
\end{aligned}
\end{equation}

In the last term, \(\nabla M\cdot\nabla V=-\frac12\partial_\sigma|\nabla M|^2\). Thus

\begin{equation}
\label{eq:mixture-Q-end}
\begin{aligned}
-\tfrac12\int_0^\infty\varphi''\,\partial_\sigma|\nabla M|^2\,d\sigma
 &=-\tfrac12[\varphi''|\nabla M|^2]_0^\infty
    -\tfrac12\int_0^\infty\varphi'''V|\nabla M|^2\,d\sigma\\
 &=\underbrace{\tfrac12\varphi''(\omega,M(0))|\nabla M(0)|^2}_{Q_{\mathrm{end}}}
    -\tfrac12\int_0^\infty\varphi'''V|\nabla M|^2\,d\sigma .
\end{aligned}
\end{equation}

\paragraph{The habitat correction.}
In the last term of \eqref{eq:mixture-differentiation}, integrate \(\Delta\theta\) by parts in space. In the next display and in the endpoint coefficients below, unmarked \(\varphi\) and its derivatives are evaluated at \(M(0)\).

\begin{equation}
\label{eq:mixture-habitat}
\begin{aligned}
&-\left\langle\theta(\mu M(0)R+\varphi)\Delta\theta\right\rangle\\
&=-\left\langle(c_0M(0)R+\theta\varphi)\Delta\theta\right\rangle\\
&=\left\langle
    [c_0R\nabla M(0)+c_0M(0)\nabla R+\nabla(\theta\varphi)]
      \cdot\nabla\theta
  \right\rangle\\
&=\left\langle\theta^2\left[
  (\mu R+\varphi')h\cdot\nabla M(0)
  +\mu M(0)(1+R)h\cdot Y(0)
  +(\varphi+\partial_\omega\varphi)|h|^2
  \right]\right\rangle .
\end{aligned}
\end{equation}

\paragraph{Collect the endpoint terms.}
Set \[f=\varphi''(\omega,M(0)), \qquad L=\mu-\varphi'(\omega,M(0)), \quad \text{ and } \quad \widetilde B=\nabla M(0)+M(0)h.\] The \(\mu R\) terms multiplying \(h\cdot\nabla M(0)\) cancel between \(\mathcal J\) and the habitat correction. Condition \eqref{eq:mixture-scale-match} then makes that coefficient \(M(0)f\), which completes the square with \(Q_{\mathrm{end}}\):

\begin{equation}
\label{eq:mixture-endpoint-square}
\begin{aligned}
\tfrac12 f|\nabla M(0)|^2
 &+(\partial_\omega \varphi'+\varphi')h\cdot\nabla M(0)
 +(\varphi+\partial_\omega \varphi)|h|^2\\
 &=\tfrac12 f|\widetilde B|^2
 +(\varphi+\partial_\omega \varphi-\tfrac12M(0)^2 f)|h|^2,\\
\varphi+\partial_\omega \varphi-\tfrac12M(0)^2 f
 &=-\tfrac12\int_0^{M(0)} M^2\varphi'''(\omega,M)\,dM
  =-\tfrac12\int_0^\infty M^2\varphi'''V\,d\sigma .
\end{aligned}
\end{equation}

The last equality follows by differentiating \(\varphi+\partial_\omega\varphi-\frac12M^2\varphi''\) in \(M\), using \eqref{eq:mixture-scale-match} and the vanishing at zero. The remaining coefficient of \(h\cdot Y(0)\) is

\begin{equation}
\label{eq:mixture-habitat-cross}
\begin{aligned}
&(1+M(0))(-\mu R+\partial_\omega \varphi')
    +\mu M(0)(1+R)-M(0) L\\
&\qquad =-\mu R-\varphi'+M(0)(1+M(0))f
  .
\end{aligned}
\end{equation}

Here subtracting \(M(0)L\) accounts for writing the mixed term from \(\mathcal Q\) using \(\widetilde B\). Combining the three pieces and completing the interior square gives the exact identity

\begin{equation}
\label{eq:mixture-exact}
\begin{aligned}
-\frac{d}{dt}\mathcal{H}=\langle\mu\theta^3R^2\rangle
+\Big\langle\theta^2\Big[&
 L((1+M(0))|Y(0)|^2+Y(0)\cdot\widetilde B)+\tfrac12 f|\widetilde B|^2\\
 &+(-\mu R-\varphi'+M(0)(1+M(0))f)h\cdot Y(0)+I_1
 \Big]\Big\rangle,\\
I_1=\int_0^\infty\Big\{&\varphi''(1+M)|\nabla M|^2\\&-\tfrac12\varphi'''V|\nabla M+\Lambda Y+Mh|^2\\&+\varphi''V(1+M-\Lambda)(|Y|^2+2M/\Lambda\, h\cdot Y)\Big\}\,d\sigma,
\end{aligned}
\end{equation}

where the completion uses \(\Lambda=-2\varphi''/\varphi'''=-2g''(s)/(\theta g'''(s))\). For the chosen \(g\) this is positive.

\paragraph{Choose the Volterra integrand.}
In the last term of \eqref{eq:mixture-exact}, we want \(1+M-\Lambda\) to depend only on the habitat. Impose \(M-\Lambda=C(\theta)\). In the scale \(s=\theta M\), this gives

\begin{equation}
\label{eq:mixture-entropy-ansatz}
s+\frac{2g''(s)}{g'''(s)}=\theta C(\theta).
\end{equation}

We impose \eqref{eq:mixture-entropy-ansatz} for every \(s>0\) and every \(\theta\in[1/2,1]\), with the two variables chosen independently. Since the left side depends only on \(s\) and the right side only on \(\theta\), both are constant. Choose the constant \(-1\), so the residual factor vanishes at \(\theta=1\). Then \(-2g''/g'''=1+s\) and \(g''(0)=1\) yield \(g''(s)=(1+s)^{-2}\); integrating with \(g(0)=g'(0)=0\) gives \eqref{eq:4.2.1}. In particular

\begin{equation}
\label{eq:4.3.1}
\Lambda=M+\theta^{-1},\qquad
\varphi'=\frac{M}{1+\theta M},\qquad
\varphi''=(1+\theta M)^{-2},\qquad
\varphi'''=-2\theta(1+\theta M)^{-3}.
\end{equation}

The entropy is nonnegative. Moreover \(0\le\varphi\le M^2/2\), and its time derivative is bounded by \(M|\partial_t M|\). Lemma~\ref{lem:4.1.2} therefore justifies the differentiated integrals on every compact positive-time interval.

In \eqref{eq:mixture-exact}, collect the explicit density terms using \(\mu=c_0/\theta\). In particular, \(-\mu R-\varphi'+M(0)(1+M(0))f=-\mu R+\theta^{-2}(1-\theta)(M(0)/\Lambda(0))^2\). This gives

\begin{equation}
\label{eq:mixture-specialized}
\begin{aligned}
-\frac{d}{dt}\mathcal{H}
&=c_0\left\langle(S-\theta)^2-(S-\theta)h\cdot Y(0)\right\rangle\\
&\quad +\left\langle
   \theta^2\left[
      L\bigl((1+M(0))|Y(0)|^2+Y(0)\cdot\widetilde B\bigr)
      +\tfrac12 f|\widetilde B|^2+I_1
   \right]\right.\\
&\qquad\qquad\left.
   +(1-\theta)\left(\frac{M(0)}{\Lambda(0)}\right)^2 h\cdot Y(0)
   \right\rangle .
\end{aligned}
\end{equation}

\paragraph{Correct the interior integral.}
Change the tilt coordinate by \(d\psi=\Lambda\,d\sigma\), with \(\psi=0\) at \(\sigma=0\). Then

\begin{equation}
\label{eq:4.3.2}
\begin{aligned}
Z&=\partial_\psi Y,\qquad \nabla M=-\partial_\sigma Y=-\Lambda\partial_\psi Y=-\Lambda Z,\\
\partial_\psi(M/\Lambda)&=-\frac{V}{\theta\Lambda^3}.
\end{aligned}
\end{equation}

The integral in \eqref{eq:mixture-exact} becomes

\begin{equation}
\label{eq:mixture-uncorrected}
\begin{aligned}
\theta^2 I_1
 &=\int_0^\infty\left[
 \frac{1+M}{\Lambda}|Z|^2+\frac{V}{\Lambda^2}
     \left|Z-Y-\frac{M}{\Lambda}h\right|^2\right]\,d\psi\\
 &\quad+(1-\theta)\int_0^\infty\partial_\psi(M/\Lambda)
       \left(|Y|^2+2\frac{M}{\Lambda}\,h\cdot Y\right)\,d\psi .
\end{aligned}
\end{equation}

For now take a \(C^1\) correction \(p=p(M/\Lambda,\theta)\) such that

\begin{equation}
\label{eq:mixture-weight}
w^{-1}=1+\frac{pV}{\theta\Lambda^2M}\ge\delta_w>0.
\end{equation}

For example \(p=0\) is admissible at this stage. Section~\ref{sec:4.5} chooses the correction that gives a positive lower bound. Integrate by parts in the last term of \eqref{eq:mixture-uncorrected}. The primitive uses
\(2(M/\Lambda)\partial_\psi(M/\Lambda)=\partial_\psi((M/\Lambda)^2)\).
Insert the weighted exact derivative below. Both upper-limit terms vanish by Lemma~\ref{lem:4.1.2} and boundedness of \(w\); the added lower-limit square is nonnegative because \(\theta\le1\).

\begin{equation}
\label{eq:mixture-interior-bound}
\begin{aligned}
\theta^2 I_1
&=\int_0^\infty\biggl[
  \frac{1+M}{\Lambda}|Z|^2
  +\frac{V}{\Lambda^2}\left|Z-Y-\frac{M}{\Lambda}h\right|^2\\
&\qquad\qquad
  -2(1-\theta)\frac{M}{\Lambda}\left(Y+\frac{M}{2\Lambda}h\right)\cdot Z
  \biggr]\,d\psi\\
&\quad -(1-\theta)\left[\frac{M}{\Lambda}|Y|^2+\left(\frac{M}{\Lambda}\right)^2 h\cdot Y\right]_{\psi=0}\\
&=\int_0^\infty\mathcal T\,d\psi
 -(1-\theta)\left[\frac{M}{\Lambda}|Y|^2+\left(\frac{M}{\Lambda}\right)^2 h\cdot Y\right]_{\psi=0}\\
&\quad +(1-\theta)\left[\frac{M}{\Lambda}w
                   \left|Y+\frac{M}{2\Lambda}h\right|^2\right]_{\psi=0}\\
&\ge \int_0^\infty\mathcal T\,d\psi
 -(1-\theta)\left[\frac{M}{\Lambda}|Y|^2+\left(\frac{M}{\Lambda}\right)^2 h\cdot Y\right]_{\psi=0}.
\end{aligned}
\end{equation}

Here the corrected integrand is

\begin{equation}
\label{eq:4.3.3}
\begin{aligned}
\mathcal T
&=\frac{1+M}{\Lambda}|Z|^2
  +\frac{V}{\Lambda^2}\left|Z-Y-\frac{M}{\Lambda}h\right|^2\\
&\quad -2(1-\theta)\frac{M}{\Lambda}
              \left(Y+\frac{M}{2\Lambda}h\right)\cdot Z\\
&\quad +(1-\theta)\partial_\psi
   \left[\frac{M}{\Lambda}w\left|Y+\frac{M}{2\Lambda}h\right|^2\right].
\end{aligned}
\end{equation}

\paragraph{Read off the density coefficient.}
Recall \(L=\mu-\varphi'(\omega,M(0))\), \(f=(1+\theta M(0))^{-2}\), and \(\widetilde B=\nabla M(0)+M(0)h\). Complete the remaining endpoint square:

\begin{equation}
\label{eq:4.3.4}
\begin{aligned}
&L\bigl((1+M(0))|Y(0)|^2+Y(0)\cdot\widetilde B\bigr)+\tfrac12 f|\widetilde B|^2\\
&\quad=\tfrac12 f\bigl|\widetilde B+(L/f)Y(0)\bigr|^2
       +\left[L(1+M(0))-\tfrac{L^2}{2f}\right]|Y(0)|^2,\\
&\theta^2\left[L(1+M(0))-\tfrac{L^2}{2f}\right]
   =\theta c_0c+(1-\theta)\frac{M(0)}{\Lambda(0)},\\
&c=1-\frac{c_0}{2\theta}
      -\frac{(1-c_0)^2M(0)(2+\theta M(0))}{2c_0}.
\end{aligned}
\end{equation}

Insert \eqref{eq:mixture-interior-bound} and \eqref{eq:4.3.4} into \eqref{eq:mixture-specialized}. The two lower-limit terms cancel the extra \(|Y(0)|^2\) and \(h\cdot Y(0)\) terms. With \(W=Y(0)\) in the common density notation \eqref{eq:2.1}, this proves the following bound.

\begin{statement}\textup{\stmthead{Lemma}{lem:4.3.1}} (dissipation bound).
For a positive bounded weight as in \eqref{eq:mixture-weight}, \(\mathcal H\) is finite, nonnegative, and continuously differentiable for \(t>0\), and

\begin{equation}
\label{eq:mixture-strong}
-\frac{d}{dt}\mathcal{H}
\ge c_0\mathcal B_c
+\left\langle \tfrac12\theta^2 f\,|\widetilde B+(L/f)Y(0)|^2
             +\int_0^\infty\mathcal T\,d\psi\right\rangle.
\end{equation}

\end{statement}
Dropping the endpoint square leaves the two terms used to prove selection:

\begin{equation}
\label{eq:4.3.5}
\begin{aligned}
-\frac{d}{dt}\mathcal{H}
&\ge c_0\left\langle (S-\theta)^2
       +c\,\theta|Y(0)|^2-(S-\theta)h\cdot Y(0)\right\rangle\\
&\quad+\left\langle\int_0^\infty\mathcal T\,d\psi\right\rangle .
\end{aligned}
\end{equation}

The first is estimated by the same density inequality used for the nested-group functional. To estimate the second, we will choose \(p\) using the variance and third moment of the tilted rates. The stronger form \eqref{eq:mixture-strong} is retained for the additional gradient conclusion in Section~\ref{sec:4.7}.

\subsection{The density inequality}\label{sec:4.4}
\par The first line of \eqref{eq:4.3.5} is \(c_0\mathcal B_c\), where \(\mathcal B_c=\bigl\langle (S-\theta)^2+c\,\theta|Y(0)|^2-(S-\theta)\,h\cdot Y(0)\bigr\rangle\) is \(\mathcal B_\eta\) of \eqref{eq:3.6.2} with \(c\) in place of \(\eta\), and \(c\) is the coefficient of \eqref{eq:4.3.4}. The goal of this step is the following density inequality.\par
\begin{statement}\textup{\stmthead{Lemma}{lem:4.4.1}} (density inequality for Theorem A(ii)). Assume \eqref{eq:4.0}. There is a constant \(c_1>0\) such that for \(t>0\)
\begin{equation}
\mathcal B_c=\Bigl\langle (S-\theta)^2+c\,\theta|Y(0)|^2-(S-\theta)\,h\cdot Y(0)\Bigr\rangle\ \ge\ c_1\bigl\langle (S-\theta)^2+\theta|Y(0)|^2\bigr\rangle.
\label{eq:4.4.1}
\end{equation}
One may take \(c_1=\frac3{16000}\).\end{statement}
\par \emph{Proof of Lemma~\ref{lem:4.4.1}.} We apply Lemma~\ref{lem:3.6.1} with a reserve \(\eta(\omega)\) equal to a lower bound for \(c\) written as a function of the log-height. This takes three steps.\par
\begin{addedproof}
\par \emph{Step 1: A lower bound for \(c\).} By \eqref{eq:4.3.4}, with \((1-c_0)^2/c_0=\frac1{39800}\), \(2\theta c=2\theta-c_0-\theta M(0)(2+\theta M(0))/39800\) decreases in \(M(0)\). Since \(0\le M(0)\le q\) by \eqref{eq:4.1.1}, it takes its minimal value at \(M(0)=q=\frac{199}{10}\), namely \(k(\theta):=2\theta-c_0-\theta q(2+\theta q)/39800\). Put \(A_0(\theta)=1.98\theta-0.9885\). Then for \(0\le M(0)\le q\) and \(\frac12\le\theta\le1\),
\begin{equation}
2\theta c\ \ge\ k(\theta)\ \ge\ A_0(\theta),\qquad\text{hence}\qquad c\ \ge\ \frac{A_0(\theta)}{2\theta}\ \ge\ \frac3{2000}.
\label{eq:4.4.2}
\end{equation}
The second inequality holds because \(k\) is concave and exceeds the linear function \(A_0\) at both ends: \(k(\frac12)=0.0020125>0.0015=A_0(\frac12)\) and \(k(1)=0.99405>0.9915=A_0(1)\). The last holds because \(A_0/(2\theta)=0.99-0.49425/\theta\) increases in \(\theta\).\par
\end{addedproof}

\begin{addedproof}
\par \emph{Step 2: The variable coefficient and its integral.} Let \(\omega=\log(\theta/\theta_\flat)\in[0,\Theta]\), \(\Theta=\log(\theta_\sharp/\theta_\flat)\), be the log-height of §\ref{sec:3.6}, and put \(b=\theta_\flat\). Then \(\theta=b\,e^{\omega}\), and as \(m_\flat\le\theta\le1\), \eqref{eq:4.1.1} gives \(\frac12\le b\le\theta\le1\) for \(\omega\in[0,\Theta]\). Define
\[
\eta(\omega)=\frac{A_0(\theta)}{2\theta}=0.99-\frac{0.49425}{\theta},\qquad \theta=b\,e^{\omega}.
\]
By Step 1, \(\eta\) is continuous and increasing on \([0,\Theta]\), with values in \([\eta_\flat,\infty)\), \(\eta_\flat=\frac3{2000}\); and by \eqref{eq:4.4.2}, \(c(x,t)\ge\eta(\omega(x))\) for every \(x\in\Omega\) and \(t>0\). Since \(d\omega=d\theta/\theta\) and \(4\eta=2A_0(\theta)/\theta\), the function \(\mathcal G\) of \eqref{eq:3.6.1} is
\begin{equation}
\mathcal G(\omega)=\int_b^\theta\frac{d\vartheta}{2A_0(\vartheta)}=\frac1{3.96}\log\frac{A_0(\theta)}{A_0(b)}\ \le\ \frac1{3.96}\log\bigl(1320\theta-659\bigr),
\label{eq:4.4.3}
\end{equation}
where the inequality uses \(A_0(b)\ge A_0(\frac12)=\frac3{2000}\) (\(A_0\) increases and \(b\ge\frac12\)) and \(\frac{2000}3A_0(\theta)=1320\theta-659\).\par
\par \emph{Step 3: The density bound.} Since \(m\le1\) and \(\theta<1\), \(\bigl(\frac m\theta-1\bigr)^+\le\frac1\theta-1\). By \eqref{eq:4.4.3},
\[
3.96\Bigl(\frac m\theta-1\Bigr)^+\mathcal G(\omega)\ \le\ \Bigl(\frac1\theta-1\Bigr)\log y,\qquad y=1320\theta-659\in[1,661]\ \ (\theta\ge b\ge\tfrac12).
\]
By concavity of the logarithm (tangent at \(y=75\)), \(\log y\le\log75+\frac {y-75}{75}<3.32+\frac y{75}\) (\(\log75=4.3174\ldots\)), and \(3.32+\frac{1320\theta-659}{75}=\frac{264\theta-82}{15}\). Multiplying by \(\frac1\theta-1>0\), and then using the arithmetic--geometric mean inequality \(264\theta+\frac{82}\theta\ge2\sqrt{21648}\),
\begin{equation}
\Bigl(\frac1\theta-1\Bigr)\log y\ \le\ \frac{346-\bigl(264\theta+\frac{82}\theta\bigr)}{15}\ \le\ \frac{346-2\sqrt{21648}}{15}\ <\ 3.454,
\label{eq:4.4.4}
\end{equation}
since \(21648>147.1^2=21638.41\). Hence the quantity \(\kappa_\eta\) of \eqref{eq:3.6.1} satisfies \(\kappa_\eta\le\frac{3.454}{3.96}<0.873\).\par
\par \textbf{Conclusion.} Since \(c\ge\eta(\omega(x))\) pointwise (Step 2) and \(\theta|Y(0)|^2\ge0\), \(\mathcal B_c\ge\mathcal B_\eta\); for \(t>0\), \(S(\cdot,t)\in C^1(\overline\Omega)\) and \(S>0\). Take \(\epsilon=\frac17\): then \((1+\epsilon)\kappa_\eta<\frac87\cdot0.873<0.998\), so \(1-(1+\epsilon)\kappa_\eta>\frac1{500}\), while \(\epsilon\,\eta_\flat/(1+\epsilon)=\eta_\flat/8=\frac3{16000}\). Lemma~\ref{lem:3.6.1} gives \eqref{eq:4.4.1} with \(c_1=\frac3{16000}\). \(\square\)\par
\end{addedproof}

\par With the variable reserve $\eta(\omega)$, the factor \(1/\theta-1\) decreases to zero as \(\mathcal G\) increases. The two factors of $\kappa_\eta$ balance each other. Separate upper bounds give \(1\cdot1.64>1\). Estimate \eqref{eq:4.4.4} bounds their product by \(0.873<1\). Resource contrast ensures \(\theta,b\ge1/2\) and \(m/\theta\le1/\theta\), and the rate condition gives \(M(0)\le q\).

\par Figure~\ref{fig:reserve-balance} illustrates the balance between the two factors.

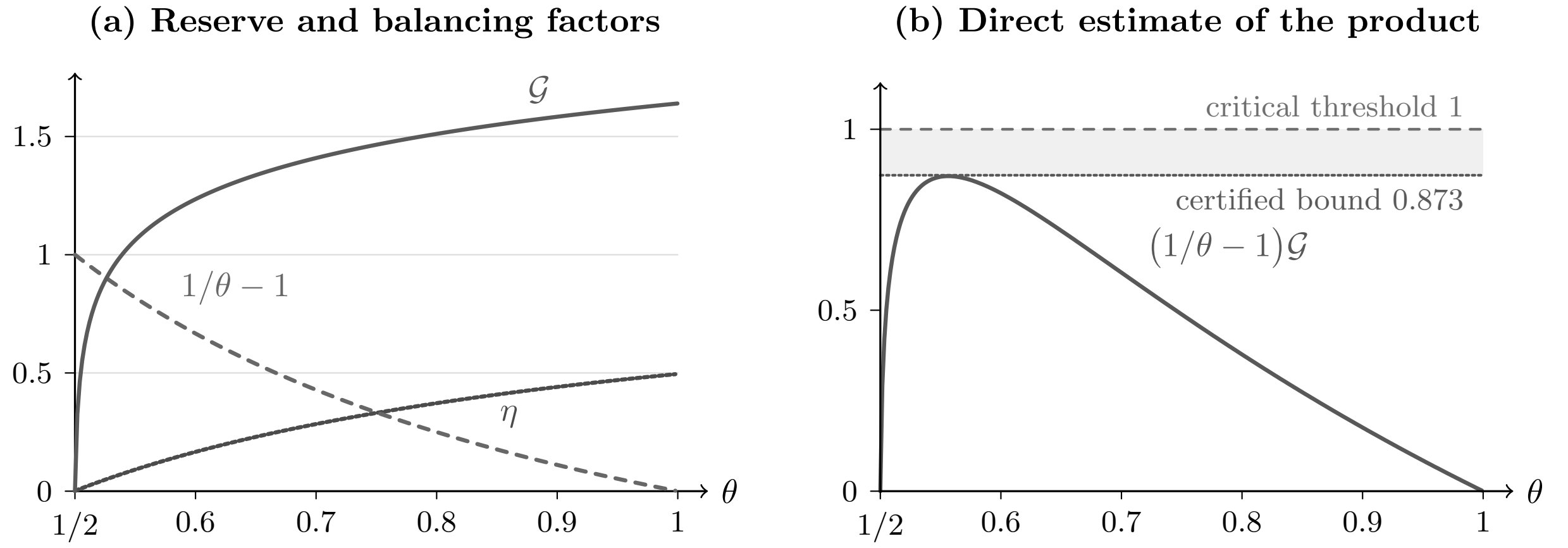
\begin{figure}[!htbp]
\centering
\resizebox{\linewidth}{!}{
\begin{tikzpicture}[font=\small,line cap=round,line join=round]
\begin{scope}[x=12.5cm,y=2.45cm]
  \foreach \yy in {.5,1,1.5}
     \draw[figGuide!24,thin] (0,\yy)--(.5,\yy);
  \draw[->,semithick] (0,0)--(.525,0) node[right] {$\theta$};
  \draw[->,semithick] (0,0)--(0,1.77);
  \foreach \x/\lab in {0/{1/2},.1/0.6,.2/0.7,.3/0.8,.4/0.9,.5/1} {
    \draw (\x,0)--++(0,-.032) node[below,font=\footnotesize] {$\lab$};
  }
  \foreach \y/\lab in {0/0,.5/0.5,1/1,1.5/1.5} {
    \draw (0,\y)--++(-.008,0) node[left,font=\footnotesize] {$\lab$};
  }
  \draw[figNested,very thick,densely dotted]
    plot[domain=.5:1,samples=200,variable=\xx] ({\xx-.5},{.99-.49425/\xx});
  \draw[figFactor,very thick,dashed]
    plot[domain=.5:1,samples=200,variable=\xx] ({\xx-.5},{1/\xx-1});
  \draw[figMixture,very thick]
    plot[domain=.5:1,samples=250,variable=\xx] ({\xx-.5},{ln(1320*\xx-659)/3.96});
  \node[figNested,below] at (.36,{.99-.49425/.86}) {$\eta$};
  \node[figFactor,anchor=south west] at (.077,{1/.577-1}) {$1/\theta-1$};
  \node[figMixture,above left] at (.405,{ln(1320*.905-659)/3.96}) {$\mathcal G$};
  \node[anchor=west,font=\small\bfseries] at (0,1.98) {(a) Reserve and balancing factors};
\end{scope}
\begin{scope}[shift={(8.35cm,0)},x=12.5cm,y=3.75cm]
  \fill[figProduct!9] (0,.873) rectangle (.5,1);
  \draw[figGuide,thick,dashed] (0,1)--(.5,1);
  \draw[figProduct,densely dotted,thick] (0,.873)--(.5,.873);
  \draw[figProduct,very thick]
    plot[domain=.5:1,samples=300,variable=\xx] ({\xx-.5},{(1/\xx-1)*ln(1320*\xx-659)/3.96});
  \draw[->,semithick] (0,0)--(.525,0) node[right] {$\theta$};
  \draw[->,semithick] (0,0)--(0,1.13);
  \foreach \x/\lab in {0/{1/2},.1/0.6,.2/0.7,.3/0.8,.4/0.9,.5/1} {
    \draw (\x,0)--++(0,-.021) node[below,font=\footnotesize] {$\lab$};
  }
  \foreach \y/\lab in {0/0,.5/0.5,1/1} {
    \draw (0,\y)--++(-.008,0) node[left,font=\footnotesize] {$\lab$};
  }
  \node[figGuide,anchor=south east,font=\footnotesize] at (.495,1) {critical threshold $1$};
  \node[figProduct,anchor=north east,font=\footnotesize] at (.495,.873) {certified bound $0.873$};
  \node[figProduct,anchor=south west] at (.21,{(1/.71-1)*ln(1320*.71-659)/3.96}) {$\bigl(1/\theta-1\bigr)\mathcal G$};
  \node[anchor=west,font=\small\bfseries] at (0,1.294) {(b) Direct estimate of the product};
\end{scope}
\end{tikzpicture}}
\caption{The balance in the density criterion of Section~\ref{sec:4.4}. At \(b=1/2\), the reserve \(\eta\) increases and \(\mathcal G=\log(1320\theta-659)/3.96\) is the upper envelope for all \(b\ge1/2\). The decreasing factor \(1/\theta-1\) compensates for the increasing \(\mathcal G\). Their separate upper bounds give \(1\cdot1.64>1\), while the product stays below the certified bound \(0.873\) of \eqref{eq:4.4.4}.}
\label{fig:reserve-balance}
\end{figure}

\subsection{The variance correction}\label{sec:4.5}
Fix \((x,t)\) with \(t>0\). By (H) and the strong maximum principle, the tilted law charges every rate at each finite tilt. Thus \(0<M<\rho_N\) and \(V>0\). We use \(\theta\in[1/2,1]\) and \(0\le\rho_i\le q\) for every species, not just a bound on the mean.

\begin{statement}\textup{\stmthead{Lemma}{lem:4.5.1}} (mixture dissipation). With the correction \eqref{eq:4.5.8} under \eqref{eq:4.0}, \(0<w\le4180\) and

\begin{equation}
\label{eq:4.5.1}
\int_0^\infty\mathcal T\,d\psi
 \ge\frac1{106000}\int_0^\infty |Z|^2\,d\psi
 =\frac1{106000}\int_0^\infty\frac{|\nabla M|^2}{\Lambda}\,d\sigma
 \ge\frac1{2.4\times10^6}\int_0^\infty|\nabla M|^2\,d\sigma .
\end{equation}

\end{statement}

\paragraph{The moment estimate.}
Taking expectation of the nonnegative quantity \(\rho(q-\rho)\) gives \(V\le M(q-M)\). Let
\(K=\mathbb E_\sigma[\rho^2]/M=M+V/M\), the mean under the size-biased law \(\rho\,\nu_\sigma/M\). In particular \(K\le q\).

\begin{statement}\textup{\stmthead{Lemma}{lem:4.5.2}} (size-biased mean).
Along the tilt,

\begin{equation}
\label{eq:4.5.2}
\begin{aligned}
\partial_\sigma K
&=\frac{(\mathbb E_\sigma[\rho^2])^2-M\mathbb E_\sigma[\rho^3]}{M^2},
&\quad \partial_\sigma(M/\Lambda)&=-\frac{V}{\theta\Lambda^2},\\
0\le\partial_{(M/\Lambda)}K
&=\theta\Lambda^2
 \frac{M\mathbb E_\sigma[\rho^3]-(\mathbb E_\sigma[\rho^2])^2}{M^2 V}
 \le \theta\Lambda^2\,\frac{q(q-K)}{M(q-M)}.
\end{aligned}
\end{equation}

\end{statement}
\emph{Proof.}
Differentiate the quotient defining \(K\) using \eqref{eq:4.1.5}. Cauchy--Schwarz gives
\((\mathbb E_\sigma[\rho^2])^2\le M\mathbb E_\sigma[\rho^3]\).
For the opposite bound on the difference, minimize \(\mathbb E_\sigma[(q-\rho)(\rho-a)^2]\) over \(a\in\mathbb R\) and rearrange:

\begin{equation}
\label{eq:mixture-third-moment}
\begin{aligned}
\mathbb E_\sigma[\rho^3]
&\le q\,\mathbb E_\sigma[\rho^2]
 -\frac{(qM-\mathbb E_\sigma[\rho^2])^2}{q-M},\\
M\mathbb E_\sigma[\rho^3]-(\mathbb E_\sigma[\rho^2])^2
&\le\frac{qM(q-K)V}{q-M}.
\end{aligned}
\end{equation}

At fixed \(x,t\), \(M/\Lambda\) decreases strictly when \(V>0\), and the chain rule is

\begin{equation}
\label{eq:mixture-ratio-derivative}
\partial_{(M/\Lambda)}
=\frac{1}{\partial_\sigma(M/\Lambda)}\,\partial_\sigma
=-\frac{\theta\Lambda^2}{V}\,\partial_\sigma.
\end{equation}

This proves \eqref{eq:4.5.2}. \(\square\)

\paragraph{The quadratic lower bound.}
Recall \(Z=-\Lambda^{-1}\nabla M\) from \eqref{eq:4.3.2}. Denote the shifted gradient in \eqref{eq:4.3.3} by \(Z_2=Y+\frac{M}{2\Lambda}h\), and put \(X=(1-\theta)V/(\theta\Lambda^3)\). We will show

\begin{equation}
\label{eq:4.5.6}
\begin{aligned}
\mathcal T\ge\widetilde{\mathcal T}
&=\frac{1+M}{\Lambda}|Z|^2-2Xw(1+p)Z_2\cdot Z\\
&\quad+Xw^2|Z_2|^2\left[
 \frac{1+M}{\Lambda}-\frac M\Lambda p
 +\frac{V}{\Lambda M}\left(
   \left(1-3\frac M\Lambda\right)p
   +\frac M{\theta\Lambda^2}\partial_{(M/\Lambda)}p\right)\right.\\
&\qquad\qquad\left.+
  \min\{p,0\}\frac q\Lambda\left(1-\frac{V}{M(q-M)}\right)
 \right].
\end{aligned}
\end{equation}

It then suffices to bound \(\int_0^\infty\widetilde{\mathcal T}\,d\psi\) from below.

First differentiate \(Z_2\), use \(1-w=wpV/(\theta\Lambda^2M)\) in the mixed term, and complete the variance square:

\begin{equation}
\label{eq:mixture-variance-square}
\begin{aligned}
\partial_\psi Z_2
 &=Z-\frac{V}{\theta\Lambda^2 M}
       \left(Y+\frac{M}{\Lambda}h-Z_2\right),\\
\mathcal T
 &=\frac{1+M}{\Lambda}|Z|^2-2Xw(1+p)Z_2\cdot Z\\
 &\quad+Xw^2|Z_2|^2\left[\frac{1+M}{\Lambda}
     +\partial_{(M/\Lambda)}\!\left(\frac{pV}{\theta\Lambda^3}\right)\right]\\
 &\quad+\frac{V}{\Lambda^2}
 \left|Y+\frac{M}{\Lambda}h-Z-\frac{(1-\theta)w}{\theta\Lambda}Z_2\right|^2.
\end{aligned}
\end{equation}

To estimate the coefficient of \(|Z_2|^2\), use
\(pV/(\theta\Lambda^3)=\theta p(M/\Lambda)(1-M/\Lambda)^2(K-M)\).
The only new derivative is that of \(K\):

\begin{equation}
\label{eq:4.5.5}
\begin{aligned}
\partial_{(M/\Lambda)}\!\left(\frac{pV}{\theta\Lambda^3}\right)
 &=-\frac M\Lambda p
 +\frac{V}{\Lambda M}
 \left[\left(1-3\frac M\Lambda\right)p
    +\frac{M}{\theta\Lambda^2}\partial_{(M/\Lambda)}p\right]
 +\frac{Mp}{\theta\Lambda^3}\partial_{(M/\Lambda)}K,\\
\frac{Mp}{\theta\Lambda^3}\partial_{(M/\Lambda)}K
 &\ge \min\{p,0\}\frac q\Lambda\left(1-\frac{V}{M(q-M)}\right).
\end{aligned}
\end{equation}

The last line follows from the lower bound in \eqref{eq:4.5.2} for \(p\ge0\) and its upper bound for \(p<0\), with
\((q-K)/(q-M)=1-V/[M(q-M)]\).
Drop the square in \eqref{eq:mixture-variance-square} and apply this coefficient bound to get \eqref{eq:4.5.6}.

\paragraph{Reduce to two variance endpoints.}
For \(X>0\) let \(\widetilde F\) be the determinant of the two-by-two matrix of \(\widetilde{\mathcal T}\) divided by \(Xw^2\). Equivalently, multiply the bracket in \eqref{eq:4.5.6} by \((1+M)/\Lambda\) and subtract \(X(1+p)^2\). This formula extends to \(X=0\), when \(\widetilde{\mathcal T}=(1+M)|Z|^2/\Lambda\). At fixed \(M,\theta\), the formula for \(\widetilde F\) and the denominator \(w^{-1}\) are affine in \(V\). It suffices to bound them at \(V=0\) and \(V=M(q-M)\):

\begin{equation}
\label{eq:4.5.7}
\begin{aligned}
\left.\widetilde F\right|_{V=M(q-M)}&=F_*,\\
\left.\widetilde F\right|_{V=0}
 &=\frac{1+M}{\Lambda}
 \begin{cases}
 \dfrac{1+M}{\Lambda}-\dfrac M\Lambda p, &p\ge0,\\
 \dfrac{1+M}{\Lambda}+p\dfrac{q-M}{\Lambda}, &p<0 .
 \end{cases}
\end{aligned}
\end{equation}

Here \(F_*\) is the value at the upper variance endpoint; the moment correction vanishes there. To see what remains to prove, suppose for now that \(\widetilde F\) has a uniform positive lower bound. Completing the square in \(Z_2\) gives

\begin{equation}
\label{eq:mixture-Schur-bound}
\mathcal T\ge\widetilde{\mathcal T}
 \ge\frac{(1+M)\widetilde F}{\Lambda[\widetilde F+X(1+p)^2]}|Z|^2 .
\end{equation}

The polynomial choice below supplies \(\widetilde F>1/17473\) and bounds \(X(1+p)^2\) from above.

\paragraph{Choose and verify the correction.}
Take

\begin{equation}
\label{eq:4.5.8}
\begin{aligned}
p&=10^{-6}\sum_{j=0}^{12}\sum_{\ell=0}^{2}
      c_{j\ell} T_j\left(2\frac{M}{\Lambda}\frac{1+q\theta}{q\theta}-1\right)
                 T_\ell(3-4\theta),\\
|p|&\le10^{-6}\sum_{j,\ell}|c_{j\ell}|=1.02501 .
\end{aligned}
\end{equation}

where \(T_j(\cos a)=\cos(ja)\) are Chebyshev polynomials and \(c_{j\ell}\) are the integers in Table B.1. The two arguments of the polynomials are in \([-1,1]\). The Bernstein bounds of Lemma~\ref{lem:4.6.1} control \(F_*\), both factors at the zero-variance endpoint, and \(w^{-1}\) at the upper variance endpoint. By affineness in \(V\), with \(D=2+2q\theta\), they give

\begin{equation}
\label{eq:4.5.10}
\begin{aligned}
w^{-1}&\ge\frac1{4180},&
\widetilde F&\ge\min\left\{\frac1{10D^2},\frac1{200D}\right\}
                  >\frac1{17473},\\
X(1+p)^2&\le\frac q{27}(1+1.02501)^2<3.03,&
\frac{(1+M)\widetilde F}{\Lambda[\widetilde F+X(1+p)^2]}
&>\frac1{106000}.
\end{aligned}
\end{equation}

Here \(X\le q/27\) follows from \(V\le M(q-M)\), \(\theta(1-\theta)\le1/4\), and \((M/\Lambda)(1-M/\Lambda)^2\le4/27\). For the last estimate use \((1+M)/\Lambda\ge1/2\).

Combining \eqref{eq:mixture-Schur-bound} with \eqref{eq:4.5.10} gives \(\mathcal T\ge |Z|^2/106000\). Since
\[
|Z|^2\,d\psi=\frac{|\nabla M|^2}{\Lambda}\,d\sigma,\qquad \Lambda\le 2+q=21.9,
\]
this proves \eqref{eq:4.5.1} and completes the proof of Lemma~\ref{lem:4.5.1}. \(\square\)

\paragraph{A Bernstein-free proof at smaller rate ratios.}
Under the habitat hypothesis of Theorem A(ii), if \(d_N/d_1\le12\), its selection conclusion follows without the third-moment estimate or the Bernstein bounds. Take \(p=0\), hence \(w=1\) in \eqref{eq:mixture-weight}. With \(\kappa=(1+M)/\Lambda\), dropping the final square in \eqref{eq:mixture-variance-square} gives
\[
\begin{aligned}
\mathcal T
&\ge \kappa|Z|^2-2X Z_2\cdot Z+X\kappa|Z_2|^2\\
&=\left(\kappa-\frac X\kappa\right)|Z|^2+
   X\kappa\left|Z_2-\frac{Z}{\kappa}\right|^2 .
\end{aligned}
\]
Since \(0\le\rho_i\le11\), taking the tilted expectation of
\(\rho(11-\rho)\ge0\) gives \(V\le M(11-M)\). The habitat bound
\(\theta\in[1/2,1]\) in normalized units now gives
\[
\frac{X}{\kappa^2}
=\frac{(1-\theta)V}{(1+\theta M)(1+M)^2}
\le \frac{M(11-M)}{(2+M)(1+M)^2}<1 .
\]
Indeed, for \(M>0\), the last inequality is equivalent to
\(11<5+5M+M^2+2/M\), and \(5M+2/M\ge2\sqrt{10}>6\).
The ratio tends to zero as \(M\downarrow0\). Thus \(\mathcal T\ge(\kappa-X/\kappa)|Z|^2\ge0\) pointwise.  Insert this in
\eqref{eq:4.3.5} and apply Lemma~\ref{lem:4.4.1} to obtain
\(-\frac{d}{dt}\mathcal{H}\ge c_0c_1\langle(S-\theta)^2\rangle\). Integrating in time,
using \(\mathcal H\ge0\), and applying Proposition~\ref{prop:2.1} proves selection.
The next subsection verifies the nonconstant correction used to cover the full range \(d_N/d_1\le20.9\).

\subsection{Bernstein polynomial bounds}\label{sec:4.6}
\par We now prove the four polynomial inequalities used to verify the correction in Section~\ref{sec:4.5}. For the certificate, write \(\beta=\theta\), \(\chi=M/\Lambda\), and \(\chi_{\max}=q\beta/(1+q\beta)\). Set \(v=2(1-\beta)\in[0,1]\), \(u=\chi/\chi_{\max}\), and \(A_{\max}=q\beta(1-\chi)-\chi=q\beta(1-u)\). For \(\chi\ge0\), the condition \(0\le u\le1\) is equivalent to \(A_{\max}\ge0\).\par
\begin{statement}\textup{\stmthead{Lemma}{lem:4.6.1}} (Bernstein bounds). Let \(q=\frac{199}{10}\), \(D=2+q(2-v)\) (so \(\chi_{\max}=q(2-v)/D\)), \(\chi=u\chi_{\max}\), \(\kappa=1-\frac v2(1-\chi)\), \(A_{\max}=q\beta(1-u)\), \(p\) of \eqref{eq:4.5.8}, and
\[
F_*=\kappa(\kappa-\chi p)+A_{\max}\Bigl\{\kappa\bigl[(1-3\chi)p+\chi(1-\chi)\partial_\chi p\bigr]-\tfrac v2\chi(1-\chi)(1+p)^2\Bigr\},
\]
which is the upper-variance endpoint of \(\widetilde F\) in \eqref{eq:4.5.7}. Then for all \((u,v)\in[0,1]^2\)
\begin{equation}
D^2F_*>\frac1{10},\qquad D(\kappa-\chi p)>\frac1{100},\qquad D(\kappa+pA_{\max})>\frac1{100},\qquad D\bigl(1+p(1-\chi)A_{\max}\bigr)>\frac1{100}.
\label{eq:4.6.1}
\end{equation}\end{statement}
\par \emph{Proof of Lemma~\ref{lem:4.6.1}.} Appendix~\ref{app:B} gives the Bernstein coefficient formula and the exact subdivision check for the four rational polynomials. The smallest coefficients on the accepted rectangles exceed the thresholds in \eqref{eq:4.6.1}, which proves the inequalities. The soundness of the Bernstein subdivision checker and the resulting inequalities are verified in Lean 4 by proof by reflection. \(\square\)

\begingroup
\par The signed correction allows \(p<0\) near \(\chi=0\), where the third-moment estimate in Lemma~\ref{lem:4.5.2} controls its contribution.
\par\endgroup

\subsection{Convergence}\label{sec:4.7}
\begin{statement}\textup{\stmthead{Lemma}{lem:4.7.1}} (integrability). Assume \eqref{eq:4.0}. Then
\begin{equation}
\int_1^\infty\langle(S-\theta)^2\rangle\,dt<\infty,\qquad
\int_1^\infty\Bigl\langle|\widetilde B|^2+\int_0^\infty|\nabla M|^2\,d\sigma\Bigr\rangle\,dt<\infty .
\label{eq:4.7.1}
\end{equation}\end{statement}
\par \emph{Proof of Lemma~\ref{lem:4.7.1}.} Use Lemmas~\ref{lem:4.4.1} and~\ref{lem:4.5.1} in the strengthened bound \eqref{eq:mixture-strong}: for \(t>0\),
\begin{equation}
\begin{aligned}
-\frac{d}{dt}\mathcal{H}\ &\ge c_0\,c_1\bigl\langle (S-\theta)^2+\theta|Y(0)|^2\bigr\rangle\\
&\quad+\Bigl\langle\tfrac12\theta^2 f\,\bigl|\widetilde B+(L/f)Y(0)\bigr|^2
+\frac{1}{2.4\times10^6}\int_0^\infty|\nabla M|^2\,d\sigma\Bigr\rangle ,
\end{aligned}
\label{eq:4.7.2}
\end{equation}
\par with \(c_1=3/16000\). The estimate controls the deviation \(S-\theta\), the logarithmic gradient \(Y(0)=\nabla\log(S/\theta)\), the scaled gradient \(\widetilde B=\theta^{-1}\nabla(\theta M(0))\), and the composition gradient \(\nabla M\). By Lemma~\ref{lem:4.3.1}, \(\mathcal H\) is finite, nonnegative and differentiable on \((0,\infty)\), so \(\int_1^T(-\frac{d}{dt}\mathcal{H})\,dt\le\mathcal H(1)\) for every \(T>1\). Bound the right side of \eqref{eq:4.7.2} below using \(\theta\ge\theta_\flat>0\), \(\theta\le1\) and \(f=(1+\theta M(0))^{-2}\ge(1+q)^{-2}=(\frac{10}{209})^2\) (as \(\theta M(0)\le q\)); this also gives \(\int_1^\infty\langle|Y(0)|^2\rangle\,dt<\infty\). For \(\widetilde B\), use \(|\widetilde B|^2\le2|\widetilde B+(L/f)Y(0)|^2+2(L/f)^2|Y(0)|^2\) with \(|L|\le\mu+\frac{M(0)}{1+\theta M(0)}\le\frac{c_0+1}\theta\le4\) and \(1/f\le(\frac{209}{10})^2\). \(\square\)\par

\par \emph{Proof of Theorem A(ii).} The first bound of \eqref{eq:4.7.1} implies \eqref{eq:2.3} after undoing the normalization. Proposition~\ref{prop:2.1} therefore gives (S). \(\square\)

\subsection{The parametric criterion and its limitation}\label{sec:4.8}

\begin{statement}\textup{\stmthead{Theorem}{thm:4.8.1}} (parametric criterion). Assume (H). As in Section~\ref{sec:4.6}, use \(\beta\) for the resource-scaled resident, equal to \(\theta\) in normalized units. Let \(\frac12\le\beta_{\min}<1\), \(q>0\), \(0<c_0\le1\), \(A_0>0\) continuous on \([\beta_{\min},1]\), and \(p(\chi,v)\) with \(p,\partial_\chi p\) continuous. Write \(v=2(1-\beta)\), \(\kappa=1-\frac v2(1-\chi)\), \(A_{\max}=q\beta(1-\chi)-\chi\), and \(F_*\) as in Lemma~\ref{lem:4.6.1}. Assume
\begin{itemize}
\item[(Q1)] \(A_0(\beta)\le2\beta-c_0-(1-c_0)^2\beta q(2+\beta q)/c_0\) on \([\beta_{\min},1]\).
\item[(Q2)] \(\displaystyle\sup_{\beta_{\min}\le\beta\le1}\Bigl(\frac1\beta-1\Bigr)\int_{\beta_{\min}}^\beta\frac{d\beta'}{2A_0(\beta')}<1\).
\item[(Q3)] For some \(F_\flat>0\), \(F_*\ge F_\flat\) on the set \(0\le v\le2(1-\beta_{\min})\), \(0\le\chi\le1\), \(A_{\max}\ge0\), and
\[
\begin{cases}
\kappa(\kappa-\chi p)\ge F_\flat, & p\ge0,\\
\kappa(\kappa+pA_{\max})\ge F_\flat,\quad 1+p(1-\chi)A_{\max}>0, & p<0.
\end{cases}
\]
\end{itemize}
If \(m>0\), \(m_\sharp\le\beta_{\min}^{-1}m_\flat\) and \(d_N/d_1=d_N\le1+q\), then (S) holds.
\end{statement}
\par \emph{Proof.} By (Q1), \(c\ge\eta(\omega):=A_0(\beta)/(2\beta)>0\), as in \eqref{eq:4.4.2}. With \(b=\theta_\flat\) in normalized units and \(\beta=be^\omega\), \(b\ge\beta_{\min}\) and \((m/\theta-1)^+\le1/\beta-1\), (Q2) gives \(\kappa_\eta<1\). Lemma~\ref{lem:3.6.1} yields \eqref{eq:4.4.1} for some \(c_1>0\). {Using (Q3), compactness, and the moment bound, square completion, and determinant reduction in Section~\ref{sec:4.5}, we obtain} \(w^{-1}\ge\delta_w>0\) and a bound of the form \eqref{eq:4.5.1} with a positive constant. Combining these bounds in \eqref{eq:4.3.5} gives \(-\frac{d}{dt}\mathcal{H}\ge c_0c_1\langle(S-\theta)^2\rangle\). {Since \(\mathcal H\ge0\), integration in time gives \eqref{eq:2.3}, so Proposition~\ref{prop:2.1} yields (S).} \(\square\)\par
\par Theorem A(ii) corresponds to \(\beta_{\min}=\frac12\), \(q=\frac{199}{10}\), \(c_0=\frac{199}{200}\), \(A_0=1.98\beta-0.9885\), and \(p\) of \eqref{eq:4.5.8}, with \(F_\flat=1/17473\).

\begin{boxdef}\stmthead{Remark}{rem:4.8.2} (limitation of the construction). At \(\beta=\frac12\) and \(M(0)=q\), optimizing (Q1) over \(c_0\) gives
\begin{equation}
\max_{c_0}2\beta c=\frac4{\bigl(q+2+\sqrt{q(q+4)}\bigr)^2}.
\label{eq:4.8.1}
\end{equation}
For \(A_0(1/2)=3/2000\), this requires \(q\lesssim23.86\), or \(q\lesssim21.69\) for the chosen \(c_0=199/200\). The restriction at \(q=19.9\) comes from (Q3). Numerical optimization suggests a limiting \(q\) near \(19.95\). With the correction \eqref{eq:4.5.8}, exact evaluation at \(q=19.955\) and \((u,v)=(41/50,1)\) gives \(D^2F_*<-0.42\). Thus (Q3) fails for this correction at \(q=19.955\).\end{boxdef}

\endgroup

\begingroup
\section{Discussion}\label{sec:6}
\par Theorems B and C use the oscillation of the equilibrium profile itself. For example, take \(\theta=1+\frac14\cos(\sqrt{10}\,x)\) and prescribe \(m=\theta+\frac{5\cos(\sqrt{10}\,x)}{2\theta}\) on \((0,\pi/\sqrt{10})\). This sign-changing resource has \(\Theta=\log(5/3)\) and \(M-1=8/5\), so \((M-1)\Theta<1.128\) and Theorem B applies at every rate ratio.
\par To illustrate Theorem C, work on \((0,1)\) and, for integers \(k\ge2\), prescribe
\[
\theta_k(x)=1+\frac14\left(\frac{x^2}{2}-x+\frac{1-(1-x)^{k+1}}{k+1}\right),\qquad
m_k=\theta_k-\frac{\theta_k''}{\theta_k}.
\]
Then \(\theta_k'\le0\) vanishes at both endpoints, \(7/8\le\theta_k\le1\) and \(\theta_k''\le1/4\), so \(m_k>0\) and \(\Theta_k\le\log(8/7)\). On the other hand, \(m_k(0)=1+(k-1)/4\), so \(\max m_k/\theta_k\to\infty\) while \(\Theta_k\to\log(8/7)>0\). Theorem C applies for every rate ratio.
\begingroup
\par \emph{Pairwise separation.} In the spirit of the comparison of principal growth rates in \cite[Corollary~2.8]{LL24}, take the principal eigenvalue \(\mu_i\) in \eqref{eq:2.4} and a corresponding positive Neumann eigenfunction \(\phi_i\). Set \(a_i(t)=\langle u_i(\cdot,t)\phi_i\rangle\). Integration by parts yields
\[
\frac{d}{dt}\log a_i=-\mu_i+\frac{\langle(\theta-S)u_i\phi_i\rangle}{a_i}.
\]
Under the assumptions of Theorems A--C, \(S\to\theta\) uniformly. As \(\mu_i<\mu_j\) for \(i<j\), it follows that
\[
\lim_{t\to\infty}\frac{d}{dt}\log\frac{a_i(t)}{a_j(t)}
=\mu_j-\mu_i>0 .
\]
Since each \(\phi_i\) is positive on \(\overline\Omega\), \(a_i\) is comparable to \(\langle u_i\rangle\). Thus
\[
\lim_{t\to\infty}\frac1t\log\frac{\langle u_i\rangle}{\langle u_j\rangle}=\mu_j-\mu_i
\qquad(i<j),
\]
even when both species become extinct. For \(m=m_0+\varepsilon h\) and a fixed rate list, Liang and Xu \cite[Lemma~3.5 and Theorem~1.2]{LX26} obtain an eventual positive lower bound of order \(\varepsilon^2\) on the instantaneous growth of \(\log(\langle u_1\rangle/\langle u_j\rangle)\). Their expansion is uniform in the species proportions, but their smallness threshold is not claimed to be uniform as the diffusion gaps vanish. The formula above instead gives the exact limiting logarithmic separation rate under any of the hypotheses of Theorems A--C.

\par For the cosine resource of Section~\ref{sec:1.1}, with \(d_1=1\) and fixed rates, this limiting rate can be computed to leading order as \(a\to0\). Linearizing the resident equation at \(\theta=1\) gives \(\theta=1+\tfrac a2\cos x+O(a^2)\), so \(m-\theta=\tfrac a2\cos x+O(a^2)\). Linearizing the principal eigenfunction equation at the constant eigenfunction gives \(\phi_i=1+\tfrac{a}{2d_i}\cos x+O(a^2)\) with \(\langle\phi_i\rangle=1\). Averaging \(L_i\phi_i=-\mu_i\phi_i\) and using \(\langle\cos^2 x\rangle=1/2\) gives
\[
-\mu_i=\langle m-\theta\rangle+\frac{a^2}{8d_i}+o(a^2),\qquad
\mu_j-\mu_i=\frac{a^2}{8}\left(\frac1{d_i}-\frac1{d_j}\right)+o(a^2).
\]
The common spatial mean drops out of the difference. Even though the long-time separation rate can be arbitrarily small, the habitat condition in Theorem A(i) still guarantees exclusion.
\par\endgroup
\par Bounds on the spatial oscillation of the resource also arise in conditional dispersal \cite{LL14a,LL14b}. The condition $\max m/\min m\leq 3+2\sqrt{2}$ ensures uniqueness of the evolutionarily singular strategy on sufficiently large fixed compact strategy intervals in the regimes of small diffusion and of small advection, and stronger bounds on $\|\nabla\log m\|_{L^\infty}$ in convex domains ensure local evolutionary stability. The threshold $3+2\sqrt{2}$ can be recovered from a variance bound for an exponentially tilted resource distribution, closely related to the tilted-moment argument in Section~\ref{sec:4}.

\par Both arguments isolate the same density inequality while using different representations of the rates. The gradient coefficient remaining after controlling composition determines how much habitat heterogeneity the density estimate permits. This separates the task of improving the composition estimate from that of finding a stronger density inequality. The restrictions in Remarks~\ref{rem:3.7.2} and~\ref{rem:4.8.2} describe limitations of the present constructions.

\par\endgroup
\section*{Disclosure on AI Use and Formal Verification}
\par Large language models were used interactively, under the authors’ guidance, in developing the mathematical arguments, constructing the formal proofs in Lean 4, and preparing the manuscript. The authors reviewed the mathematical arguments and assume responsibility for all content.

\par The selection statements of Theorems A(i), A(ii), B and C have been fully proved in Lean 4 \cite{MU21} using Mathlib \cite{Mathlib20}, relying only on the standard axioms \texttt{propext}, \texttt{Classical.choice}, and \texttt{Quot.sound}. The formal statements apply to every classical solution of \eqref{eq:1.1}. Global existence of such solutions is classical and is outside the scope of the formalization.

\par Both computational lemmas are formally verified by proof by reflection (cf. \cite{Mel08}), using exact interval arithmetic for Lemma~\ref{lem:3.3.3} and exact rational Bernstein coefficient computations for Lemma~\ref{lem:4.6.1}. The soundness of both verification procedures is proved in Lean, and all computations are checked by the Lean kernel. The complete formal proofs and computational programs are available in the repository cited in the Data availability statement.\par

\section*{Data availability}
\par The Lean formalization is available at \url{https://github.com/kylamadrian-hub/Dockery_LamYan}. The repository contains the formal proofs of the selection statements of Theorems A(i), A(ii), B and C; for Lemma~\ref{lem:3.3.3}, the interval data at \(\eta=0.282\) and the verified interval checker; and for Lemma~\ref{lem:4.6.1}, the four polynomials of Appendix~\ref{app:B}, the verified Bernstein subdivision checker and an independent Python implementation in exact rational arithmetic. The computation at \(\eta=0.141\) in Appendix~\ref{app:A.4}, used only in Remark~\ref{rem:3.5.3}, is not included.\par

\appendix
\section{Interval bounds}\label{app:A}
\subsection{The functions}\label{app:A.1}
\par { For interval arithmetic it is convenient to use \(B=w_\lambda H/\theta\), which satisfies \(B_\omega=\lambda(B-1)-1\), \(B(\lambda,0)=1+T\) by \eqref{eq:3.2.9}. Formula \eqref{eq:3.2.12} is equivalent to the expression for \(B\) below.} For \((\omega,\lambda)\in[0,0.56]\times[0,1]\), \(L\in[0,1]\), with \(T=\frac{13}{20}\):\par
\begin{equation}
\begin{gathered}
p=\frac{T-\omega}{1+T-\omega},\quad r=\omega-\log\frac{1+T}{1+T-\omega},\quad b=\frac r\omega,\quad\theta=\frac{e^\omega}{1+T},\\
J_j=\int_0^1\varsigma^j\bigl(T-\omega(1-\varsigma)\bigr)e^{\lambda\omega\varsigma}d\varsigma ,\\
B=1+T-\omega+\lambda\omega J_0,\quad H=\frac{e^{r\lambda}B}{1+T-\omega},\\
\bar D=\frac{e^{r\lambda}(bB+J_0+\lambda\omega J_1)}{1+T-\omega},\quad D=\omega\bar D,\quad
f=\frac H{(1+\lambda)^2}+\frac{\lambda D}{1+\lambda},\\
V=p+\frac{(1+\lambda)\omega J_0}{(1+T-\omega)B},\quad \bar C=\frac{be^{r\lambda}}{1+T-\omega},\quad
A=(1-z)\bar D,\quad z=0.545-0.4\lambda+0.35(T-\omega).
\end{gathered}
\label{eq:A.1}
\end{equation}
\par At \(\omega=0\), set \(b(0)=r'(0)=T/(1+T)=13/33\) by continuity.
\par { The auxiliary \(V\) in \eqref{eq:A.1} satisfies \(\lambda V=(1+\lambda)(1-1/B)-p\). Consequently \(c(L,M)=2p(1-M)+LV(L)\) in \eqref{eq:3.3.8}, so the certificate uses exactly the same four functions \(\widehat I_i\).} For \(A_1,B_0\), see \eqref{eq:3.3.5}. For \(\hat d,c_{\rm fast},\mu_0,B_*\), see \eqref{eq:3.3.8}--\eqref{eq:3.3.10b} and the accompanying text. To relate \eqref{eq:3.3.13} to the interval implementation, write \(G(L)=\widehat I_2(L,M)\), \(K(L)=-\widehat I_3(L,M)\) and \(\ell(L,M)=-\widehat I_1(L,M)\). With \(\ell_0(L)=\ell(L,0)\) and \(\ell_1(L)=\ell(L,1-L)\), the endpoint minimum is \(\Delta=p+G-K-\max\{\ell_0,\ \ell_1+2(1-L)B_*\}\).\par
\subsection{Cellwise enclosures}\label{app:A.2}
\par Cover \([0,0.56]\) by \(\omega\)-cells and \([0,1]\) by \(n\) equal \(\lambda\)-cells \(I_i\). On each cell every quantity in \eqref{eq:A.1} is enclosed by an interval with exact rational endpoints, with outward rounding (\(e^x\), \(\log\), \(J_j\), \(b\) by Taylor series with explicit tail bounds). Then, for \(L\in I_j\) and \(t_j^+=1-j/n\ge1-L\):\par
\begin{itemize}
\item \(G(L)\) is bounded below by a lower Riemann sum over \(I_i\), \(i<j\), plus the partial cell \([j/n,L]\), using that \(\hat d^2/(\hat d+1-L)^2\) increases in \(\hat d\) and decreases in \(1-L\);
\item \(K(L)\) is bounded above by the largest enclosure over \(i\ge j\) (a suffix maximum); \(B_*\) above by a full upper Riemann sum;
\item \(\ell_0,\ell_1\) are enclosed with \(\lambda=L\in I_j\), and \(2(1-L)B_*\le2t_j^+B_*^+\).
\end{itemize}
\par Hence the computed lower bound for \(\Delta\) on a cell is a lower bound at every point of the cell. Division returns no value unless the denominator interval is positive, so \(A_1>0\), \(B_0>0\) are checked on the way.\par
\subsection{Proof by reflection}\label{app:A.3}
\par A Boolean checker evaluates the enclosures of Appendix~\ref{app:A.2} on a given grid and returns \texttt{true} only if every cell gives \(\Delta\ge10^{-4}\) (and \(A_1,B_0>0\)); a second checks that the \(\omega\)-cells cover \([0,0.56]\). A soundness theorem, proved once in Lean, says: if both return \texttt{true}, then Lemma~\ref{lem:3.3.3} holds. That they return \texttt{true} on the explicit grid is proved by evaluation in Lean's kernel (\texttt{decide +kernel}), one theorem per \(\omega\)-cell. The trusted base is the Lean kernel and the Lean statement; axioms \texttt{propext}, \texttt{Classical.choice}, \texttt{Quot.sound} only; no floating point and no compiled code.\par
\subsection{Verified bounds}\label{app:A.4}
\par The interval computation with \(\eta=0.282\) uses 203 height strips and 6000 cells and gives \(\Delta\ge5.15\cdot10^{-4}\), \(A_1\ge0.0442\), \(B_0\ge0.4015\). For \(\eta=0.141\) (Remark~\ref{rem:3.5.3}), an independent integer interval program on a \(256\times256\) grid gives \(\Delta\ge1.36\cdot10^{-4}\); this computation is not formally verified. The exact interval data and checking programs for \(\eta=0.282\) are part of the Lean development, available in the repository cited in the Data availability statement.

\section{Bernstein polynomial bounds}\label{app:B}

\par This is the computation behind \eqref{eq:4.6.1}. Throughout \(q=\frac{199}{10}\) and \((u,v)\in[0,1]^2\).\par
\par \textbf{The correction.} \(p=10^{-6}\sum_{j\le12,\,l\le2}c_{jl}T_j(2u-1)T_l(2v-1)\) as in \eqref{eq:4.5.8}, with the integers \(c_{jl}\) of Table B.1.\par
\begin{center}\small\begin{tabular}{|p{0.09\linewidth}|p{0.09\linewidth}|p{0.09\linewidth}|p{0.09\linewidth}|p{0.09\linewidth}|p{0.09\linewidth}|p{0.09\linewidth}|p{0.09\linewidth}|}\hline
\(j\) & \(l=0\) & \(l=1\) & \(l=2\) & \(j\) & \(l=0\) & \(l=1\) & \(l=2\) \\ \hline
0 & 195462 & 12085 & 39672 & 7 & 5922 & 2316 & \(-1895\) \\ \hline
1 & 143623 & 139065 & 123258 & 8 & 1140 & 412 & 1424 \\ \hline
2 & 70212 & 57817 & 42160 & 9 & 2321 & 709 & \(-1740\) \\ \hline
3 & 20838 & 24682 & 48073 & 10 & 417 & \(-616\) & 703 \\ \hline
4 & 13705 & 17624 & 17616 & 11 & 490 & 19 & \(-351\) \\ \hline
5 & 6233 & 11185 & 8000 & 12 & \(-3\) & \(-136\) & 175 \\ \hline
6 & 3437 & 4625 & 4849 &  &  &  &  \\ \hline
\end{tabular}\\[2pt]{\textbf{Table B.1.} Integer coefficients \(c_{jl}\) of the correction polynomial.}\end{center}
\begingroup
\par \(\sum_{j,l}|c_{jl}|=1025010\), giving \eqref{eq:4.5.8}.
\par\endgroup
\par 
\par \textbf{The certificate.} The four left sides of \eqref{eq:4.6.1} are polynomials in \((u,v)\) with rational coefficients. Indeed, with \(D=2+q(2-v)\),
\begin{equation}
D\chi=uq(2-v),\qquad D\kappa=D-\tfrac v2D(1-\chi),\qquad \chi\partial_\chi p=u\partial_up .
\label{eq:B.1}
\end{equation}
For a polynomial \(P=\sum_{k\le m,\,l\le n}a_{kl}u^kv^l\), the Bernstein coefficients on \([0,1]^2\) are
\begin{equation}
b_{ij}=\sum_{k\le i,\,l\le j}\frac{\binom ik\binom jl}{\binom mk\binom nl}\,a_{kl}.
\label{eq:B.2}
\end{equation}
The Bernstein basis is nonnegative and forms a partition of unity, so \(P\ge\min_{i,j}b_{ij}\). The checker accepts a rectangle if its coefficients exceed the threshold in \eqref{eq:4.6.1}, and otherwise subdivides at the midpoint by the de Casteljau algorithm, alternately in \(u\) and \(v\). The exact rational computation gives
\begin{center}\small\begin{tabular}{lrr}\toprule
polynomial & rectangles & smallest coefficient \\ \midrule
\(D^2F_*\) & 15 & 0.18661 \\
\(D(\kappa-\chi p)\) & 1 & 0.69099 \\
\(D(\kappa+pA_{\max})\) & 2 & 0.06172 \\
\(D(1+p(1-\chi)A_{\max})\) & 2 & 11.0117 \\ \bottomrule
\end{tabular}\end{center}
\par For each polynomial the accepted rectangles cover \([0,1]^2\), proving \eqref{eq:4.6.1}. The coefficients are displayed in decimal form, and the comparisons with the thresholds are exact. The soundness of the subdivision checker and all four inequalities are verified in Lean 4 by reflection. The exact certificate (the four polynomials and the subdivision check, in Lean) and an independent Python implementation are available in the repository cited in the Data availability statement.

\section{Glossary of notation}\label{app:C}
\label{app:notation}
\begingroup\small
\setlength{\tabcolsep}{4pt}
\begin{longtable}{@{}p{.15\linewidth}p{.55\linewidth}p{.24\linewidth}@{}}
\toprule Symbols & Meaning & Definition \\ \midrule\endfirsthead
\toprule Symbols & Meaning & Definition \\ \midrule\endhead
\bottomrule\endfoot
\multicolumn{3}{@{}l}{\textbf{Common notation}}\\*
\(\theta_d,\theta\) & Positive equilibrium at rate \(d\) and resident \(\theta_{d_1}\). & \eqref{eq:1.2} \\
\(\Theta,M\) & Log-oscillation of \(\theta\) and \(\max(m/\theta)\) in Theorem B. & \eqref{eq:1.3} \\
\(\lambda_i,\rho_i\) & Inverse diffusion ratio \(d_1/d_i\), rate excess \(d_i/d_1-1\). & Section~\ref{sec:1.2} \\
\(\omega,h,W\) & Log-height \(\log(\theta/\theta_\flat)\), \(\nabla\omega\), \(\nabla\log(S/\theta)\). & \eqref{eq:3.1.1}, §\ref{sec:2.1} \\
\(\mathcal B_c\) & Averaged density form including the mixed term. & \eqref{eq:2.1} \\
\multicolumn{3}{@{}l}{\textbf{Nested groups}}\\*
\(T,r,p\) & Normalization, weight exponent, and its derivative \(r'\). & \eqref{eq:3.1.1}, \eqref{eq:3.2.10} \\
\(w_i,w_\lambda,U_i\) & Species weight, continuous weight, weighted group total. & \eqref{eq:3.1.2}--\eqref{eq:3.1.3} \\
{\(F,H,B\)} & Tail defined by the cancellation ODE, scaled tail, auxiliary coefficient for interval arithmetic. & \eqref{eq:3.2.7}, \eqref{eq:3.2.9}, \eqref{eq:A.1} \\
\(F_i,f_i,E\) & Discrete tails, their differences, and the Lyapunov functional. & \eqref{eq:3.1.4}--\eqref{eq:3.1.5} \\
\(Q,\mathcal L\) & Quadratic diffusion form and mixed-gradient remainder. & \eqref{eq:3.2.5}, \eqref{eq:3.2.11} \\
\(q_i,W_i,D_i\) & Group gradients, gradients relative to \(h\), diagonal coefficients. & \eqref{eq:3.2.2}, \eqref{eq:3.2.4} \\
\(P_i,P,\gamma_i\) & Weighted mean of inverse-rate deficits, full-community mean, weight differences. & \eqref{eq:3.2.3}, \eqref{eq:3.2.8} \\
\(\eta,\delta_\flat\) & Density-gradient reserve and composition constant. & \eqref{eq:3.3.1} \\
\(\delta_k,M_k\) & Increment \(P_k-P_{k-1}\) and midpoint \((P_k+P_{k-1})/2\). & \eqref{eq:3.3.2} \\
\(H_\lambda,f,C\) & Rate derivatives \(\partial_\lambda H,\partial_\lambda F,\theta\partial_\lambda(1/w_\lambda)\). & \eqref{eq:3.3.3}--\eqref{eq:3.3.4} \\
\(X,z,A_1,B_0\) & Relative group mass, diagonal split, residual square coefficients. & \eqref{eq:3.3.4}--\eqref{eq:3.3.5} \\
\(I_i,\widehat I_i\) & Four contributions and their increment-wise bounds. & \eqref{eq:3.3.7}--\eqref{eq:3.3.10b} \\
\(\Delta(\omega,L)\) & Endpoint minimum for the composition inequality. & \eqref{eq:3.3.13} \\
\multicolumn{3}{@{}l}{\textbf{Density inequality}}\\*
\(\mathcal G,\kappa_\eta\) & Integral of \((4\eta)^{-1}\) in log-height; habitat-dependent product bound. & \eqref{eq:3.6.1} \\
{\(\tau,g_0,g,\Phi\)} & Hamilton--Jacobi time, initial entropy, Hopf--Lax envelope, and correction \(g_0-g\). & \eqref{eq:3.6.3} \\
\multicolumn{3}{@{}l}{\textbf{Exponential mixtures}}\\*
\(\beta,b,q\) & Habitat ratio \(\theta/m_\sharp\), its minimum, upper rate excess. & \eqref{eq:4.1.1}, \eqref{eq:4.4.3} \\
\(\sigma,U\) & Laplace variable and mixture \(\sum_i e^{-\sigma\rho_i}u_i/\theta\). & \eqref{eq:4.1.3} \\
\(M,V,Y,T\) & Tilted mean, variance, log-gradient, and diffusion-weighted log-gradient. & \eqref{eq:4.1.3}--\eqref{eq:4.1.7} \\
\(\nu_\sigma,\mathbb E_\sigma\) & Normalized rate measure and expectation. & \eqref{eq:4.1.5} \\
\(c_0,\mu,\varphi,\mathcal H\) & Scalar multiplier parameters, convex integrand and mixture functional. & \eqref{eq:4.2.2}, \eqref{eq:4.2.1} \\
\(\Lambda,\psi,\chi\) & Factor \(\beta^{-1}+M\), reparametrized Laplace variable, \(M/\Lambda\). & \eqref{eq:4.3.1}, text before \eqref{eq:4.3.2}, §\ref{sec:4.6} \\
\(\kappa,A_{\max}\) & \((1+M)/\Lambda\), scaled upper variance endpoint in the certificate. & Lemma~\ref{lem:4.6.1} \\
\(Z,Z_2,X\) & \(-\nabla M/\Lambda\), \(Y+(M/(2\Lambda))h\), and \((1-\theta)V/(\theta\Lambda^3)\). & \eqref{eq:4.3.2}, text before \eqref{eq:4.5.6} \\
\(p,w,\mathcal T\) & Signed correction, reciprocal weight, quadratic expression. & \eqref{eq:mixture-weight}, \eqref{eq:4.3.3}, \eqref{eq:4.5.8} \\
\(c,\widetilde B,L,f\) & Density reserve, \(\theta^{-1}\nabla(\theta M(0))\), two endpoint coefficients. & Text before \eqref{eq:4.3.4} and \eqref{eq:4.3.4} \\
\(K\) & Size-biased mean \(M+V/M\). & \eqref{eq:4.5.2} \\
\(\widetilde{\mathcal T},\widetilde F\) & Quadratic lower bound and its normalized determinant. & \eqref{eq:4.5.6}, text before \eqref{eq:4.5.7} \\
\(F_*,D\) & Endpoint determinant and polynomial denominator. & Lemma~\ref{lem:4.6.1} \\
\end{longtable}
\endgroup


\begingroup
\footnotesize
\begin{thebibliography}{Mathlib20}
\setlength{\itemsep}{0pt}
\setlength{\parsep}{0pt}
\setlength{\parskip}{0pt}
\bibitem[ALF17]{ALF17} L. Altenberg, U. Liberman and M. W. Feldman, Unified reduction principle for the evolution of mutation, migration, and recombination, \emph{Proc. Natl. Acad. Sci. USA} 114 (2017), E2392--E2400.
\bibitem[Alt12]{Alt12} L. Altenberg, Resolvent positive linear operators exhibit the reduction phenomenon, \emph{Proc. Natl. Acad. Sci. USA} 109 (2012), 3705--3710.
\bibitem[BHL16]{BHL16} X. Bai, X. He and F. Li, An optimization problem and its application in population dynamics, \emph{Proc. Amer. Math. Soc.} 144 (2016), 2161--2170.
\bibitem[Bro83]{Bro83} P. N. Brown, Decay to uniform states in competitive systems, \emph{SIAM J. Math. Anal.} 14 (1983), 659--673.
\bibitem[CBJ+17]{Cot17} J. Cote, E. Bestion, S. Jacob, J. Travis, D. Legrand and M. Baguette, Evolution of dispersal strategies and dispersal syndromes in fragmented landscapes, \emph{Ecography} 40 (2017), 56--73.
\bibitem[CCDP07]{CCDP07} R. S. Cantrell, C. Cosner, D. L. DeAngelis and V. Padr\'on, The ideal free distribution as an evolutionarily stable strategy, \emph{J. Biol. Dyn.} 1 (2007), 249--271.
\bibitem[CCL06]{CCL06} R. S. Cantrell, C. Cosner and Y. Lou, Movement toward better environments and the evolution of rapid diffusion, \emph{Math. Biosci.} 204 (2006), 199--214.
\bibitem[CCL10]{CCL10} R. S. Cantrell, C. Cosner and Y. Lou, Evolution of dispersal and the ideal free distribution, \emph{Math. Biosci. Eng.} 7 (2010), 17--36.
\bibitem[CCL12]{CCL12} R. S. Cantrell, C. Cosner and Y. Lou, Evolutionary stability of ideal free dispersal strategies in patchy environments, \emph{J. Math. Biol.} 65 (2012), 943--965.
\bibitem[CCRC08]{CCRC08} P.-O. Cheptou, O. Carrue, S. Rouifed and A. Cantarel, Rapid evolution of seed dispersal in an urban environment in the weed \emph{Crepis sancta}, \emph{Proc. Natl. Acad. Sci. USA} 105 (2008), 3796--3799.
\bibitem[CL21]{CL21} R. S. Cantrell and K.-Y. Lam, On the evolution of slow dispersal in multispecies communities, \emph{SIAM J. Math. Anal.} 53 (2021), 4933--4964.
\bibitem[CO96]{CO96} M. L. Cody and J. McC. Overton, Short-term evolution of reduced dispersal in island plant populations, \emph{J. Ecol.} 84 (1996), 53--61.
\bibitem[Cos14]{Cos14} C. Cosner, Reaction-diffusion-advection models for the effects and evolution of dispersal, \emph{Discrete Contin. Dyn. Syst.} 34 (2014), 1701--1745.
\bibitem[DHMP98]{DHMP98} J. Dockery, V. Hutson, K. Mischaikow and M. Pernarowski, The evolution of slow dispersal rates: a reaction diffusion model, \emph{J. Math. Biol.} 37 (1998), 61--83.
\bibitem[DL96]{DL96} U. Dieckmann and R. Law, The dynamical theory of coevolution: a derivation from stochastic ecological processes, \emph{J. Math. Biol.} 34 (1996), 579--612.
\bibitem[DNZ16]{DNZ16} D. L. DeAngelis, W.-M. Ni and B. Zhang, Dispersal and spatial heterogeneity: single species, \emph{J. Math. Biol.} 72 (2016), 239--254.
\bibitem[DR97]{DR97} M. Doebeli and G. D. Ruxton, Evolution of dispersal rates in metapopulation models: branching and cyclic dynamics in phenotype space, \emph{Evolution} 51 (1997), 1730--1741.
\bibitem[DRP+96]{Den96} R. F. Denno, G. K. Roderick, M. A. Peterson, A. F. Huberty, H. G. D\"obel, M. D. Eubanks, J. E. Losey and G. A. Langellotto, Habitat persistence underlies intraspecific variation in the dispersal strategies of planthoppers, \emph{Ecol. Monogr.} 66 (1996), 389--408.
\bibitem[FL69]{FL69} S. D. Fretwell and H. L. Lucas, On territorial behavior and other factors influencing habitat distribution in birds, \emph{Acta Biotheor.} 19 (1969), 16--36.
\bibitem[FL86]{FL86} M. W. Feldman and U. Liberman, An evolutionary reduction principle for genetic modifiers, \emph{Proc. Natl. Acad. Sci. USA} 83 (1986), 4824--4827.
\bibitem[GGJP02]{GGJP02} S. A. H. Geritz, M. Gyllenberg, F. J. A. Jacobs and K. Parvinen, Invasion dynamics and attractor inheritance, \emph{J. Math. Biol.} 44 (2002), 548--560.
\bibitem[Goh77]{Goh77} B.-S. Goh, Global stability in many-species systems, \emph{Amer. Nat.} 111 (1977), 135--143.
\bibitem[GS19]{GS19} J. G\'omez-Serrano, Computer-assisted proofs in PDE: a survey, \emph{SeMA J.} 76 (2019), 459--484.
\bibitem[Has83]{Has83} A. Hastings, Can spatial variation alone lead to selection for dispersal?, \emph{Theor. Popul. Biol.} 24 (1983), 244--251.
\bibitem[HJ26]{HJ26} B. Hilder and J. Jansen, Positivity of solutions to the thin-film equation for $n\geq 87/38$, preprint, arXiv:2612.22845 (2026).
\bibitem[HM77]{HM77} W. D. Hamilton and R. M. May, Dispersal in stable habitats, \emph{Nature} 269 (1977), 578--581.
\bibitem[HM96]{HMc96} R. D. Holt and M. A. McPeek, Chaotic population dynamics favors the evolution of dispersal, \emph{Amer. Nat.} 148 (1996), 709--718.
\bibitem[HMMV03]{HMMV03} V. Hutson, S. Martinez, K. Mischaikow and G. T. Vickers, The evolution of dispersal, \emph{J. Math. Biol.} 47 (2003), 483--517.
\bibitem[HMP01]{HMP01} V. Hutson, K. Mischaikow and P. Poláčik, The evolution of dispersal rates in a heterogeneous time-periodic environment, \emph{J. Math. Biol.} 43 (2001), 501--533.
\bibitem[HN16]{HN16} X. He and W.-M. Ni, Global dynamics of the Lotka--Volterra competition-diffusion system: diffusion and spatial heterogeneity I, \emph{Comm. Pure Appl. Math.} 69 (2016), 981--1014.
\bibitem[HZ26]{HZ26} M. He and P. Zhou, On a class of competition-diffusion-advection systems: multiple species, preprint, arXiv:2611.40396 (2026).
\bibitem[JM06]{JM06} A. J\"ungel and D. Matthes, An algorithmic construction of entropies in higher-order nonlinear PDEs, \emph{Nonlinearity} 19 (2006), 633--659.
\bibitem[Kar82]{Kar82} S. Karlin, Classifications of selection-migration structures and conditions for a protected polymorphism, in \emph{Evolutionary Biology}, vol. 14, Plenum Press, New York, 1982, 61--204.
\bibitem[KLS06]{KLS06} S. Kirkland, C.-K. Li and S. J. Schreiber, On the evolution of dispersal in patchy landscapes, \emph{SIAM J. Appl. Math.} 66 (2006), 1366--1382.
\bibitem[LL14a]{LL14a} K.-Y. Lam and Y. Lou, Evolution of conditional dispersal: evolutionarily stable strategies in spatial models, \emph{J. Math. Biol.} 68 (2014), 851--877.
\bibitem[LL14b]{LL14b} K.-Y. Lam and Y. Lou, Evolutionarily stable and convergent stable strategies in reaction-diffusion models for conditional dispersal, \emph{Bull. Math. Biol.} 76 (2014), 261--291.
\bibitem[LL17]{LL17} K.-Y. Lam and Y. Lou, An integro-PDE model for evolution of random dispersal, \emph{J. Funct. Anal.} 272 (2017), 1755--1790.
\bibitem[LL22]{LL22} K.-Y. Lam and Y. Lou, \emph{Introduction to Reaction-Diffusion Equations: Theory and Applications to Spatial Ecology and Evolutionary Biology}, Lecture Notes on Mathematical Modelling in the Life Sciences, Springer, 2022.
\bibitem[LL24]{LL24} K.-Y. Lam and Y. Lou, The principal Floquet bundle and the dynamics of fast diffusing communities, \emph{Trans. Amer. Math. Soc.} 377 (2024), 1--29.
\bibitem[LLP23]{LLP23} K.-Y. Lam, Y. Lou and B. Perthame, A Hamilton--Jacobi approach to evolution of dispersal, \emph{Comm. Partial Differential Equations} 48 (2023), 86--118.
\bibitem[LN12]{LN12} K.-Y. Lam and W.-M. Ni, Uniqueness and complete dynamics in heterogeneous competition-diffusion systems, \emph{SIAM J. Appl. Math.} 72 (2012), 1695--1712.
\bibitem[Lou06]{Lou06} Y. Lou, On the effects of migration and spatial heterogeneity on single and multiple species, \emph{J. Differential Equations} 223 (2006), 400--426.
\bibitem[Lou08]{Lou08} Y. Lou, Some challenging mathematical problems in evolution of dispersal and population dynamics, in \emph{Tutorials in Mathematical Biosciences IV}, Lecture Notes in Math. 1922, Springer, Berlin, 2008, 171--205.
\bibitem[LLK+26]{LuEtAl26} Y. Lu, J. W. Lichstein, S. B. Khare, R. D. Holt, S. Yurek and D. L. DeAngelis, Slow and fast dispersers competing in heterogeneous landscapes: a comparative study of modeling perspectives, \emph{J. Theor. Biol.} 626 (2026), \href{https://doi.org/10.1016/j.jtbi.2026.112448}{112448}.
\bibitem[LX26]{LX26} X. Liang and L. Xu, Slow-disperser selection: sufficiently fast competitors or weak spatial heterogeneity, preprint (2026).
\bibitem[Mathlib20]{Mathlib20} The mathlib Community, The Lean Mathematical Library, \emph{Proc. 9th ACM SIGPLAN Int. Conf. Certified Programs and Proofs} (2020), 367--381.
\bibitem[Mel08]{Mel08} G. Melquiond, Proving bounds on real-valued functions with computations, in \emph{Automated Reasoning (IJCAR 2008)}, Lecture Notes in Computer Science 5195, Springer, 2008, 2--17.
\bibitem[MH92]{MH92} M. A. McPeek and R. D. Holt, The evolution of dispersal in spatially and temporally varying environments, \emph{Amer. Nat.} 140 (1992), 1010--1027.
\bibitem[ML75]{ML75} R. M. May and W. J. Leonard, Nonlinear aspects of competition between three species, \emph{SIAM J. Appl. Math.} 29 (1975), 243--253.
\bibitem[MU21]{MU21} L. de Moura and S. Ullrich, The Lean 4 theorem prover and programming language, \emph{Automated Deduction -- CADE 28}, Lecture Notes in Computer Science 12699 (2021), 625--635.
\bibitem[Ni11]{Ni11} W.-M. Ni, \emph{The Mathematics of Diffusion}, CBMS-NSF Regional Conference Series in Applied Mathematics 82, SIAM, Philadelphia, 2011.
\bibitem[NSW20]{NSW20} W. Ni, J. Shi and M. Wang, Global stability of nonhomogeneous equilibrium solution for the diffusive Lotka--Volterra competition model, \emph{Calc. Var. Partial Differential Equations} 59 (2020), article 132.
\bibitem[PBWS06]{PBWS06} B. L. Phillips, G. P. Brown, J. K. Webb and R. Shine, Invasion and the evolution of speed in toads, \emph{Nature} 439 (2006), 803.
\bibitem[PS16]{PS16} B. Perthame and P. E. Souganidis, Rare mutations limit of a steady state dispersal evolution model, \emph{Math. Model. Nat. Phenom.} 11 (2016), 154--166.
\bibitem[Pul88]{Pul88} H. R. Pulliam, Sources, sinks, and population regulation, \emph{Amer. Nat.} 132 (1988), 652--661.
\bibitem[QW26]{QW26} Y. Qi and Y. Wang, A proof of the slow-dispersal conjecture for three competing species, preprint, \href{https://arxiv.org/abs/2612.21406v2}{arXiv:2612.21406v2} (2026).
\bibitem[Ron07]{Ron07} O. Ronce, How does it feel to be like a rolling stone? Ten questions about dispersal evolution, \emph{Annu. Rev. Ecol. Evol. Syst.} 38 (2007), 231--253.
\bibitem[Til94]{Til94} D. Tilman, Competition and biodiversity in spatially structured habitats, \emph{Ecology} 75 (1994), 2--16.
\bibitem[ZKM+17]{ZKM17} B. Zhang, A. Kula, K. M. L. Mack, L. Zhai, A. L. Ryce, W.-M. Ni, D. L. DeAngelis and J. D. Van Dyken, Carrying capacity in a heterogeneous environment with habitat connectivity, \emph{Ecology Letters} 20 (2017), 1118--1128.
\bibitem[ZLD+15]{ZLD15} B. Zhang, X. Liu, D. L. DeAngelis, W.-M. Ni and G. G. Wang, Effects of dispersal on total biomass in a patchy, heterogeneous system: analysis and experiment, \emph{Math. Biosci.} 264 (2015), 54--62.
\end{thebibliography}
\endgroup
\end{document}